\documentclass[reqno]{article}

\usepackage{amssymb,amsmath,amsthm}
\usepackage{newpxtext,newpxmath} %
\usepackage{mathtools}
\usepackage{amsfonts}
\usepackage{a4wide}
\usepackage[normalem]{ulem}
\usepackage{mathrsfs,enumerate}
\usepackage{bbm}

\usepackage[bookmarks=false]{hyperref}

\usepackage{xcolor}

 \usepackage[color,notcite,notref,final]{showkeys}

\definecolor{refkeybis}{gray}{.65}%
\definecolor{labelkeybis}{gray}{.65}%
{\makeatletter
\def\SK@refcolor{\color{refkeybis}}%
\def\SK@labelcolor{\color{labelkeybis}}}

\numberwithin{equation}{section}  %
\newtheorem{theorem}{Theorem}[section]  %
\newtheorem{lemma}[theorem]{Lemma}
\newtheorem{corollary}[theorem]{Corollary}
\newtheorem{proposition}[theorem]{Proposition}

\newtheorem{definition}[theorem]{Definition}

\theoremstyle{definition}
\newtheorem{remark}[theorem]{Remark}

\newcommand{\R}{\mathbb{R}}

\newcommand{\N}{\mathbb{N}}

\newcommand{\cX}{{\ensuremath{\mathcal X}}}

\newcommand{\mm}{{\mbox{\boldmath$m$}}}

\newcommand{\tauV}{{\kern-3pt\tau}}

\newcommand{\sfx}{{\sf x}}

\newcommand{\rme}{{\mathrm e}}

\newcommand{\rmJ}{{\mathrm J}}

\newcommand{\Kliminf}{K\kern-3pt-\kern-2pt\mathop{\rm lim\,inf}\limits}  %
\newcommand{\supp}{\mathop{\rm supp}\nolimits}   %
\newcommand{\restr}[1]{\lower3pt\hbox{$|_{#1}$}}
\newcommand{\Restriction}[1]{\lower3pt\hbox{$|_{#1}$}}  %
\newcommand{\Leb}[1]{{\mathscr L}^{#1}}      %

\newcommand{\down}{\downarrow}              %

\newcommand{\eps}{\varepsilon}

\newcommand{\ProbabilitiesTwo}[1]{\mathscr P_2(#1)}     %
\newcommand{\DomainSlope}[1]{\mathrm{Dom}(|\partial#1|)}                 %
\newcommand{\MetricSlope}[2]{|\partial#1|(#2)}              %
\newcommand{\lMetricSlope}[2]{|\partial#1|_\ell(#2)}              %
\newcommand{\MetricSlopeSquare}[2]{|\partial#1|^2(#2)}      %
\newcommand{\lMetricSlopeSquare}[2]{|\partial#1|_\ell^2(#2)}      %
\newcommand{\PlainSlope}[1]{|\partial#1|}                   %
\newcommand{\lPlainSlope}[1]{|\partial#1|_\ell}                                                

\newcommand{\YosPsi}[4]{\mathfrak{I}_{#1}[#2,#3](#4)}
\newcommand{\PlainYosPsi}[3]{\mathfrak{I}_{#1}[#2,#3]}

\newcommand{\Pc}[2]{\overline{#1}\kern-2pt^{\vphantom 0}_{#2}}
\newcommand{\Pcshift}[3]{\overline{#1}\kern-1pt^{#3}_{#2}}
\newcommand{\Pch}[2]{\overline{#1}^{\kern1pt h}_{\kern-2pt#2}}
\newcommand{\Pck}[2]{\overline{#1}^{\kern1pt k}_{\kern-2pt#2}}
\newcommand{\Pcinfty}[2]{\overline{#1}^{\kern1pt \infty}_{\kern-2pt#2}}
\newcommand{\Pchn}[2]{\overline{#1}^{\kern1pt h_n}_{\kern-2pt#2}}
\newcommand{\Pchnk}[2]{\overline{#1}^{\kern1pt h'_{n_k}}_{\kern-2pt#2}}
\newcommand{\Pchk}[2]{\overline{#1}^{\kern1pt h_{k}}_{\kern-2pt#2}}

\newcommand{\Pl}[2]{{#1}\kern-2pt^{\vphantom 0}_{#2}}
\newcommand{\Pcb}[2]{\underline{\phantom{u}}\kern-6pt #1_{#2}}

\newcommand{\nchi}{{\raise.3ex\hbox{$\chi$}}}

\newcommand{\MetricDerivative}[1]{|\dot{#1}|}                         %

\newcommand{\MDS}[2]{|\dot{#1}_{#2}|^2}

\newcommand{\AmbientSpace}{X}  %
\newcommand{\Geodesic}{\sfx}
\newcommand{\Gdc}{\Geodesic}

\newcommand{\DistName}{{\mathsf d}}          %
\newcommand{\lDistName}{\DistName_\ell}          %
\newcommand{\lDDistName}[1]{\DistName_{#1,\ell}}          %
\newcommand{\WDistName}{\DistName_W}          %
\newcommand{\DistphiName}{{\sf d}_\phi}          %
\newcommand{\Dist}[2]{\DistName(#1,#2)}

\newcommand{\lDDist}[3]{\lDDistName#1(#2,#3)}               
\newcommand{\Distphi}[2]{\DistphiName(#1,#2)}

\newcommand{\DistSquare}[2]{\DistName^2(#1,#2)}

\newcommand{\WDistSquare}[2]{\WDistName^2(#1,#2)}

\newcommand{\GeoCon}[3]{\mathrm{Geo}_{#1}[#2\kern-1pt\to\kern-1pt#3]}
\newcommand{\GeoConPhi}[4]{\mathrm{Geo}^{\phi,#2}_{#1}[#3\kern-1pt\to\kern-1pt#4]}
\newcommand{\GeoConArg}[5]{\mathrm{Geo}^{#5,#2}_{#1}[#3\kern-1pt\to\kern-1pt#4]}

\newcommand{\GDom}[1]{[0,1]}

\renewcommand{\d}{{\mathrm d}}

\newcommand{\taueta}{{\tau,\eta}}

\newcommand{\discrMM}[2]{{\sf{MM}}_{#1}(#2)}

\newcommand{\lambdam}{{\lambda\kern-2pt^-}}

\newcommand{\Urd}{{\frac{ \d}{\d t}\!\!}^+}

\newcommand{\sfE}[2]{{\sf E}_{#1}(#2)}

\newcommand{\GSlope}[3]{\mathfrak {L}_{#1}[#2](#3)}
\newcommand{\GSlopeE}[2]{\mathfrak {L}_{#1}[#2]}
\newcommand{\GSlopeSquare}[3]{\mathfrak {L}_{#1}^2[#2](#3)}

\renewcommand{\Top}{\sigma}

\newcommand{\n}{{n}}

\newcommand{\EVIshort}[1]{\ensuremath{\EVIname_{#1}}}
\newcommand{\EVI}[4]{\ensuremath{\EVIname_{#4}(#1,#2,#3)}}
\newcommand{\EVIname}{\ensuremath{\mathrm{EVI}}}
\newcommand{\Dom}[1]{\ensuremath{\mathrm{Dom}(#1)}}
\newcommand{\FlowName}{\ensuremath{\mathsf S}}
\newcommand{\Flow}[2]{\FlowName_{#1}(#2)}

\newcommand{\forevery}{\ensuremath{\text{for every }}}

\newcommand{\Resolvent}[2]{\rmJ_{#1}[#2]}
\newcommand{\PlainResolvent}[1]{\rmJ_{#1}}

\newcommand{\SGW}{{$(\textnormal{S4}) $}} %
\newcommand{\SGS}{{$(\textnormal{S1}) $}} %
\newcommand{\SL}{{$(\textnormal{S3}) $}} %
\newcommand{\SY}{{$(\textnormal{S2}) $}}

\newcommand{\YA}{{$(\textnormal{Y1}) $}}
\newcommand{\YB}{{$(\textnormal{Y2}) $}}

\newcommand{\AC}{\mathrm{AC}}

\renewcommand{\mm}{\mathfrak m}

\newcommand{\OpenBall}[2]{B(#1,#2)}

\begin{document}
 \title{Gradient Flows and Evolution Variational Inequalities in Metric Spaces. 
   II: Variational Convergence}
 \author{Matteo Muratori \thanks{Partially supported by the PRIN project No.~2022SLTHCE ``GAMPA --
 		Geometric-Analytic Methods for PDEs and Applications'', CUP E53D23005880006, funded by the European Union -- Next Generation EU within the PRIN 2022 program (D.D.
 		104 - 02 02 2022 Ministero dell’Universit\`a e della Ricerca, Italy), by the 2025 GNAMPA project  {``Qualitative and Regularizing Properties of Elliptic and Parabolic Equations''} and by the 2026 GNAMPA project {``Optimization Problems and Geometrical and Qualitative Aspects of PDE's''} (INdAM, Italy). Email: \textsf{matteo.muratori@polimi.it}} \\
\emph{Dipartimento di Matematica, Politecnico di Milano}
\and
Giuseppe Savar\'e
\thanks{Partially supported by
the INdAM project E53C23001740001,
and by funding from the European Research Council (ERC) under the European
Union's Horizon Europe research and innovation programme
(grant agreement No.\ 101200514, project acronym OPTiMiSE).
Views and opinions expressed are however those of the author(s) only
and do not necessarily reflect those of the European Union
or the European Research Council Executive Agency.
Neither the European Union nor the granting authority
can be held responsible for them.
Email: \textsf{giuseppe.savare@unibocconi.it}}\\
\emph{Department of Decision Sciences and BIDSA, Bocconi University, Milano}}
\date{}
\maketitle
\begin{abstract}
	We study the stability of gradient flows in a (complete) metric space $(\AmbientSpace,\DistName)$
	characterized by Evolution Variational Inequalities ($\mathrm{EVI}_\lambda$)
	with respect to $\Gamma$-convergence perturbations of the
	generating functional, developing a metric counterpart of
	the classical theory of Crandall, Liggett, B\'enilan, Pazy
	and Attouch in Hilbert spaces. This is the second of a series of papers devoted to a thorough analysis
	of $\mathrm{EVI}_\lambda$-gradient flows in abstract metric spaces.
	
	Our main results are threefold.
	\begin{itemize}\itemsep2pt
		\item[\textbullet]
		We characterize the
		$\Gamma$-$\limsup$ inequality for the metric slopes
		of a $\Gamma$-converging sequence of functionals
		in terms of the convergence of
		generalized Moreau--Yosida regularizations.
		\item[\textbullet]
		For a sequence of functionals
		all generating $\mathrm{EVI}_\lambda$-gradient flows,
		we identify four equivalent conditions
		for the convergence of the approximating flows to the limit flow,
		involving respectively:
		pointwise convergence of semigroups,
		convergence of Moreau--Yosida regularizations,
		the $\Gamma$-$\limsup$ inequality for the slopes
		and an asymptotic comparison of the energies along the flows for small times.
		\item[\textbullet]
		We prove that the $\mathrm{EVI}_\lambda$-gradient flow
		of the limit functional exists
		\emph{as a consequence} of the existence of the approximating flows,
		under the $\Gamma$-$\limsup$ inequality for the slopes
		complemented by approximate $\lambda$-convexity
		of the limit functional.
	\end{itemize}
	A distinctive feature of our approach is that
	\emph{no coercivity} assumption on the approximating sequence
	is required, and \emph{no weak topology} on the underlying
	metric space --- as in the Hilbertian theory of
	Mosco-convergence --- needs to be available.
	An explicit example shows that the $\Gamma$-$\limsup$ inequality
	for the slopes cannot be dropped.
	
	We present several applications,
	including nonincreasing sequences,
	Mosco-convergent sequences with respect to a weaker topology,
	nonlinear diffusion equations on Riemannian manifolds
	and a generalization of a result of Sturm
	on the generation of $\mathrm{EVI}_\lambda$-gradient flows
	for $\lambda$-convex functionals
	on $\mathrm{RCD}(K,\infty)$
	metric measure spaces
	without local compactness assumptions.
\end{abstract}\tableofcontents

\section{Introduction}\label{sec:intro}

Gradient flows in metric spaces provide a unifying framework for a wide class of evolution problems, ranging from nonlinear diffusion equations in Wasserstein spaces to heat flows on metric measure spaces with Ricci curvature bounded from below.
This is the second paper in a series
\cite{Muratori-SavareI,Muratori-SavareIII}
devoted to a thorough analysis of
gradient flows in a metric space
$ (\AmbientSpace,\DistName) $ (which for simplicity we assume to be complete in the Introduction)
driven by a proper, l.s.c.~functional
$ \phi : \AmbientSpace \to (-\infty,+\infty] $
and characterized
by \emph{Evolution Variational Inequalities}:
an $ \EVIshort{0} $-gradient flow
of $ \phi $ is a semigroup of maps
$ \FlowName_t : \overline{\Dom\phi} \to \AmbientSpace $
such that, for every initial point
$ u_0 \in \overline{\Dom\phi} $,
the curve $ u(t) := \FlowName_t(u_0) $ satisfies
\begin{equation}\label{eq:EVI-intro}
  \frac{1}{2} \frac{\d}{\d t} \DistSquare{u(t)}{w}
  \le \phi(w) - \phi(u(t))
  \quad \forevery w \in \Dom\phi,
  \ \text{for a.e.~$ t > 0 $}.
\end{equation}
The general case $ \lambda \in \R $
($ \EVIshort\lambda $ in the notation of
\cite{Muratori-SavareI})
adds a term $ \frac\lambda2 \DistSquare{u(t)}{w} $
on the left-hand side of \eqref{eq:EVI-intro};
see Section~\ref{sec:preliminaries} for precise definitions.
In \cite{Muratori-SavareI} we studied
the main structural properties
of such flows, independently of the construction method.
The present work addresses the fundamental question
of \emph{stability}:
\begin{quote}\itshape
given a sequence of proper l.s.c.~functionals
$ \phi^h : \AmbientSpace \to (-\infty,+\infty] $
that $ \Gamma $-converge to a limit functional
$ \phi^\infty $, each generating an $ \EVIshort\lambda $-gradient flow
$ \FlowName^h $,
under which conditions does the limit gradient flow
$ \FlowName^\infty $ exist, and when do the flows $ \FlowName^h $
converge to $ \FlowName^\infty $?
\end{quote}
A distinctive feature of our approach is that we make
no \emph{a priori} assumptions on the \emph{coercivity}
of the approximating sequence $ \phi^h $
(e.g.~local compactness of the sublevels of $ \phi^h $),
nor do we require an auxiliary weaker topology
on the ambient space $ \AmbientSpace $,
in order to cover important infinite-dimensional examples
arising in optimal transport, probability and geometric analysis.
Our results will nevertheless apply, and simplify considerably,
when such additional structure is available
(see Section~\ref{mosco}).

\medskip

\noindent\textbf{The classical Hilbertian paradigm.}
Our analysis is inspired by a celebrated circle of results
in Hilbert spaces, developed since the 1970s by
Crandall, Liggett, B\'enilan, Pazy and
Attouch \cite{Brezis73,Attouch84}, which provides
the complete picture of the interplay between
variational convergence and the convergence of the corresponding
evolution semigroups.
Let us briefly recall the setting (for simplicity we consider the convex case $\lambda=0$ only). 

Given a proper, l.s.c.~and convex functional
$ \phi : \AmbientSpace \to (-\infty,+\infty] $
on a Hilbert space $ \AmbientSpace $,
the \emph{subdifferential} of $ \phi $ is the
(multivalued) operator $ \partial\phi : \AmbientSpace \rightrightarrows \AmbientSpace $ defined by
\begin{equation*}%
  v \in \partial\phi(u)
  \quad\Leftrightarrow\quad
  \phi(w) \ge \phi(u) + \langle v, w-u \rangle_\AmbientSpace
  \quad \forevery w \in \AmbientSpace .
\end{equation*}
The operator $ A = \partial\phi $ is maximal monotone
and generates a continuous semigroup of contractions
$ (\FlowName_t)_{t \ge 0} $ on $ \overline{\Dom\phi} $,
where $ u(t) = \FlowName_t(u_0) $ is the unique solution of the
differential inclusion
\begin{equation}\label{eq:diff-incl-intro}
  u'(t) \in -\partial\phi(u(t))
  \quad \text{for $ \Leb1 $-a.e.~$ t > 0 $},
  \quad u(0) = u_0 \in \overline{\Dom\phi} .
\end{equation}

We also recall that $ \Gamma $-convergence
\cite{DalMaso93}
of a sequence of functionals $ \phi^h $ to a limit $ \phi^\infty $
(see Subsection~\ref{GCGF} for precise definitions)
is characterized by two conditions:
a $ \Gamma $-$ \liminf $ inequality (every sequence $ x^h \to x $
satisfies $ \liminf_{h} \phi^h(x^h) \ge \phi^\infty(x) $)
and a $ \Gamma $-$ \limsup $ inequality
(for every $ x $ there exists a \emph{recovery sequence}
$ x^h \to x $ with $ \limsup_{h} \phi^h(x^h) \le \phi^\infty(x) $).
In a Hilbert space,
\emph{Mosco-convergence} \cite{Mosco69,Attouch84}
requires the $ \Gamma $-$ \limsup $ inequality
w.r.t.~the \emph{strong} topology of $ \AmbientSpace $ and the
$ \Gamma $-$ \liminf $ inequality
w.r.t.~the \emph{weak} topology of~$ \AmbientSpace $.

The following theorem, in the form presented by Attouch~\cite{Attouch84},
provides a complete equivalence between
variational convergence and convergence of the
evolution semigroups. 

  \begin{theorem}[Crandall, Liggett, B\'enilan, Pazy, Attouch]\label{Hilbert}
 Let $\AmbientSpace$ be a Hilbert space and let
$ \phi^h : \AmbientSpace \to (-\infty,+\infty] $,
$ h \in \overline{\N} := \N \cup \{ \infty \} $,
be a family of proper, l.s.c.~and convex functionals,
normalized so that
$ \phi^h(x_0) \to \phi^\infty(x_0) $ for some $ x_0 \in \Dom{\phi^\infty} $.
For every $ h \in \overline{\N} $,
let $ \FlowName^h $ denote the semigroup of contractions
on $ \overline{\Dom{\phi^h}} $
generated by \eqref{eq:diff-incl-intro}
with $ \phi \equiv \phi^h $.
Then the following properties are equivalent:
    \begin{enumerate}[\upshape (a)]
    \item Convergence of the flows: \label{Ha}
      if $u_0^h\to u_0 \in \Dom {\phi^\infty} $, with $u_0^h \in \Dom {\phi^h} $,
      \begin{displaymath}
        \lim_{h\to\infty} \FlowName_t^h (u_0^h) = \FlowName_t^\infty (u_0) \quad
        \forevery t \ge 0  .
      \end{displaymath}
    \item  Convergence of the resolvents: for every $u \in \AmbientSpace$ and $\tau>0$ \label{Hb}
      \begin{displaymath}
      \lim_{h\to\infty} (I+\tau \partial\phi^h)^{-1} u = (I+\tau \partial\phi^\infty)^{-1} u  .
      \end{displaymath}
    \item Convergence of the Moreau--Yosida regularizations: for every $u\in \AmbientSpace$ and $\tau>0$ \label{Hc}
      \begin{displaymath}
        \lim_{h\to\infty} \, \inf_{v \in \AmbientSpace} \Big\{\phi^h(v)+\frac
        1{2\tau} \|v-u\|_\AmbientSpace^2\Big\}=
        \inf_{v\in \AmbientSpace} \Big\{\phi^\infty(v)+\frac
        1{2\tau}\|v-u\|_\AmbientSpace^2\Big\}  .
      \end{displaymath}
    \item \label{Hd}
Mosco-convergence of the functionals:
        $ \phi^h $ Mosco-converges to $ \phi^\infty $.

  \item \label{Gconv}    $G$-convergence of the subgradients:
      for every $v\in \partial\phi^\infty(u)$ there exist $\{u^h\},\{v^h\}$ such that
        \begin{displaymath}
          v^h\in \partial\phi^h(u^h)  ,\quad
          u^h\to u  ,\quad
          v^h\to v
        \end{displaymath}
      (this simple characterization is a consequence
      of the maximal monotonicity of $ \partial\phi^h $).
    \end{enumerate}
  \end{theorem}

The aim of this paper is to develop a metric counterpart of
Theorem~\ref{Hilbert}.
In the Hilbert setting, the equivalence of properties
(\ref{Ha})--(\ref{Gconv}) relies on the linear and Hilbertian
structure of $ \AmbientSpace $ in an essential way:
the subdifferential $ \partial\phi $ and the resolvent
operators $ (I+\tau \partial\phi)^{-1} $ require the linear structure;
Mosco-convergence~(\ref{Hd}) exploits the duality between
the strong and the weak topologies of~$ \AmbientSpace $.
In a general metric space $ (\AmbientSpace,\DistName) $,
there is no weak topology and the linear ingredients above
are not available:
only the Moreau--Yosida regularizations~(\ref{Hc})
and the \emph{metric slope}
$\PlainSlope{\phi}$ are at our disposal. The latter is defined by
\begin{equation*}
  \PlainSlope{\phi}(u)
  := \limsup_{v \to u}
  \frac{(\phi(u) - \phi(v))^+}{\Dist{u}{v}} 
\end{equation*}
if $ u \in \Dom{\phi} $ is \emph{not} isolated and is set to $0$ if $ u \in \Dom{\phi} $ is isolated; this is precisely the natural metric counterpart of
$ \|\partial^0\phi(\cdot)\|_\AmbientSpace $
(the norm of the element of minimal norm
in the subdifferential).
Our main contribution is to show that these two
ingredients are sufficient to characterize
the convergence of \EVIshort\lambda-gradient flows.

\medskip

\noindent\textbf{The metric setting.}
We consider a complete metric space
$ (\AmbientSpace,\DistName) $
and proper l.s.c.~functionals
$ \phi^h,\phi^\infty : \AmbientSpace \to (-\infty,+\infty] $,
each of which generates
an \EVIshort\lambda-gradient flow in the sense of
\cite{Muratori-SavareI}
(see Definition~\ref{def:GFlow}).
In this framework, the
$ \EVIshort\lambda $ formulation
provides $ \lambda $-contracting semigroups
with rich structural properties,
including regularization effects,
energy-dissipation identities,
and error estimates for discrete approximations,
as established in \cite{Muratori-SavareI}.
We recall that
among the most interesting examples of spaces {and functionals}
where $ \EVIshort\lambda $-gradient flows exist we can quote:
{\renewcommand{\labelitemi}{$\triangleright$}
\begin{itemize}\itemsep-2pt
\item Hilbert spaces \cite{Brezis73},
\item complete and smooth Riemannian manifolds,
\item CAT(0) spaces,
  or more generally Hadamard nonpositively curved (NPC) spaces and
  metric spaces with an
  upper curvature bound \cite{Mayer98,Jost98,Bacak14},
\item PC spaces, or more generally Alexandrov spaces with a uniform
  lower curvature bound
  \cite{Burago-Gromov-Perelman92,Perelman-Petrunin,Burago-Burago-Ivanov01,Plaut02,Petrunin07,Savare07,Ohta09,Muratori-SavareIII},
\item the Wasserstein space $(\ProbabilitiesTwo \AmbientSpace,\WDistName)$, where $\AmbientSpace$ is
  a complete and smooth Riemannian manifold, a compact Alexandrov
  space, or a Hilbert space
  \cite{Savare07,Villani09,Ambrosio-Savare-Zambotti09,Ohta09,Erbar10,GigliKuwadaOhta10,Naldi-Savare21},
\item $\mathrm{RCD}(K,\infty)$ metric measure spaces
  \cite{Ambrosio-Gigli-Savare14b,Erbar-Kuwada-Sturm15,Ambrosio-Mondino-Savare15},
\item $(\ProbabilitiesTwo \AmbientSpace,\WDistName)$, where $\AmbientSpace$ is an $\mathrm{RCD}(K,\infty)$
  metric-measure space
  and $\phi$ is the relative entropy functional
  \cite{Sturm18}.
\end{itemize}}
There is also an intensive research program to construct EVI gradient flows
in ad hoc geometric settings
for reaction-diffusion equations
\cite{Kondratyev-Monsaingeon-Vorotnkikov16,Chizat-DiMarino17,
  Liero-Mielke-Savare18,Laschos-Mielke18} and systems
\cite{Mielke11,Glitzky-Mielke13,Liero-Mielke13},
nonlinear viscoelasticity \cite{Mielke-Ortner-Sengul14},
Markov chains \cite{Maas11,Erbar-Maas12,Mielke13},
jump processes \cite{Erbar14},
configuration
and Wiener spaces
\cite{Erbar-Huesmann15,Ambrosio-Erbar-Savare16}.

\medskip

\noindent\textbf{Main results.}
Our analysis develops in three stages.

\smallskip

\noindent\emph{(i)~Characterization of the $ \Gamma $-$\limsup$ inequality for
the slope} (Section~\ref{equiv-gamma}).
A central role in our approach is played by the
$ \Gamma$-$ \limsup $ inequality
for the metric slopes:
\begin{equation}\label{eq:intro-gammalimsup-slope}
\underset{h\to\infty}{\Gamma(\AmbientSpace,\DistName)\text{-}\limsup}\,
  \PlainSlope{\phi^h_{}}
  \le {\PlainSlope{\phi^\infty}}
  \quad\text{in } \AmbientSpace
\end{equation}
(which is nontrivial only
at points of $ \DomainSlope{\phi^\infty} $,
since $ \PlainSlope{\phi^\infty}(x) = +\infty $
when $ x \notin \DomainSlope{\phi^\infty} $).
In Theorem~\ref{thm-equiv-yos-psi} we prove that condition
\eqref{eq:intro-gammalimsup-slope}
is equivalent to a suitable convergence
of \emph{generalized Moreau--Yosida regularizations}
(Definition~\ref{def:psi-yos})
of the functionals $ \phi^h $.
In the important case of the quadratic
Moreau--Yosida regularizations
\begin{equation*}
  \phi^h_\tau(x) := \inf_{y \in \AmbientSpace}
  \Big\{ \phi^h(y) + \frac{1}{2\tau} \DistSquare{y}{x} \Big\},
  \quad \tau > 0,
\end{equation*}
a sufficient condition
for \eqref{eq:intro-gammalimsup-slope}
is the pointwise convergence
\begin{equation}\label{eq:intro-MY-conv}
  \lim_{h \to \infty} \phi^h_\tau(x) = \phi^\infty_\tau(x)
  \quad \forevery x \in \AmbientSpace
  \text{ and } \tau > 0 \text{ small enough},
\end{equation}
which is precisely the metric analogue of
property~(\ref{Hc}) in Theorem~\ref{Hilbert}{;
under natural assumptions on $ \phi^\infty $,
condition \eqref{eq:intro-MY-conv} alone
is sufficient to guarantee
both the existence of the limit flow
and the convergence of the approximating flows. For more details, see Corollary~\ref{cor:MY-conv},
where it is in fact enough to assume \eqref{eq:intro-MY-conv}
along a vanishing sequence $\tau_n \downarrow 0$.
This characterization is crucial for the applications,
since the condition on the Moreau--Yosida regularizations
is often more tractable than a direct verification of
\eqref{eq:intro-gammalimsup-slope}.

\smallskip

\noindent\emph{(ii)~Convergence of the flows} (Section~\ref{sect:flow-conv}).
Assuming that the limit functional
$ \phi^\infty $ also generates an
$ \EVIshort\lambda $-gradient flow $ \FlowName^\infty $,
we identify in Theorem~\ref{lem:conv-flow}
sharp conditions
that are necessary and sufficient
for the convergence
$ \FlowName^h \to \FlowName^\infty $.
More precisely, under the $ \Gamma $-convergence
of $ \phi^h $ to $ \phi^\infty $
at every point of $ \DomainSlope{\phi^\infty} $,
we show that the following properties
are equivalent:
\begin{itemize}\itemsep-2pt
\item[\SGS] pointwise convergence of the flows;
\item[\SY] an asymptotic comparison
  of the Moreau--Yosida regularizations
  $ \phi^h_\tau $ and $ \phi^\infty_\tau $
  as $ \tau \downarrow 0 $:
  \begin{equation*}
    \limsup_{\tau \downarrow 0}
    \frac{1}{\tau}
    \Big( \liminf_{h \to \infty}
    \phi^h_\tau(u_0^\infty)
    - \phi^\infty_\tau(u_0^\infty)
    \Big) \ge 0
    \quad \forevery u_0^\infty
    \in \DomainSlope{\phi^\infty};
  \end{equation*}
  in particular,
  the pointwise convergence
  \eqref{eq:intro-MY-conv}
  is a sufficient condition;
\item[\SL] the $ \Gamma $-$ \limsup $ inequality \eqref{eq:intro-gammalimsup-slope} for the slopes;
\item[\SGW] an asymptotic comparison
  of the energy $ \phi^h $
  evaluated along the approximating flows
  $ \FlowName^h_t(u_0^h) $
  with the limit energy
  $ \phi^\infty(\FlowName^\infty_t(u_0^\infty)) $
  as $ t \downarrow 0 $.
\end{itemize}
This equivalence
is the natural counterpart
of Theorem~\ref{Hilbert}
in the metric setting.
Moreover, once convergence is established,
Corollary~\ref{coro-flow} provides
locally uniform convergence
of the flows, of the energy,
and of the metric slopes.
It is worth comparing our results with the
approach of
Sandier and Serfaty~\cite{SandierSerfaty04},
where convergence of gradient flows
(in a different sense, related to curves
of maximal slope) is studied under a
$ \Gamma $-$ \liminf $ inequality for the slopes,
whereas our condition \SL~requires
the $ \Gamma $-$ \limsup $ inequality
\eqref{eq:intro-gammalimsup-slope}.
The necessity of condition
\eqref{eq:intro-gammalimsup-slope}
is illustrated by the explicit example
of Subsection~\ref{simple-ex}:
on a suitable metric tree (obtained as a subset of a separable Hilbert space),
we exhibit a sequence of convex functionals $ \phi^h $
that $ \Gamma $-converge to a convex
limit $ \phi^\infty $,
each generating an $ \EVIshort{0} $-gradient flow,
yet the flows \emph{do not converge}.
The failure is caused by the
$ \Gamma $-$ \limsup $ inequality for the slopes
breaking down at a single point
--- the minimum of $ \phi^\infty $ ---
where $ \PlainSlope{\phi^h} \equiv 1 $
but $ \PlainSlope{\phi^\infty} = 0 $.

\smallskip

\noindent\emph{(iii)~Existence of the limit flow}
(Section~\ref{sect:flow-conv-noflow}).
The most delicate result
is to establish the existence
of the \EVIshort\lambda-gradient flow of
$ \phi^\infty $
\emph{as a consequence}
of the existence of the approximating flows
$ \FlowName^h $.
Theorem~\ref{lem:cauchy} shows that
this is the case whenever,
{under the $ \Gamma $-convergence
of $ \phi^h $ to $ \phi^\infty $ and}
the $ \Gamma $-$ \limsup $ inequality
\eqref{eq:intro-gammalimsup-slope} for the slopes,
$ \phi^\infty $ has complete sublevels
and {either is \emph{approximately $ \lambda $-convex}
or has a geodesic domain
$ \Dom{\phi^\infty} $}.
This result does not require any
form of coercivity on the sequence
$ \phi^h $.
Theorem~\ref{energy-dissipation-convergence}
provides an alternative path
in which the approximate $ \lambda $-convexity
of $ \phi^\infty $ is replaced by
the existence of {EDI-curves} (see Definition~\ref{def: max-slope})
starting from every point of
$ \DomainSlope{\phi^\infty} $. 
\medskip

\noindent\textbf{Applications.}
In Section~\ref{sign-app} we develop several
concrete applications of the abstract theory.
\renewcommand{\labelitemi}{$\triangleright$}
\begin{itemize}\itemsep0pt
\item \emph{Nonincreasing sequences}
  (Subsection~\ref{noninc-subsec}):
  if {$ \phi^h \ge \phi^\infty $}, the
  $ \Gamma $-$ \limsup $ inequality for the slopes
  is automatically satisfied.
  \item \emph{Approximation by restrictions}
  (Proposition~\ref{funzionali-W2} and Corollary~\ref{funzionale-pme-o-agg}):
  as a concrete example, the Wasserstein gradient flows of nonlinear diffusion
  equations (with a convex potential) on a Riemannian manifold with
  nonnegative Ricci curvature are obtained as limits of the corresponding
  Neumann problems on an exhausting sequence of bounded convex domains.
\item \emph{Locally lower semi-uniformly
  convergent sequences}
  (Subsection~\ref{semi-uniform},
  Proposition~\ref{prop:semi-uniform}):
  a convenient sufficient condition
  for \eqref{eq:intro-gammalimsup-slope},
  expressed in terms of the local behavior
  of $ \phi^h $ near $ \DomainSlope{\phi^\infty} $.
\item \emph{Existence of $ \EVIshort\lambda $-gradient flows
  on $\mathrm{RCD}(K,\infty)$ spaces}
  (Theorem~\ref{thm:Sturm-RCD}):
  extending a result of
  Sturm~\cite{Sturm18},
  we prove the existence of the
  $ \EVIshort\lambda $-gradient flow
  for $ \lambda $-convex functionals
  on $ \mathrm{RCD}(K,\infty) $
  metric measure spaces,
  without local compactness assumptions.
\item \emph{Strongly coercive sequences}
  (Subsection~\ref{compact},
  Proposition~\ref{prop:strongly-coercive}):
  a direct compactness argument
  bypassing the abstract scheme.
\item \emph{Mosco-convergent $ \Top $-coercive sequences}
  (Subsection~\ref{mosco},
  Proposition~\ref{prop:mosco}):
  the natural metric framework
  for Mosco-convergence
  in the presence of
  a weaker topology $ \Top $ on
  $ \AmbientSpace $,
  covering for instance
  {$ \mathrm{CAT}(0) $ spaces
  with the weak (Delta-)convergence
  \cite{Kuwae-Shioya08,Bacak14,Bacak-Montag-Steidl17},
  or} the
  Wasserstein space
  $ \ProbabilitiesTwo{\AmbientSpace} $
  over a separable Hilbert space
  equipped with the
  natural weak Wasserstein topology
  introduced in \cite{Naldi-Savare21}.
\end{itemize}

\medskip

\noindent\textbf{Plan of the paper.}
Section~\ref{sec:preliminaries} collects
the preliminary definitions and results
from \cite{Muratori-SavareI}
that will be used throughout the paper:
metric slopes and their properties,
generalized Moreau--Yosida regularizations,
geodesics, approximate $ \lambda $-convexity,
the $ \EVIshort\lambda $ formulation of gradient flows,
and the Ekeland-type relaxation
of the Minimizing Movement scheme.
Section~\ref{equiv-gamma} is devoted to the
characterization of the $ \Gamma $-$ \limsup $
inequality for the slope
in terms of generalized Moreau--Yosida regularizations
(Theorem~\ref{thm-equiv-yos-psi}).
Section~\ref{sec:var-conv}
contains the main convergence results:
the characterization of flow convergence
when the limit flow exists
(Theorem~\ref{lem:conv-flow},
Corollary~\ref{coro-flow}),
the existence of the limit flow
under approximate $ \lambda $-convexity
(Theorem~\ref{lem:cauchy}),
the variant based on {EDI}-curves
(Theorem~\ref{energy-dissipation-convergence}),
and an explicit counterexample showing the sharpness
of the slope condition
(Subsection~\ref{simple-ex}).
Section~\ref{sign-app}
presents the applications
described above.

\subsection*{List of main notations}

For the reader's convenience, below we list some of the (nonstandard) most frequently used symbols in the sequel. As we will very often have to deal with sequences, in order to lighten the notation at some points we will avoid  enclosing them in braces, e.g.~we will write $ x^h \in \AmbientSpace $ instead of $ \{ x^h \}_{h \in \N} \subset \AmbientSpace $. 

\medskip  

\halign{$#$\hfil\ &#\hfil
\cr
\overline{\N} & the set $ \N \cup \{ \infty \} $
\cr
(\AmbientSpace,\DistName)&the reference metric space\cr
\OpenBall{x}{r}&
open balls centered at $x\in \AmbientSpace$
with radius $r>0$\cr
 \mathrm I_A &  indicator function of a set $ A $ s.t.~$ \mathrm I_A(x) = 0 $ if $ x \in A $ and $ \mathrm I_A(x) = +\infty $ if $ x \not\in A $ \cr
\mathbbm{1}_A &  characteristic function of a set $ A $ s.t.~$ \mathbbm{1}_A(x) = 1 $ if $ x \in A $ and $ \mathbbm{1}_A(x) = 0 $ if $ x \not\in A $ \cr
\lambda & general real parameter \cr
\phi&a (mostly l.s.c.)~functional on $\AmbientSpace$ with values in $(-\infty,+\infty]$\cr
\Dom\phi& domain of a functional $\phi$, formula \eqref{domain-of-phi} \cr
\PlainSlope \phi , \, \GSlopeE\lambda\phi &metric and global $\lambda$-slope of
$\phi$, Definition \ref{def:metric_slope}\cr
\PlainYosPsi \tau \psi \phi , \, \phi_\tau & generalized and quadratic Moreau--Yosida regularization of $ \phi $, Definition \ref{def:psi-yos}  \cr 
\GeoCon D{x_0}{x_1}& set of geodesics in a subset $ D \subset \AmbientSpace $ from $ x_0 $ to $ x_1 $, Definition \ref{geo-geo}\cr
\Gdc_{\vartheta,\eps}  & $(\vartheta,\eps)$-intermediate point between $x_0$ and $x_1$, Definition \ref{def:applength} \cr  
\mathsf E_\lambda(t)& primitive of the function $t \mapsto \rme^{\lambda t} $ s.t.~$\mathsf E_\lambda(0)=0$, formula \eqref{primitive-e} \cr
\EVIshort\lambda , \, \FlowName &Evolution Variational Inequalities and $\lambda$-gradient flow of $ \phi $, Definition \ref{def:GFlow}\cr
{\text{EDI}}  & curve satisfying the Energy Dissipation Inequality, Definition \ref{def: max-slope}  \cr 
\PlainResolvent\taueta &Moreau--Yosida--Ekeland resolvent, Definition \ref{def:MYE-resolvent}\cr
\big\{ U^n_\taueta \big\}_{n\in \N}&  a $ (\taueta) $-discrete minimizing-movement sequence, Definition~\ref{def:MMS}\cr
\Pc U\taueta & piecewise-constant interpolant of $U^n_\taueta$, formula \eqref{eq:cap1:66} \cr 
\FlowName^h  & {sequence of gradient flows of functionals $ \phi^h $} \cr   
\ProbabilitiesTwo {\AmbientSpace} & {space of Borel probability measures with finite second moment on $ \AmbientSpace $}
\cr
}

\section{Preliminaries and previous results} \label{sec:preliminaries} 

The aim of this section is to provide the reader with some preliminary material that will be consistently used in the sequel. Many tools have already been developed in the previous paper \cite{Muratori-SavareI}, but in order to make the present one as self-contained as possible, we report those notions and results that will be exploited the most in the forthcoming sections. Partially new tools are also included in Subsections \ref{subsec:MYE} and \ref{GCGF}. 

Throughout, we let $ (\AmbientSpace,\DistName) $ denote a generic metric space %
and $ \phi $ denote a functional on $  \AmbientSpace $ with values in
$ (-\infty,+\infty] $, which will mostly be lower semicontinuous
(l.s.c.)~and proper, i.e.~with nonempty domain
\begin{equation}\label{domain-of-phi}
\Dom\phi := \left\{ x \in \AmbientSpace : \ \phi(x) < + \infty \right\} \not\equiv \emptyset .
\end{equation}
  
\subsection{Slopes and generalized Moreau--Yosida regularizations}
\label{subsec:MYE}

We say that a functional $\phi$ is \emph{quadratically bounded from below} if
there exist a point $ o \in \AmbientSpace$ and constants $\phi_o,\kappa_o\in \R$ such that
\begin{equation} 
  \label{eq:cap1:13}
  \phi(x)+\frac {\kappa_o}{2}\DistSquare x{o }\ge \phi_o \quad \forevery  x\in \AmbientSpace;
\end{equation}
similarly, we say that $ \phi $ is \emph{linearly bounded from below} if there exist a point $ o \in \AmbientSpace$ and constants $\phi_o,\ell_o\in \R$ such that
\begin{equation} 
  \label{eq:cap1:13-lin}
  \phi(x)+ {\ell_o}\, \Dist x{o}\ge \phi_o \quad \forevery x\in \AmbientSpace .
\end{equation}
 It is readily seen that if either \eqref{eq:cap1:13} or \eqref{eq:cap1:13-lin} holds for some $ o \in \AmbientSpace $, then it holds for \emph{any} $ o \in \AmbientSpace $ up to modifying the constants $ \phi_o$, $\kappa_o $ and $ \ell_o $, which can however be chosen independently of $ o $, as $o$ ranges over a bounded set. 

Given $ \tau>0 $, the (quadratic) \emph{Moreau--Yosida} regularization of $\phi$ is the functional {$\phi_\tau:\AmbientSpace\to [-\infty, +\infty)$} defined by 
\begin{equation}
  \label{eq:1}
  \phi_\tau(x):=\inf_{y\in \AmbientSpace} \phi(y) + \frac 1{2\tau}\DistSquare
  yx \quad \forevery x \in \AmbientSpace.
\end{equation}
If $ \phi $ is proper, it is apparent that $ \phi_\tau(x)<+\infty $ for every $ x \in \AmbientSpace $ and $ \tau > 0 $. On the other hand, in order to guarantee that $ \phi_\tau(x)>-\infty $ for every $ x \in \AmbientSpace $ (at least for small $ \tau $), as observed in \cite[Subsection 2.2]{Muratori-SavareI} a necessary and sufficient condition is the validity of \eqref{eq:cap1:13}. In particular, if we assume that $\phi$ complies with \eqref{eq:cap1:13} and set
\begin{equation}\label{tau-zero}
\tau_o :=   \sup \left\{ \tau>0 : \ \phi_\tau(o)> - \infty \right\} ,
\end{equation}
then $ \phi_\tau(x)>-\infty $ for {\emph{every}} $x \in \AmbientSpace$ and $ \tau \in (0,\tau_o) $, where $ \tau_o $ satisfies 
$$
\begin{cases}
  \tau_o\ge \kappa_o^{-1} & \text{if }\kappa_o>0 , \\
   \tau_o=+\infty & \text{if }\kappa_o\le 0 .
  \end{cases}
$$
Moreover, still under the constraint $ \tau \in (0,\tau_o) $, it is not difficult to check that $ x \mapsto \phi_\tau(x) $ is always a (locally) Lipschitz map.  

The quadratic Moreau--Yosida regularizations play a key role in the development of the (generalized) \emph{Minimizing Movement} approach to gradient flows, which will be briefly addressed in Subsection \ref{ekeland-move}. Nevertheless, more general regularizations can be considered. Before doing that, we need to recall some important notions. 

\begin{definition}[Metric slopes]
  \label{def:metric_slope}
  The \emph{metric slope} of a functional $ \phi : \AmbientSpace \to ( -\infty , +\infty ] $ is defined as 
  \begin{equation*}
    \label{eq:cap1:71}
    \MetricSlope\phi x:=
    \begin{cases}
      +\infty&\text{if }x\not\in \Dom\phi,\\
      0&\text{if $x\in \Dom\phi$ is isolated,}\\
      \displaystyle \limsup\limits_{y\to x} \frac{\left(\phi(x)-\phi(y)\right)^+} {\Dist xy}&\text{otherwise,}
     \end{cases}
   \end{equation*}
  with 
  $\DomainSlope{\phi}:=\{x \in \AmbientSpace : \MetricSlope\phi x<+\infty\}$. 
  Given $\lambda\in \R$, we define the \emph{global $\lambda$-slope} of $ \phi $ as  
  \begin{equation*}
    \label{eq:cap1:10}
    \GSlope\lambda\phi x:=
    \begin{cases}
    +\infty & \text{if }x\not\in \Dom\phi,\\
    \sup_{y\neq x}\frac{\left(
      \phi(x)-\phi(y)+\tfrac \lambda2\DistSquare xy\right)^+}{\Dist
      xy} & \text{otherwise,}
  \end{cases}
  \end{equation*}
with $\Dom{\GSlopeE\lambda\phi}:=\{x\in \AmbientSpace : \GSlope\lambda\phi x<+\infty\}$. 
\end{definition} 
From the above definition, it is clear that $ \PlainSlope \phi \le \GSlopeE\lambda\phi $, and for every $ M \ge 0 $ we have 
\begin{equation}
  \label{eq:cap1:89}
  \GSlope\lambda\phi x\le M\quad
  \Leftrightarrow \quad
  \phi(y)\ge \phi(x)-M \, \Dist yx+\frac\lambda 2\DistSquare yx
  \quad\forevery y\in \AmbientSpace.
\end{equation} 
One can check that if $ \phi $ is lower semicontinuous then also the global $\lambda$-slope is (as a supremum of a family of l.s.c.~functionals), while the metric slope in general is not. 

\smallskip
Let us introduce a more general ``regularization'' of $ \phi $, which
basically consists of replacing the quadratic perturbation appearing
in \eqref{eq:1} with a function $\psi$ of the distance $ \DistName $ that is
not necessarily quadratic. 
 We collect the main features of $\psi$ in the following definition.
\begin{definition}[Yosida nonlinearities]
    \label{def:psi}
    We say that 
    $\psi : [0,+\infty) \to [0,+\infty] $
    is a {\em Yosida nonlinearity} if 
    \begin{equation}
\label{psi-conv}
\begin{gathered}
 \psi \text{ is convex,}\quad 
 \xi_\infty := \sup \left\{ \xi \ge 0: \, \psi(\xi)<+\infty \right\} \in (0,+\infty] ,\\ \psi(0)=\psi_r^\prime(0)=0 , \quad \lim_{\xi \to +\infty} \frac{\psi(\xi)}{\xi} = +\infty .
\end{gathered}
\end{equation}
We say that $\psi$ is \emph{global} if
$\xi_\infty=+\infty$, i.e.~$\Dom\psi=\R_+$;
when $\xi_\infty$ is finite, we say that $\psi$
is \emph{local.}
\end{definition}
Note that, in particular, $ \psi $ is nondecreasing;
the indicator function 
$\mathrm I_{[0,\xi_\infty)}$ 
or 
$\mathrm I_{[0,\xi_\infty]}$ of a bounded
interval containing $0$ is an admissible
local Yosida nonlinearity, according to Definition \ref{def:psi}.

A naturally related function is the so-called \emph{Fenchel conjugate} of $ \psi $, namely
\begin{equation*}\label{eq:fench}
\psi^\star(\eta):= \sup_{\xi \in [0,+\infty)} \eta \, \xi - \psi(\xi) \quad \forevery \eta \in [0,+\infty) .
\end{equation*}
Thanks to \eqref{psi-conv}, it is straightforward to check that 
\begin{equation*}
    \text{$ \psi^\star $ is convex, everywhere finite, strictly increasing with $ \psi^\star(0)=0 $ and $ \lim_{\eta \to +\infty} \psi^\star(\eta) = +\infty $};
\end{equation*}
such properties are crucial to our purposes. 
Notice that 
\begin{equation}
    \label{eq:example}
    \psi(\xi)=
    \mathrm I_{[0,1)}(\xi)
    \text{ or }
    \psi(\xi)=
    \mathrm I_{[0,1]}(\xi)
    \quad
    \Rightarrow
    \quad
    \psi^\star(\eta)=\eta;\quad
    \psi(\xi)=\frac 12 \xi^2
    \quad\Rightarrow\quad
    \psi^\star(\eta)=\frac 12\eta^2 .
\end{equation}

\newcommand{\taustar}{{\tau_\star}}
Having in mind \eqref{eq:cap1:13}, we say that a functional $ \phi:
\AmbientSpace \to (-\infty,+\infty] $ is \emph{$ \psi $-bounded from
  below} at $ x \in \AmbientSpace $ if  
there exist constants $ c , \taustar>0
$ such that
\begin{equation}\label{eq:psi-bound-below} 
\phi(y) \ge -c - \taustar \, \psi\!\left( \frac{\Dist{y}{x}}{\taustar} \right) \quad \forevery y \in \AmbientSpace .
\end{equation} 
When $\psi$ is local (and therefore $ \psi(\xi) = +\infty$ for every $ \xi > \xi_\infty $) condition \eqref{eq:psi-bound-below} is trivially satisfied as soon as $ \phi $ is lower semicontinuous at $x$. Furthermore, as the next lemma shows, it is not difficult to prove that similarly to the quadratic case if 
 $\psi$ is global (i.e.~$\Dom\psi=\R_+$) \eqref{eq:psi-bound-below} holds at some $ x \in \AmbientSpace $ then it holds at \emph{every} $ x \in \AmbientSpace $, up to modifying $ c $ and $\taustar$. 

\begin{lemma}\label{unif-bound-T} 
Let $\psi$ be a global Yosida nonlinearity 
and let $ \phi : \AmbientSpace \to (-\infty,+\infty] $ be a functional 
which satisfies 
\eqref{eq:psi-bound-below} 
at $x\in \AmbientSpace$. 
Then, for every $ \tau \in (0,\taustar) $, $r>0$
and $x'\in \OpenBall{x}{r}$,
there exists a constant $ \hat{c}>0 $, depending only on $ c , \taustar , \tau , r , \psi $, such that
\begin{equation}\label{general-bound-below}
\phi(y) \ge - \hat{c} - \tau \psi\!\left( \frac{\Dist{y}{x'}}{\tau} \right) \quad \forevery y \in \AmbientSpace.
\end{equation} 
If $\psi$ is local, 
\eqref{general-bound-below} still holds
provided $r<(\taustar-\tau)\xi_\infty.$
\end{lemma}
\begin{proof}
By \eqref{eq:psi-bound-below}, the triangle inequality and the monotonicity of $ \psi $, we have:
\begin{equation*}\label{eq:psi-bound-below-bis}
{\phi(y) \ge -c - \taustar \, \psi\!\left( \frac{\Dist{y}{x'}}{\taustar} + \frac{r}{\taustar} \right) \quad \forevery y \in \AmbientSpace .}
\end{equation*}
On the other hand, the convexity of $ \psi $ yields
$$
{\psi\!\left( \frac{\Dist{y}{x'}}{\taustar} + \frac{r}{\taustar} \right) \le \frac{\tau}{\taustar} \, \psi\!\left( \frac{\Dist{y}{x'}}{\tau} \right) + \frac{\taustar-\tau}{\taustar} \, \psi\!\left( \frac{r}{\taustar-\tau} \right) ,}
$$
whence \eqref{general-bound-below} with the choice $ \hat{c} = c + (\taustar-\tau) \psi( {r}/{(\taustar-\tau)} ) $.
\end{proof}

We are now ready to provide the claimed generalization of \eqref{eq:1}. 
\begin{definition}[Generalized Moreau--Yosida regularizations]\label{def:psi-yos} 
Let 
$\psi$ be a Yosida nonlinearity according to Definition \ref{def:psi} and let $ \phi : \AmbientSpace \to (-\infty,+\infty] $ be a functional 
which is $ \psi $-bounded from below 
as in \eqref{eq:psi-bound-below}. 
Then, for all $ \tau \in (0,\taustar] $, we define the following \emph{generalized Moreau--Yosida regularization} of $ \phi $ at $x$: 
\begin{equation}\label{gen-yos-def}
\YosPsi \tau \psi \phi x := \inf_{y \in \AmbientSpace} \phi(y) + \tau \psi\!\left( \frac{\Dist{y}{x}}{\tau} \right) . 
\end{equation}
\end{definition}
Clearly the usual quadratic Moreau--Yosida regularization \eqref{eq:1} falls within Definition \ref{def:psi-yos} by means of the choice $ \psi(\xi) = \xi^2/2 $. A significantly different example is the ``extremal'' regularization given by the infima of $ \phi $ on (open) balls, namely 
\begin{equation*}
    \label{eq:usual-inf}
x \mapsto 
\inf_{y\in \OpenBall{x}{\tau}
} \phi(y), 
\end{equation*}
which corresponds to the choice 
of the  indicator function 
$\mathrm I_{[0,1)}$ of the interval $ [0,1) $, i.e.
\begin{equation}
    \label{eq:local-per-eccellenza}
\psi(\xi) = 0 \ 
\text{for $ \xi \in [0,1) $
\quad  and\quad $ \psi(\xi)=+\infty $ 
for $ \xi\ge 1 $},\quad 
\xi_\infty=1.
\end{equation} 
 
Note that \eqref{gen-yos-def} makes sense, possibly for all $ \tau>0 $, even if \eqref{eq:psi-bound-below} does not hold. Nevertheless, such a constraint prevents the infimum from taking the value $-\infty$  for every $\tau>0$: 
in fact 
\eqref{eq:psi-bound-below} 
is equivalent to assuming the existence of 
$\taustar>0$ such that
\begin{equation*}
    \label{eq:psi-bound-below-equivalent}
    -c:=\YosPsi\taustar{\psi}{\phi}x>-\infty.
\end{equation*}
In the next proposition we collect this along with several other useful properties enjoyed by generalized Moreau--Yosida regularizations. 

\begin{proposition}[Basic properties of generalized Moreau--Yosida regularizations]\label{prop:psi}
Let $ \phi $, $ \psi $ and $ x \in \AmbientSpace $ be as in Definition \ref{def:psi-yos}, with $ \phi $ proper and lower semicontinuous. Then: 
\begin{equation}\label{p2}
\begin{gathered}
\text{%
  the function $  (0,\taustar] \ni \tau \mapsto\YosPsi \tau \psi \phi x $ is nonincreasing;}
\end{gathered}
\end{equation}
\begin{equation}\label{p1}
\begin{gathered}
-\infty < \YosPsi \tau \psi \phi x \le \phi(x) \quad \forevery \tau \in (0,\taustar] ;
\end{gathered}
\end{equation}
\begin{equation}\label{p3}
\begin{gathered}
\lim_{\tau \downarrow 0} \YosPsi \tau \psi \phi x = \phi(x);
\end{gathered}
\end{equation}
\begin{equation}\label{p4}
\begin{gathered}
 \limsup_{\tau \downarrow 0} \frac{\phi(x) - \YosPsi \tau \psi \phi x}{\tau} = \psi^\star \! \left( \MetricSlope{\phi}{x} \right) \quad \text{provided } x \in \Dom{\phi} ,
\end{gathered}
\end{equation}
where $ \psi^\star(+\infty) $ stands for $ \lim_{\eta \to +\infty} \psi^\star(\eta) = +\infty $.
\end{proposition}
\begin{proof}
  \eqref{p2} is an immediate consequence of
  \begin{equation}
    \label{p2bis}
    \text{for every fixed $ \xi \in [0,+\infty) $ the function $ (0,+\infty) \ni  \tau \mapsto \tau \psi(\xi/\tau) $ is nonincreasing.} 
  \end{equation}
  \eqref{p2bis} follows by
  the convexity of $ \psi $ and the assumption $ \psi(0)=0 $: indeed, given $ \tau_1,\tau_2> 0  $ s.t.~$ \tau_2>\tau_1 $, we have 
\begin{equation*}\label{xi}
\tau_2 \, \psi\!\left(\frac{\xi}{\tau_2}\right) = \tau_2 \, \psi\!\left( \frac{\tau_1}{\tau_2} \frac{\xi}{\tau_1} + \frac{\tau_2-\tau_1}{\tau_2} \, 0 \right) \le \tau_1 \, \psi\!\left( \frac{\xi}{\tau_1} \right) + \frac{\tau_2-\tau_1}{\tau_2} \, \psi(0) = \tau_1 \, \psi\!\left( \frac{\xi}{\tau_1} \right) ;
\end{equation*}
hence,
$$
\phi(y) + \tau_2 \, \psi\!\left( \frac{\Dist{y}{x}}{\tau_2} \right) \le \phi(y) + \tau_1 \, \psi\!\left( \frac{\Dist{y}{x}}{\tau_1} \right) \quad \forevery y \in \AmbientSpace ,
$$
so that \eqref{p2bis} follows upon taking infima. 

Before proving the remaining statements,
let us show a useful
property, which we will exploit also later on:
\begin{equation}\label{new-conv}
\begin{gathered}
\text{\em for every fixed $ \tau_1,\tau_2>0 $ s.t.~$\tau_2>\tau_1$ the function $  [0,\xi_\infty \tau_2)  \ni \xi \mapsto \tau_1\,\psi( {\xi}/{\tau_1} ) - \tau_2\,\psi( {\xi}/{\tau_2} ) $} \\ 
 \text{\em is nondecreasing and blows up as $ \xi \uparrow \xi_\infty \tau_2 $.}
\end{gathered}
\end{equation}
Note that by means of the change of variables $ \hat{\xi} = \xi/\tau_1 $ and $ \theta = \tau_1/\tau_2 \in (0,1) $ the latter is equivalent to showing that the function $ [0,\xi_\infty/\theta)   \ni \hat{\xi} \mapsto \psi(\hat{\xi}) - \psi(\theta \hat{\xi}) /\theta$ is nondecreasing and blows up as $ \hat{\xi} \uparrow \xi_\infty / \theta $. The first property is an immediate consequence of the fact that the incremental quotients of $ \psi $ are nondecreasing; the second property is nontrivial only when $ \xi_\infty = +\infty $, and if by contradiction it failed then there would exist a constant $ C> 0$ such that 
$$
 \psi(\hat{\xi})  \le C +  \frac{\psi(\theta \hat{\xi})}{\theta} \quad \forevery \hat{\xi} > 0  ,
$$
which is however incompatible with the superlinearity of $ \psi $, as one can see through a standard iteration argument.

Thanks to \eqref{eq:psi-bound-below}, \eqref{p2}, the assumption $ \psi(0)=0 $ and the fact that $ \psi $ is nondecreasing, we have:
\begin{equation}\label{psi-yos-eps-tau}
\YosPsi {\tau} \psi \phi x \ge -c + \inf_{y \in \AmbientSpace: \, \Dist{y}{x} < \xi_\infty \tau} \tau \psi\!\left( \frac{\Dist{y}{x}}{\tau} \right) -\taustar \, \psi\!\left( \frac{\Dist{y}{x}}{\taustar} \right)  =  -c ,
\end{equation} 
provided $ \tau \in (0,\taustar] $, which establishes \eqref{p1} (the rightmost inequality is obvious). 

In order to prove \eqref{p3} and \eqref{p4}, first of all we can observe that 
\begin{equation}\label{psi-yos-eps}
\liminf_{\tau \downarrow 0}  \inf_{y \in \AmbientSpace: \, \Dist{y}{x} \ge  \rho }  \phi(y) + \tau  \psi\!\left( \frac{\Dist{y}{x}}{\tau} \right) =+ \infty \quad \forevery \rho \in (0,\xi_\infty \taustar) .
\end{equation}
Indeed, arguing as in the proof of \eqref{psi-yos-eps-tau}, it turns out that
\begin{equation}\label{psi-yos-eps-1}
\begin{aligned}
\inf_{y \in \AmbientSpace: \, \Dist{y}{x} \ge  \rho }  \phi(y) + \tau \psi\!\left( \frac{\Dist{y}{x}}{\tau} \right) \ge & -c + \inf_{y \in \AmbientSpace: \, \Dist{y}{x} \ge \rho }  \tau \psi\!\left( \frac{\Dist{y}{x}}{\tau} \right) -  \taustar \, \psi\!\left( \frac{\Dist{y}{x}}{\taustar} \right) \\
\ge &  -c + \tau  \psi\!\left( \frac{\rho}{\tau} \right) -  \taustar \, \psi\!\left( \frac{\rho}{\taustar} \right) ,
\end{aligned}
\end{equation} 
where we used \eqref{new-conv}, and from \eqref{psi-yos-eps-1} one infers \eqref{psi-yos-eps} in view of the superlinearity hypothesis in \eqref{psi-conv}. Since
\begin{equation}
\YosPsi {\tau} \psi \phi x = \left[ \inf_{y \in \AmbientSpace: \,
    \Dist{y}{x} < \rho}  \phi(y) + \tau  \psi\!\left(
    \frac{\Dist{y}{x}}{\tau} \right)  \right]  \wedge \left[ \inf_{y
    \in \AmbientSpace: \, \Dist{y}{x} \ge \rho}  \phi(y) + \tau 
  \psi\!\left( \frac{\Dist{y}{x}}{\tau} \right)  \right] ,\label{eq:7}
\end{equation}
by letting $ \tau \downarrow 0 $,  exploiting \eqref{psi-yos-eps}, we end up with 
\begin{equation}\label{psi-yos-eps-2}
\liminf_{\tau \downarrow 0} \YosPsi {\tau} \psi \phi x \ge \inf_{y \in \AmbientSpace: \, \Dist{y}{x} < \rho}  \phi(y) \quad \forevery \rho \in (0,\xi_\infty \taustar) . 
\end{equation} 
Identity \eqref{p3} then follows as a result of \eqref{p1} and \eqref{psi-yos-eps-2}, upon letting $ \rho \downarrow 0 $ and invoking the lower semicontinuity of $ \phi $. 

Let us turn to \eqref{p4}.
If $x$ is an isolated point in $\Dom\phi$ then
\eqref{psi-yos-eps} and \eqref{eq:7} 
show that $\YosPsi \tau \psi \phi x =\phi(x)$ for $\tau$ sufficiently
small, so that \eqref{p4} trivially holds.

Hereafter, we therefore assume that $ x $ is not isolated in $ \Dom \phi $. By the definition of $ \PlainYosPsi \tau \psi \phi $, we know that for every $ y \in \AmbientSpace $ and $ \tau \in (0,\taustar] $
\begin{equation}\label{below}
\frac{\phi(x) - \YosPsi \tau \psi \phi x}{\tau} \ge \frac{\phi(x)-\phi(y)}{\tau} - \psi\!\left( \frac{\Dist{y}{x}}{\tau} \right) .
\end{equation}
In view of the hypotheses on $x$ and the definition of metric slope, for every $0\le G<\MetricSlope{\phi}{x}$
and for every $ \eps>0 $ there exists $ y_{G,\eps} \in
\AmbientSpace $ satisfying $ 0 < \Dist{y_{G,\eps}}{x} <
\eps $ and 
$$
\frac{\phi(x)-\phi(y_{G,\eps})}{\Dist{y_{G,\eps}}{x}}
\ge G ,
$$
which together with \eqref{below} yields 
\begin{equation}\label{below-2}
  \frac{\phi(x) - \YosPsi \tau \psi \phi x}{\tau} \ge
  G \,
  \frac{\Dist{y_{G,\eps}}{x}}{\tau} - \psi\!\left( \frac{\Dist{y_{G,\eps}}{x}}{\tau} \right) \quad \forevery \tau \in (0,\taustar] . 
\end{equation}
Given an arbitrary $ \xi >0 $, by evaluating \eqref{below-2} at $ \tau = \tfrac{\Dist{y_{G,\eps}}{x}}{\xi} $ and letting $ \eps \downarrow 0 $ we end up with 
\begin{equation*}\label{below-3}
  \limsup_{\tau \downarrow 0}
  \frac{\phi(x) - \YosPsi \tau \psi \phi x}{\tau} \ge
   G \xi - \psi\!\left( \xi \right) ,
\end{equation*}
so that upon taking the supremum over $ \xi \in (0,+\infty) $ and then over $G\in [0,\MetricSlope{\phi}{x} )$
we obtain
\begin{equation}\label{below-4}
\limsup_{\tau \downarrow 0} \frac{\phi(x) - \YosPsi \tau \psi \phi
  x}{\tau} \ge \psi^\star \! \left( \MetricSlope{\phi}{x} \right) . 
\end{equation}
In the case $ \MetricSlope{\phi}{x} = 0 $\eqref{below-4}
is a trivial consequence of \eqref{p1}
and the property $ \psi^\star(0)=0 $.

Finally, we need to establish the opposite inequality to \eqref{below-4}. Because $ \phi(x)<+\infty $, given any $ \rho \in (0,\xi_\infty \taustar)  $ formula \eqref{psi-yos-eps} ensures that
\begin{equation}\label{above-1}
\frac{\phi(x) - \YosPsi \tau \psi \phi x}{\tau} = \sup_{y \in \AmbientSpace: \, \Dist{y}{x} < \rho} \frac{\phi(x)  -\phi(y)}{\tau} - \psi\!\left( \frac{\Dist{y}{x}}{\tau} \right) 
\end{equation}
for all $ \tau>0 $ small enough. On the other hand, we have:
\begin{equation}\label{above-2}
\frac{\phi(x)  -\phi(y)}{\tau} \le \frac{\left(\phi(x)  -\phi(y)\right)^+}{\Dist x y} \frac{\Dist{y}{x}}{\tau} \quad \forevery y \in \AmbientSpace \setminus \{ x \} .
\end{equation}
 As a consequence of \eqref{above-1} and \eqref{above-2}, it follows that
\begin{equation*}\label{above-3}
\begin{aligned}
\frac{\phi(x) - \YosPsi \tau \psi \phi x}{\tau} \le & \sup_{y \in \AmbientSpace \setminus \{x\} : \, \Dist{y}{x} < \rho} \frac{\left(\phi(x)  -\phi(y)\right)^+}{\Dist x y} \frac{\Dist{y}{x}}{\tau}  - \psi\!\left( \frac{\Dist{y}{x}}{\tau} \right) \\
\le & \, \psi^\star\!\left( \sup_{y \in \AmbientSpace \setminus \{ x \} : \, \Dist{y}{x} < \rho} \frac{\left(\phi(x)  -\phi(y)\right)^+}{\Dist x y}\right)
\end{aligned}
\end{equation*}
for all $ \tau>0 $ small enough, so that by letting first $ \tau \downarrow 0 $ and then $ \rho \downarrow 0 $, using the definition of metric slope and the continuity of $ \psi^\star $, we end up with
\begin{equation*}\label{above-4}
\limsup_{\tau \downarrow 0} \frac{\phi(x) - \YosPsi \tau \psi \phi x}{\tau} \le \psi^\star \! \left( \MetricSlope{\phi}{x} \right) ,
\end{equation*}
and this completes the proof.
\end{proof} 

\begin{remark}[An alternative definition of the slope]
    \label{rem:itisjustaremark}
    Notice that the choice
    $\psi=\mathrm I_{[0,1)}$
    as in \eqref{eq:example} and  \eqref{eq:local-per-eccellenza}
    yields
    the equivalent and 
    remarkable definition of the slope
    \begin{equation*}
        \label{eq:slope-expressive}
        \MetricSlope{\phi}{x}=
        \limsup_{\tau\to0}
        \frac{\phi(x)-\inf_{y\in \OpenBall{x}{\tau}}\phi(y)}\tau ,
        \quad
        x\in \Dom\phi.
    \end{equation*}
\end{remark}
We will establish now two other useful properties.
\begin{lemma}
    \label{le:tedious-estimate1}
    Let $\psi$ be a Yosida nonlinearity.
    For every $a,\taustar>0$
    there exists a nondecreasing function $\zeta:(0,\taustar)\to (0,\xi_\star)$,
    $\xi_\star:=\taustar\xi_\infty,$
    with $\lim_{\tau\down0}\zeta(\tau)=0$
    such that 
    for every $\tau<\taustar$
    \begin{equation*}
        \label{eq:bound}
        \xi\in (0,\xi_\star),
        \quad 
        \tau\psi(\xi/\tau)-\taustar \, \psi(\xi/\taustar)\le a
        \quad\Rightarrow\quad
        \xi\le  \zeta(\tau).
    \end{equation*}
    If in addition
    \begin{equation}
        \label{eq:psi-local-coercive}
        \text{$\psi$ is local and $\lim_{\xi\uparrow\xi_\infty}\psi(\xi)=+\infty$,}
    \end{equation}    
    then 
    \begin{equation}
        \label{eq:extra}
       \frac{\zeta(\tau)}\tau<\xi_\infty \quad \forevery \tau\in (0,\taustar/2] . 
    \end{equation}
\end{lemma}
\begin{proof}
    We set
    \begin{equation*}
        \label{eq:obvious}
        \zeta(\tau):=
        \sup\Big\{\xi\in [0,\xi_\star):
        \tau\psi(\xi/\tau)-\taustar\,\psi(\xi/\taustar)\le a\Big\},
        \quad
        \tau\in (0,\taustar).
    \end{equation*}
    By \eqref{new-conv}
    $\zeta$ takes finite values.
    Since $\tau\mapsto \tau\psi(\xi/\tau)$
    is nonincreasing, $\zeta$ is nondecreasing.
    We check that 
    $\lim_{\tau\downarrow0}\zeta(\tau)=0$
    by contradiction: suppose that 
     $\zeta(\tau)\ge 2\eps>0$ 
    for every $\tau>0$. 
    We thus get
    \begin{equation}
        \label{eq:bound-zeta}
        a\ge \tau\psi(\eps/\tau)-
        \taustar \, \psi(\zeta(\taustar/2)/\taustar)
        \quad \forevery \tau\in (0,\taustar/2] ,
    \end{equation}
    which is impossible since the superlinearity of $ \psi $ entails
    $\lim_{\tau\down0}\tau\psi(\eps/\tau)=+\infty $.

    If in addition 
    \eqref{eq:psi-local-coercive} holds, 
    then 
    the inequality
    \eqref{eq:bound-zeta} with $\eps=\zeta(\tau)$
    yields
    \begin{displaymath}
        \psi(\zeta(\tau)/\tau)
        \le \tau^{-1}
        \Big(a+\taustar \, \psi(\zeta(\taustar/2)/\taustar)\Big)<+\infty
        \quad \forevery
        \tau\in (0,\taustar/2],
    \end{displaymath}
    proving \eqref{eq:extra}.
\end{proof}
\begin{corollary}
    \label{cor:estimate}
    Let $\psi$ be a Yosida nonlinearity,
    let $\phi:\AmbientSpace\to(-\infty,+\infty]$, 
    $x\in \Dom\phi$, and let  $M>0$ be such that 
    \begin{equation*}
        \phi(x)\le M,\quad 
        \YosPsi{\taustar}\psi\phi x\ge -M.
    \end{equation*}
    If $\zeta$ is the function
    given by Lemma \ref{le:tedious-estimate1}
    for $a:=2M$ (thus depending only on $\psi$, $M$ and $\taustar$ but not on $\phi$) then
    \begin{equation*}
        \label{eq:dist-bound}
       y\in \AmbientSpace,\
       \tau\in (0,\taustar),\quad \phi(y)
    +\tau\psi(\Dist yx/\tau)\le 
    \phi(x)
    \quad\Rightarrow\quad
    \Dist{y}{x}\le \zeta(\tau).
    \end{equation*}
    In particular
    \begin{equation}
        \label{eq:confinement}
        \YosPsi\tau\psi\phi x=
        \inf_{y:\Dist yx\le \zeta(\tau)}
      \phi(y)+
        \tau\psi\!\left(\frac{\Dist yx}\tau\right)
        \quad
        \forevery \tau\in (0,\taustar).
    \end{equation}
\end{corollary}
\begin{proof}
    Let $\tau\in (0,\taustar)$
    and let us set
    $F:=\{y\in \AmbientSpace:\phi(y)
    +\tau\psi(\Dist yx/\tau)\le  
    \phi(x)\}$.
    If $y\in F$ we have
    \begin{align*}
        M&\ge \phi(y)
    +\tau\psi(\Dist yx/\tau)=
    \phi(y)
    +\taustar\,\psi(\Dist yx/\taustar)
    +\Big(
    \tau\psi(\Dist yx/\tau)-\taustar\,\psi(\Dist yx/\taustar)\Big)
    \\&\ge 
    \YosPsi{\taustar}\psi\phi x+
    \Big(
    \tau\psi(\Dist yx/\tau)-\taustar\,\psi(\Dist yx/\taustar)\Big)
    \\&\ge 
    -M+\Big(
    \tau\psi(\Dist yx/\tau)-\taustar \, \psi(\Dist yx/\taustar)\Big) ,
    \end{align*}
    so that $\Dist yx\le \zeta(\tau).$
    
    In order to prove \eqref{eq:confinement},
    since $\YosPsi\tau\psi\phi x\le \phi(x)$
    we can always restrict the infimum
    in the definition of 
    $\YosPsi\tau\psi\phi x$ to $F$:
    we can therefore apply the previous estimate.    
\end{proof}
The next result shows an interesting 
localized version of the Ekeland variational principle, which uses
an approximated De Giorgi interpolation.
\begin{theorem}[A localized Ekeland principle]
    \label{thm:technical-DeGiorgi}
    Let us suppose that $\phi$ has complete sublevels
    and let $\psi$ be a Yosida nonlinearity.
    Let $x\in \Dom\phi$
    with $\YosPsi\taustar\psi\phi x>-\infty.$
    Then for every $\tau\in (0,\taustar)$
    and $\delta>0$
    there exists $x_{\tau,\delta}
    \in \DomainSlope{\phi}$
    such that 
    \begin{align}
        \label{eq:approx-slope}
        \psi^\star(\MetricSlope{\phi}{x_{\tau,\delta}})
        &\le \frac{1}{\tau}\Big(\phi(x)-
        \YosPsi\tau\psi\phi x\Big)+\delta,\\
        \label{eq:approx-slope2}
        \phi(x_{\tau,\delta})+
        \tau\psi\!\left(\frac{\Dist{x_{\tau,\delta}}{x}}\tau\right)&\le \phi(x).
    \end{align}
\end{theorem}
\begin{proof}
    We first consider the case when $\psi$ is global and  of class $C^1$.
    
    For every 
    $\tau\in (0,\taustar)$
    we set 
    \begin{align*}
        D^+(\tau):={}&\sup_{\{ y_n \}}\limsup_{n\to\infty}
        \Dist{y_n}{x},\\
        D^-(\tau):={}&\inf_{\{ y_n \}}\liminf_{n\to\infty}
        \Dist{y_n}{x},
    \end{align*}
    where $\{ y_n \} $ ranges over 
    the sequences in $\AmbientSpace$
    satisfying
    \begin{displaymath} 
        \lim_{n\to\infty}
        \phi(y_n)+
        \tau\psi\!\left(\frac{\Dist{y_n}{x}}\tau\right)
        =
        \YosPsi\tau\psi\phi x .
    \end{displaymath}
    Note that, thanks to Corollary \ref{cor:estimate}, both $D^+$ and $D^-$ are finite. Since $\psi$ is convex and of class $C^1$, the same argument as in \cite[Section 4.1]{Rossi-Mielke-Savare08} shows that $D^+(\sigma) \le D^-(\tau)$ for every $0<\sigma<\tau<\tau_\star$, so that both $D^+$ and $D^-$ are nondecreasing and coincide up to an at most countable set; in particular, $D^-$ is Borel measurable.
    Moreover, arguing as in \cite[Section 3]{Ambrosio-Gigli-Savare14} and again
    \cite[Section 4.1]{Rossi-Mielke-Savare08},
    we can deduce that
    \begin{equation*}
        \label{eq:crucial}
        \phi(x)-
        \YosPsi \tau\psi\phi x
        \ge \int_0^\tau 
        \psi^\star\Big(\psi'\big(
        D^-(s)/s \big)\Big)\,\d s.
    \end{equation*}
    In particular, we can find
    at least one $\sigma\in (0,\tau)$
    such that 
    \begin{equation*}
        \label{eq:Lagrange}
        \psi^\star\Big(\psi'\big(
        D^-(\sigma)/\sigma \big)\Big)
        \le 
        \tau^{-1}\Big(\phi(x)-
        \YosPsi \tau\psi\phi x
        \Big) .
    \end{equation*}
    We now fix $\eps >0$ 
    and apply Ekeland's variational principle
    to the functional
    $f(z) :=  
    \phi(z)+
        \sigma \psi(\Dist{z}{x}/\sigma)$
    starting from a point 
    $z_0$ such that 
    \begin{equation}\label{z0}
     f(z_0)=\phi(z_0)+
        \sigma\psi\!\left(\frac{\Dist{z_0}{x}}{\sigma}\right)
        \le  \min \! \left\{ \YosPsi\sigma\psi\phi x + \eps^2  , \, \phi(x) \right\}  \quad \text{and} \quad  \Dist {z_0}{x}<D^-(\sigma)+\eps ;
    \end{equation}
    note that such a $z_0$ does exist: if $\YosPsi\sigma\psi\phi x<\phi(x)$, it suffices to take a term with large index of a minimizing sequence realizing $D^-(\sigma)$ up to $\eps$; if instead $\YosPsi\sigma\psi\phi x=\phi(x)$, then $x$ itself is a minimizer, so that $D^-(\sigma)=0$ and we can choose $z_0:=x$. 
    Hence, we obtain another point $y$ such that 
    \begin{align}
        \phi(y)+
        \sigma\psi\!\left(\frac{\Dist{y}{x}}{\sigma}\right)
        &<
        \phi(w)+
        \sigma\psi\!\left(\frac{\Dist{w}{x}}{\sigma}\right)
        +\eps\Dist yw  \quad \forevery w \in \Dom{\phi} , \nonumber \\ 
         \phi(y)+
        \sigma\psi\!\left(\frac{\Dist{y}{x}}{\sigma}\right) 
        & \le f(z_0) - \eps \Dist {z_0}{y} \le \phi(x). \label{prop-y-2}
    \end{align}
       From \eqref{z0} and \eqref{prop-y-2}, it is plain that  
    $$
    \Dist{y}{x} \le \Dist{z_0}{x} +  \Dist {z_0}{y}  < D^-(\sigma)+\eps + \frac{f(z_0)-\YosPsi\sigma\psi\phi x }{\eps} \le D^-(\sigma)+2\eps ,
    $$
    and therefore, since $\psi'$ is nonnegative and nondecreasing, 
    \begin{align*}
        \frac{\phi(y)-\phi(w)}
        {\Dist yw}
        <
        \frac{\sigma\psi\!\left(\frac{\Dist{w}{x}}{\sigma}\right)
        -
        \sigma\psi\!\left(\frac{\Dist{y}{x}}{\sigma}\right)}{\Dist yw}
        +\eps
         & \le \psi'
        \!\left(\frac{\Dist{w}{x} \vee \Dist{y}{x} }{\sigma}\right)
        +\eps \\
        & \le \psi'
        \!\left(\frac{\Dist{w}{x} \vee (D^-(\sigma)+2\eps ) }{\sigma}\right)
        +\eps  .
    \end{align*}
 Letting $w\to y$ (assuming without loss of generality that $y$ is not isolated) we get
    \begin{displaymath}
        \MetricSlope{\phi}{y}\le 
        \psi'((D^-(\sigma)+2\eps)/\sigma)+\eps .
    \end{displaymath}
    Choosing $\eps$ sufficiently small
    and using the continuity of $\psi'$ and
    of $\psi^\star$ we obtain
    \eqref{eq:approx-slope}  with $x_{\tau,\delta}=y$, whereas \eqref{eq:approx-slope2} is a consequence of \eqref{prop-y-2} and \eqref{p2bis}.

    The same argument clearly works if
    $\xi_\infty<+\infty$,
    $\psi$ is of class $C^1$ and
    $\Dom\psi=[0,\xi_\infty).$

    In the general case, we can
    find a decreasing sequence 
    of convex functions  $\psi^h$ of class $C^1$
    with $\Dom{\psi^h}=[0,\xi_\infty)$
    and converging pointwise to $\psi$
    in $[0,\xi_\infty).$
    Since $\YosPsi\tau{\psi^h}\phi x\ge 
    \YosPsi\tau\psi\phi x,$
    we thus obtain points
    $x_{\tau,\delta'}^h$ satisfying
    \eqref{eq:approx-slope} and
    \eqref{eq:approx-slope2}
    with $\psi$ replaced by $\psi^h$
    and $\delta'<\delta$.
    They clearly also satisfy 
    \eqref{eq:approx-slope2} for $\psi$ 
    and also
     \begin{displaymath}
        (\psi^h)^\star(\MetricSlope{\phi}{x^h_{\tau,\delta'}})
        \le \frac{1}{\tau}\!\left(\phi(x)-
        \YosPsi\tau\psi\phi x\right)+\delta' ;
     \end{displaymath}
     in particular $\MetricSlope{\phi}{x^h_{\tau,\delta'}}$ are uniformly bounded
     (since $(\psi^h)^\star\ge (\psi^1)^\star $).
     Since $(\psi^h)^\star\uparrow \psi^\star$
     uniformly on bounded intervals, 
     we eventually deduce that 
     for sufficiently large $h$ 
     \eqref{eq:approx-slope} holds as well.     
 \end{proof}
 
 \begin{remark}[The case of a purely local Moreau--Yosida regularization]
 	\label{rem:explain}
 	It is interesting to make explicit the previous statement in the local case 
 	$\psi=\mathrm I_{[0,1)}$.
 	For every $x\in \Dom\phi$, every small enough
 	radius $\tau>0$ (depending on $x$ through the l.s.c.~of $\phi$) and every error threshold $\delta>0$,
 	we can find a point 
 	$x_{\tau,\delta}\in \OpenBall x\tau$
 	such that
 	\begin{equation*}
 		\label{eq:approximate-version-slope}
 		\phi(x_{\tau,\delta})\le \phi(x),\quad
 		\MetricSlope{\phi}{x_{\tau,\delta}}
 		\le \frac 1\tau\Big(\phi(x)-
 		\inf_{y\in \OpenBall x\tau}\phi(y)\Big)+\delta.
 	\end{equation*}
 \end{remark}

\subsection[$\AC$ curves, geodesics, length subsets and (approximate) $\lambda$-convexity]{$ \boldsymbol{\AC} $ curves, geodesics, length subsets and (approximate) $\boldsymbol{\lambda} $-convexity}\label{subsec:curves}

As we will often deal with one-parameter curves with values in $ (\AmbientSpace,\DistName) $, it is convenient to recall some of the (most relevant) corresponding notions and properties.

\begin{definition}[Absolutely continuous curves and metric derivative]
  \label{def:ACcurves}
  Let $I\subset \R$ be an interval and $p\in [1,\infty]$. A curve 
  $\sfx:I\to \AmbientSpace$ belongs to $\AC^p(I;\AmbientSpace)$
  if there exists $m\in L^p(I)$ such that
  \begin{equation}
    \label{eq:cap1:1}
    \Dist{\sfx_s}{\sfx_t}\le \int_s^t m(r)\,\d r\quad
    \forevery t,s \in I : \, t \ge  s .
  \end{equation}
  The \emph{metric derivative} of $\sfx$ is defined, where it exists, as
  \begin{equation*}
    \label{eq:cap1:65}
    \MetricDerivative \sfx( t):=
    \lim_{h\to0}\frac{\Dist{\sfx_{t+h}}{\sfx_t}}{|h|}.
  \end{equation*}
\end{definition}

{If $\sfx\in \AC^p(I;\AmbientSpace)$ for some $ p \in [1,\infty] $, then $\sfx$ is uniformly continuous, its metric derivative exists at $\Leb 1$-a.e.\ $t\in I$, belongs to $L^p(I)$ and provides the \emph{minimal} function $m$ satisfying \eqref{eq:cap1:1} (see \cite[Theorem 1.1.2]{AGS08}). In particular, $ \AC^\infty $ coincides with Lipschitz continuity.}

The \emph{length} of an $ \AC $ curve is defined as
\begin{equation*}
  \label{eq:9} \operatorname{Length}[\sfx]:=\int_I \MetricDerivative\sfx(t) \,\d t .
\end{equation*} Given a subset $D\subset \AmbientSpace$, we can then define the \emph{length distance} induced by $\DistName$ in $D$ as follows: 
\begin{equation}
  \label{eq:41}
  \lDDist D{x_0}{x_1}:=\inf\left\{  \operatorname{Length}[\sfx] : \ \sfx\in \AC^\infty([0,1];D) , \ \sfx_0=x_0 , \ \sfx_1=x_1 \right\} \quad \forevery x_0,x_1 \in D .
\end{equation}
When $ D \equiv \AmbientSpace$ we will simply use the symbol $\lDistName$. If $D$ is \emph{Lipschitz connected}, i.e.~each pair of points $x_0,x_1\in D$ can be connected by a curve
$\sfx\in \AC^\infty([0,1];D)$, then $(D,\lDDistName D)$ is also a metric space. More generally, as pointed out in \cite[Section 2.1]{Muratori-SavareI}, $ D $ can be partitioned into equivalence classes of points that are Lipschitz connected to each other, and every such equivalence class is a metric space endowed with the distance $ \lDDistName{D} $. It is apparent that $ \DistName \le \lDDistName{D} $, so that the topology induced by $ \lDDistName{D}  $ is stronger than the original one induced by $ \DistName $. Moreover, it is not difficult to show that if  $(D,\DistName)$ is complete, so is $(D,\lDDistName D)$ (up to the above partition).   

\smallskip 
Among absolutely continuous (or Lipschitz) curves, \emph{geodesics} play a major role. 
\begin{definition}[Geodesics and geodesic subsets]\label{geo-geo}
  A \emph{constant speed, minimal geodesic} ({geodesic} for short) in $D\subset \AmbientSpace$ is
  a (Lipschitz) curve $\Gdc:[0,1]\to D$ such that
  \begin{equation*}
    \label{eq:cap1:2}
    \frac{\Dist{\Gdc_s}{\Gdc_t}}{|s-t|}
    =\Dist{\Gdc_0}{\Gdc_1}=|\dot\Gdc|\quad
    \forevery t,s \in [0,1] : \, t \neq s .
  \end{equation*}
Given $ x_0,x_1 \in D $, we let $\GeoCon D{x_0}{x_1}$ denote the (possibly empty)
 collection of all the geodesics in $D$ satisfying
  $\Gdc_0=x_0$ and $\Gdc_1=x_1$. 
  If $\GeoCon D{x_0}{x_1} \not\equiv \emptyset $ for every $ x_0,x_1
  \in D $, we say that $ D $ is a \emph{geodesic subset}. 
\end{definition} 

{ A geodesic is characterized by the property that its length coincides with the distance between its endpoints. If $\AmbientSpace$ is a geodesic space then $\DistName \equiv \lDistName$. We say that $D \subset \AmbientSpace$ is a \emph{length subset} if $\lDDistName D \equiv \DistName$ in $D\times D$.
An even weaker notion is related to the existence of \emph{approximate intermediate points}.} 
\begin{definition}[Approximate length subsets]
  \label{def:applength}
  Let $x_0,x_1\in \AmbientSpace$ and $\vartheta , \eps \in (0,1)$. We say that $\Gdc_{\vartheta,\eps}  \in \AmbientSpace $ is a $(\vartheta,\eps)$-intermediate point ($\eps$-midpoint if 
  $\vartheta=1/2$) between $x_0$ and $x_1$ if it satisfies 
  \begin{equation}
    \label{eq:89} 
    \frac{\DistSquare{x_0}{\Gdc_{\vartheta,\eps}}}\vartheta+
    \frac{\DistSquare{\Gdc_{\vartheta,\eps}}{x_1}}{1-\vartheta}\le \DistSquare{x_0}{x_1}(1+\eps^2\vartheta(1-\vartheta)).
  \end{equation}
  We then say that $D\subset \AmbientSpace$ is an \emph{approximate length subset} if for every $x_0,x_1\in
  D$ and every $\eps \in (0,1) $ there exists an $\eps$-midpoint $ \Gdc_{\eps} \in D$
  between $x_0$ and $x_1$. 
\end{definition}

\begin{remark}\label{alternative-midpoint} 
Along a geodesic, \eqref{eq:89} holds as an identity with $ \eps = 0 $.
The validity of \eqref{eq:89} entails
  \begin{equation}
    \label{eq:88}
    \Dist{x_0}{\Gdc_{\vartheta,\eps}}\le \vartheta (1+\eps)\, \Dist{x_0}{x_1} \quad \text{and} \quad
    \Dist{\Gdc_{\vartheta,\eps}}{x_1}\le (1-\vartheta)(1+\eps)\,
    \Dist{x_0}{x_1};
  \end{equation}
conversely, \eqref{eq:88} with $ \delta\le {\eps^2\vartheta(1-\vartheta)} / 3 $ in place of $ \eps $ implies \eqref{eq:89} (see \cite[Subsection 2.1]{Muratori-SavareI}).
\end{remark}

In the next proposition, which is proved in \cite[Lemma 2.6]{Muratori-SavareI}, we collect some significant properties that can be deduced from the above definitions. 

\begin{proposition}[Length and approximate length subsets] 
  \label{le:complete-length}
  The following hold: 
  \begin{enumerate}[\upshape (1)]
  \item if $D\subset \AmbientSpace$ is a length subset then it is also an
    approximate length subset; 
  \item \label{L2}
    $ D \subset \AmbientSpace $ is an approximate length subset if and only if
    $\overline D$ is; 
  \item \label{L1}
   if $ D \subset \AmbientSpace $ is an approximate length
    subset then for every $x_0,x_1\in D$ and every $L>\Dist{x_0}{x_1}$ there
    exists $\{\sfx_\vartheta\}_{\vartheta\in \mathbb D}\subset D$ such
    that $ \sfx_0 = x_0 $, $ \sfx_1=x_1 $ and
    \begin{equation*}
      \label{eq:92}
      \Dist{\sfx_{\vartheta'}}{\sfx_{\vartheta''}}\le
      L\left|\vartheta'-\vartheta''\right| \quad \forevery \vartheta',\vartheta'' \in \mathbb D := \left\{ k 2^{-n} : \, k,n \in \N, \ 0\le k\le 2^n \right\} ;
    \end{equation*}
    in particular, for every $\vartheta,\eps\in (0,1)$ there is a $(\vartheta,\eps)$-intermediate point $ \Gdc_{\vartheta,\eps} \in D$ between $x_0$ and $x_1$;
  \item \label{www}
    if $ D \subset \AmbientSpace $ is a complete and approximate length subset then it is a length subset. 
  \end{enumerate}
  \end{proposition}
  
Similarly to \eqref{eq:41}, it is not difficult to show that $D$ is an approximate length subset if and only if the distance $ \DistName $ on $D$ can be obtained as infimum of the ``discrete'' length over piecewise-constant curves with values in $D$ (for the precise property we refer to \cite[formula (2.11)]{Muratori-SavareI}). 

\smallskip
We now recall the meaning of \emph{convexity} for a functional $ \phi $ defined on $ \AmbientSpace $, and introduce a slightly weaker property (i.e.~\emph{approximate convexity}).  

\begin{definition}[$\lambda$-convexity]
  \label{def:lambda_convexity}
  A functional $\phi:\AmbientSpace\to(-\infty,+\infty]$
  is \emph{$\lambda$-convex} in $D\subset \AmbientSpace$ 
  for some $\lambda\in \R$ if
  for every pair of points $ x_0,x_1\in D\cap\Dom\phi$ there
  exists a geodesic $\Gdc\in \GeoCon D{x_0}{x_1}$
  such that
  \begin{equation}
    \label{eq:cap1:60}
    \phi(\Gdc_\vartheta) \le (1-\vartheta)\phi(x_0)+\vartheta\phi(x_1)-\frac\lambda2
    \vartheta(1-\vartheta) \, \DistSquare{x_0}{x_1} \quad \forevery
    \vartheta\in [0,1].
  \end{equation}
  We let $\GeoConPhi D\lambda{x_0}{x_1}\subset
  \GeoCon D{x_0}{x_1}$ denote
  the subset of geodesics enjoying \eqref{eq:cap1:60}. The functional
  $\phi$ is \emph{strongly $\lambda$-convex} in $D$ if
  it is $\lambda$-convex and \eqref{eq:cap1:60}
  holds for {\emph{every}} geodesic in $\GeoCon D{x_0}{x_1}$,
  i.e.~$\emptyset\not\equiv\GeoConPhi D\lambda{x_0}{x_1} \equiv 
  \GeoCon D{x_0}{x_1}$.
\end{definition} 

\begin{definition}[Approximate $\lambda$-convexity]
  \label{def:app_lambda_convexity}
  A functional $\phi:\AmbientSpace\to(-\infty,+\infty]$ 
  is \emph{approximately $\lambda$-convex} in $D\subset \AmbientSpace$ 
  for some $\lambda\in \R$ if
  for every
  pair of points $x_0,x_1\in D\cap\Dom\phi$ and every
  $\vartheta , \eps \in (0,1)$ there 
  exists a $(\vartheta,\eps)$-intermediate point
  $\Gdc_{\vartheta,\eps}\in D$ between $x_0 $ and $x_1$ 
  such that 
  \begin{equation}
    \label{eq:cap1:60-bis}
    \phi(\Gdc_{\vartheta,\eps})\le (1-\vartheta)\phi(x_0)+\vartheta\phi(x_1)-\frac{\lambda-\eps}2
    \vartheta(1-\vartheta)\,\DistSquare{x_0}{x_1} .
  \end{equation}
\end{definition}

When $D \equiv \AmbientSpace$, or equivalently $D \equiv \Dom\phi$, we just say that $\phi$ is (approximately) $\lambda$-convex, and in the special case $ \lambda = 0 $ we say ``convex'' rather than ``$ 0 $-convex''. From here on, whenever the parameter $ \lambda $ is mentioned, we will take for granted that it is a generic real number. 

{By Definition \ref{def:app_lambda_convexity}, $ D \cap \Dom{\phi} $ is an approximate length subset; if the sublevels of $ \phi $ in $ D $ are complete, it is in fact a length subset (see \cite[Lemma 2.13]{Muratori-SavareI}).

For approximately $ \lambda $-convex functionals, the metric slope and the global $ \lambda $-slope coincide (for the proof see \cite[Proposition 2.16]{Muratori-SavareI}).} 

\begin{proposition}[Approximate $ \lambda $-convexity and slopes]\label{lem:app-conv-slope}
  If $\phi : \AmbientSpace \to (-\infty,+\infty] $ is an approximately $\lambda$-convex functional then  
  \begin{equation*} 
  \label{eq:cap1:72bis}
  \MetricSlope\phi x =
  \GSlope\lambda\phi x \quad \forevery x \in \AmbientSpace.
\end{equation*}
If the sublevels of $\phi$ are complete, we also have
  \begin{equation*} 
  \label{eq:cap1:72tris}
  \MetricSlope\phi x =\lMetricSlope\phi x
  \quad \forevery x \in \AmbientSpace ,
\end{equation*}
where $ \lPlainSlope \phi $ stands for the metric slope w.r.t.~the length distance $ \lDistName $. 
\end{proposition}

Another important property of approximately $ \lambda $-convex
functionals is their \emph{quadratic boundedness from below},
provided sublevels are complete (for the proof see \cite[Theorem 2.17]{Muratori-SavareI}). 
\begin{proposition}[Approximate $\lambda$-convexity and quadratic boundedness] 
  \label{le:bfb}
  If
  $\phi : \AmbientSpace \to (-\infty,+\infty] $ 
  is approximately $\lambda$-convex and has complete sublevels, then
  it is quadratically bounded from below. More precisely, for every $o\in \Dom\phi$ and 
  $\kappa_o>-\lambda$ it satisfies the lower bound \eqref{eq:cap1:13} 
  with
  \begin{equation*}
    \label{eq:cap1:73}
    \phi_o =\phi(o)-\frac{\left(\phi(o)-m_o+ \frac{\lambda^+}{2} \right)^2}
    {2(\lambda+\kappa_o)}
    -\frac{\lambda+\kappa_o}2 , \quad
    m_o:=\inf \left\{\phi(x) : \, x \in \AmbientSpace , \ \Dist x{o}\le 1 \right\}  >-\infty.
  \end{equation*} 
Furthermore, the functional $ x \mapsto \phi(x)-\frac{\lambda}{2} \DistSquare x o $ is linearly bounded from below and satisfies the lower bound \eqref{eq:cap1:13-lin} with 
  \begin{equation*}
    \label{eq:cap1:73-lin}
        \ell_o = \phi(o)-m_o+\frac{\lambda}{2} , \quad  \phi_o = m_o-\frac{\lambdam}{2} .
  \end{equation*}
\end{proposition}

\subsection{EVI, gradient flows and curves of maximal slope}\label{sec:evigf} 

In this subsection we provide the reader with an account of \cite[Sections 3 and 4]{Muratori-SavareI}, where gradient flows in general metric spaces are investigated. For convenience, we set 
\begin{equation}\label{primitive-e}
  \sfE\lambda t:=\int_0^t \rme^{\lambda r} \, \d r=
\begin{cases}
	\frac{\rme^{\lambda t}-1}\lambda&\text{if }\lambda\neq0,\\
	t&\text{if }\lambda=0.
\end{cases}
\end{equation}

\begin{definition}[\EVIname\ and gradient flows]
  \label{def:GFlow}
Let $ \phi : \AmbientSpace \to (-\infty,+\infty] $ be a proper l.s.c.~functional. A solution of the \emph{Evolution Variational Inequality} $\EVI
  \AmbientSpace\DistName\phi\lambda$ 
  is a continuous curve
  $ u:  (0,+\infty) \to  \Dom\phi $ such that
  \begin{equation} 
    \label{eq:EVI}
    \frac 12 \Urd\DistSquare {u_t}v+
    \frac \lambda 2\DistSquare{u_t}v
    \le \phi(v)-\phi(u_t)
   \quad
    \forevery t\in (0,+\infty) \text{ and every }
    v\in \Dom\phi 
    \tag{\EVIshort\lambda} ,
  \end{equation}
  where 
  $$
  \Urd\DistSquare {u_t} v :=\limsup_{h \downarrow 0} \frac{\DistSquare {u_{t+h}} v - \DistSquare {u_{t}} v}{h} .
  $$
  An \emph{\EVIshort\lambda-gradient flow} of $\phi$ in $D\subset \overline{\Dom\phi}$ is a family of continuous maps
  $\FlowName_t:D\to D$, $t\ge0$, such that for every $u_0\in D$ 
  \begin{subequations}
    \begin{equation}
      \Flow{t+\tau}{u_0}=\Flow \tau{\Flow t{u_0}} \quad \forevery t,\tau\ge 0,
      \quad
    \lim_{t\downarrow0}\Flow t{u_0}=\Flow 0{u_0}={u_0},
    \label{eq:18}
  \end{equation}
  \begin{equation}
    \label{eq:28}
    \text{the curve } (0,+\infty) \ni  t\mapsto \Flow t{u_0} \ \text{is  a solution of \EVI \AmbientSpace\DistName\phi\lambda}.
  \end{equation}
  \end{subequations}
     We say that the proper, l.s.c.~functional $\phi:\AmbientSpace\to(-\infty,+\infty]$ generates an \EVIshort\lambda-gradient flow if \eqref{eq:18} and  \eqref{eq:28} hold for every $u_0\in D=\overline{\Dom\phi}$; accordingly, when we say that the \EVIshort\lambda-gradient flow of $\phi$ exists without specifying the set $D$, we always mean $D=\overline{\Dom\phi}$.
\end{definition}

As the next result establishes (whose proof is contained in \cite[Theorem 3.3 and Remark 3.4]{Muratori-SavareI}), there exist equivalent formulations of \eqref{eq:EVI}, which are easier to handle since they do not involve derivatives. 

\begin{theorem}[Integral characterizations of $\EVIname$] 
  \label{thm:uniqueness}
  Let $ \phi : \AmbientSpace \to (-\infty,+\infty] $ be a proper l.s.c.~functional. A curve $u:(0,+\infty) \to \overline{\Dom\phi}$ is a solution of $\EVI \AmbientSpace\DistName\phi\lambda$
  according to Definition \ref{def:GFlow} if and only if it satisfies one of the following
  equivalent formulations: 
  \begin{enumerate}[\upshape (1)]
  \item for every $ v \in \Dom \phi $ the maps $t\mapsto \phi(u_t)$ and $ t\mapsto \DistSquare{u_t}v$ belong to
    $L^1_{\rm loc}((0,+\infty))$ and for every $t,s\in (0,+\infty)$ such that $t>s$ we have
  \begin{equation} 
    \label{eq:cap1:78}
    \frac 12\DistSquare{u_t}v-
    \frac 12\DistSquare{u_s}v+\int_s^t\left(\phi(u_r)+
    \frac {\lambda} 2\DistSquare{u_r}v \right) \d r\le
    (t-s)\phi(v);
    \tag{$\EVIname_\lambda^{\prime}$}
  \end{equation}
\item  %
  for every $t,s\in (0,+\infty)$ such that $t>s$ and every $v\in \Dom\phi$ we have
  \begin{equation}
    \label{eq:cap1:78bis}
    \frac {\rme^{\lambda(t-s)}}2\DistSquare{u_t}v-
    \frac 12\DistSquare{u_s}v\le
    \sfE\lambda{t-s}\left(\phi(v)-\phi(u_t)\right) .
    \tag{$\EVIname_\lambda^{\prime\prime}$}
  \end{equation}
  \end{enumerate}
Furthermore, the map $t\mapsto\phi(u_t)$ is nonincreasing (in particular it is right continuous). 

	The results can be extended down to $ t=0 $. More precisely, a curve $u:[0,+\infty) \to \overline{\Dom\phi}$ is a solution of $\EVI \AmbientSpace\DistName\phi\lambda$ according to Definition \ref{def:GFlow} (with the additional requirement that $ u \in C^0([0,+\infty);\AmbientSpace) $) if and only if it satisfies \eqref{eq:cap1:78} down to $ s=0 $ (with the additional requirements that $ t \mapsto \DistSquare{u_t} v \in L^1_{\rm loc}([0,+\infty))$ and $ t \mapsto \phi^-(u_t) \in L^1_{\rm loc}([0,+\infty)) $) and if and only if it satisfies \eqref{eq:cap1:78bis} down to $ s=0 $. Accordingly, the map $ t \mapsto \phi(u_t) $ is nonincreasing in $ [0,+\infty) $. Furthermore, if $ u_0 \in \Dom \phi $ then \eqref{eq:EVI} also holds at $ t=0 $, whereas in the case $ u_0 \not\in \Dom \phi $ both the l.h.s.\ and the r.h.s.\ are $ -\infty $. 
  \end{theorem}

One of the most important results of \cite{Muratori-SavareI} is Theorem 3.5 therein, which we recall below in a reduced version that only contains those properties we will exploit in the present paper. 

\begin{theorem}[Properties of $\EVIname$] 
  \label{thm:main1}
 Let $ \phi : \AmbientSpace \to (-\infty,+\infty] $ be a proper l.s.c.~functional. Let $u, u^1,u^2\in C^0([0,+\infty);\AmbientSpace)$ be solutions of
  $\EVI\AmbientSpace\DistName\phi\lambda$. Then the following claims hold.
  \begin{description}
  
  \item[$\boldsymbol \lambda$-contraction and uniqueness]
    \begin{equation}
    \label{eq:cap1:81}
    \Dist{u^1_t}{u^2_t}\le \rme^{-\lambda (t-s)}
    \Dist{u^1_s}{u^2_s}\quad
    \forevery t,s \ge 0: \, t>s . 
  \end{equation}
  In particular, for every $u_0\in \overline{\Dom\phi }$
  there is at most one solution $u$ of $\EVI \AmbientSpace\DistName\phi\lambda$ satisfying
  the initial condition $\lim_{t\down0}u_t=u_0$.
  
\item[Regularizing effects]
  \begin{gather}
 \text{$u$ is \emph{locally Lipschitz} in $(0,+\infty)$ and
   $u_t\in \DomainSlope\phi \subset \Dom\phi $
   for every $t>0$};  \label{eq: c24} \\
     \text{the map $ [0,+\infty)  \ni  t \mapsto \phi(u_t)$ is
       nonincreasing and (locally semi- in $(0,+\infty)$ if $\lambda<0$) convex};
     \label{eq:Cap1:58}\\
     \text{the map $ [0,+\infty)  \ni  t  \mapsto \rme^{\lambda t}
       \MetricSlope\phi{u_t}$ is nonincreasing and right continuous}. \label{eq:cap2:3}
   \end{gather}
   
   \item[A priori estimates] for every $v\in \Dom\phi $ and every $ t > 0 $  
    \begin{equation}
        \label{eq:2}
        \frac {\rme^{\lambda t}}2\DistSquare{u_t}v+
        \sfE\lambda t \left( \phi(u_t)-\phi(v) \right) +\frac {\left(\sfE \lambda t\right)^2}2\MetricSlopeSquare\phi{u_t}\le
        \frac 12\DistSquare{u_0}v  .
      \end{equation} 

    \item[Asymptotic expansions as $ \boldsymbol{ t\downarrow0 }$] 
      if $u_0\in \DomainSlope\phi $ and $\lambda\le 0$, then for every $v\in \Dom\phi $ and every $t\ge0$ 
      \begin{equation}
        \label{eq:3}
        \frac {\rme^{2\lambda t}}2\DistSquare{u_t}v-
        \frac 12\DistSquare{u_0}v\le \sfE{2\lambda} t \left( \phi(v)-\phi(u_0) \right) +
        \frac {t^2}2\MetricSlopeSquare\phi{u_0}.
      \end{equation}
      The functional $ x \mapsto \phi(x) - \frac{\lambda}{2} \DistSquare x o $ is linearly bounded from below for all $ o \in \Dom \phi $, and for every $ u_0 , v  \in \Dom\phi $ and every $ t \ge 0 $ 
        \begin{equation}
        \label{eq:3-lessreg}
        \frac {\rme^{\lambda t}}2\DistSquare{u_t}v-
        \frac 12\DistSquare{u_0} v \le  \sfE{\lambda} t  \left(\phi(v)-\phi(u_0)\right) + 2 \rme^{-\lambda t} \int_0^t \rme^{2\lambda r} \left( \phi(u_0) - \phi_{\sfE{\lambda}{r}}(u_0) \right) \d r .   
      \end{equation}

  \item[Right, left limits and energy identities]
  for every $t>0$ the {\emph{right limits}}
  \begin{equation*}
    \label{eq:Cap12:23}
    |\dot u_{t+}|:=\lim_{h\down0}\frac{\Dist{u_{t+h}}{u_t}}h,\quad
    \frac{\d}{\d t}\phi(u_{t+}):=
    \lim_{h\down0}\frac{\phi(u_{t+h})-\phi(u_t)}h
  \end{equation*}
  exist and are finite, satisfy
  \begin{equation}
      \label{eq:Cap12:24}
      \frac{\d}{\d t}\phi(u_{t+})=-|\dot u_{t+}|^2=
      -\MetricSlopeSquare\phi{u_t}=
      -\lMetricSlopeSquare\phi{u_t}=
      -\GSlopeSquare\lambda\phi{u_t}
    \end{equation}
    and define a right-continuous map. If in addition $ u_0 \in \DomainSlope\phi $ the same holds at $ t=0 $, otherwise all the terms in \eqref{eq:Cap12:24} are $ -\infty $. 
  
Moreover, there exists an at most countable set $\mathcal C\subset (0,+\infty)$ such that analogous identities for the \emph{left limits} hold in $ (0,+\infty)\setminus\mathcal C$, while in $ \mathcal{C} $ the latter hold upon replacing $\MetricSlope\phi{u_t} $, $\lMetricSlope{\phi}{u_t}$ and $ \GSlope\lambda\phi{u_t} $ with $  \lim_{h\downarrow 0} \MetricSlope\phi{u_{t-h}} $, $  \lim_{h\downarrow 0} \lMetricSlope\phi{u_{t-h}} $ and $ \lim_{h\downarrow 0} \GSlope\lambda\phi{u_{t-h}} $, respectively.

  \item[Stability]
    if $ \{u^n\}_{n \in \N} \subset C^0([0,+\infty);\AmbientSpace)$ is a sequence of solutions of $\EVI\AmbientSpace\DistName\phi\lambda$
    complying with $\lim_{n \to \infty} \Dist{u^n_0}{u_0}=0$, then 
    \begin{gather}\label{eq:200}
      \lim_{n \to \infty}  \Dist{u^n_t}{u_t}  = 0 \quad \forevery t \ge 0 , \\
      \label{eq:cap2:16}
      \lim_{n \to  \infty}\phi(u_t^n)=\phi(u_t) \quad \forevery t>0,\\
      \label{eq:80}
      \lim_{n\to\infty}\MetricSlope{\phi}{u_t^n}=\MetricSlope{\phi}{u_t}
      \quad \forevery t\in (0,+\infty)\setminus\mathcal C.
    \end{gather} 
    Moreover, \eqref{eq:200}, \eqref{eq:cap2:16}, \eqref{eq:80} occur {\emph{locally uniformly}} in $ [0,+\infty) $, $ (0,+\infty) $, $ (0,+\infty)\setminus\mathcal C $, respectively, and 
    \begin{equation*}\label{eq:80-bis}
    \MetricSlope{\phi}{u_t} \le \liminf_{n\to\infty} \MetricSlope{\phi}{u_t^n} \le \limsup_{n\to\infty} \MetricSlope{\phi}{u_t^n} \le \lim_{s \uparrow t} \MetricSlope{\phi}{u_s} \quad \forevery t \in \mathcal{C} .
    \end{equation*}
  \end{description}
\end{theorem}
 
 The next result corresponds to \cite[Corollary 3.8]{Muratori-SavareI}, and ensures that the images of solutions of $ \EVI \AmbientSpace\DistName\phi\lambda $ can always be merged to form a gradient flow. 
\begin{proposition}[Construction of \EVIshort\lambda-gradient flows]\label{cor:gf} 
	Let $\phi : \AmbientSpace \rightarrow (-\infty,+\infty] $ be a proper l.s.c.~functional and $ D_0 \subset \overline{\Dom\phi} $. Suppose that for every 
	$u_0\in D_0 $ there exists a solution $u$ of $\EVI \AmbientSpace\DistName\phi\lambda$ such that
	$\lim_{t\downarrow 0} \Dist{u_t}{u_0}=0$.
	If we set
	\begin{equation*}
	\label{eq:30}
	D:=\bigcup_{t\ge 0, \, u_0\in D_0}\left\{u_t: \ u \text{ is the solution of \eqref{eq:EVI} starting from $u_0$} \right\},
	\end{equation*}
	then there exists a unique \EVIshort\lambda-gradient flow  $\FlowName_t:D\to D$ of $\phi$
	according to Definition \ref{def:GFlow}. If in addition $\phi$ has complete sublevels, then
	$\FlowName_t$ can be extended by density to become an \EVIshort\lambda-gradient flow in $\overline D$.
\end{proposition}
A property that we will often exploit in the subsequent sections is the following, whose proof is given in \cite[Proposition 3.6]{Muratori-SavareI}. 
\begin{proposition}[Equivalence of slopes]\label{char-slope}
	Let $\phi : \AmbientSpace \rightarrow (-\infty,+\infty] $ be a proper l.s.c.~functional which admits an \EVIshort\lambda-gradient flow in $ D \not \equiv \emptyset $.
	Then, for every $x \in D$ that is not isolated, we have
	\begin{equation}\label{eq:slopes-semi}
	\underset{ \substack{  y \to x  \\ y \in D \cap \DomainSlope{\phi} }
	}{  \limsup  } \, \frac{\left( \phi(x) - \phi(y)
		\right)^+}{\Dist{x}{y}} =
	\MetricSlope\phi x=
	\lMetricSlope\phi x=\GSlope{\lambda}{\phi}{x} . 
	\end{equation}
	Otherwise, we have $ \MetricSlope\phi x = \lMetricSlope\phi x = \GSlope{\lambda}{\phi}{x} = 0 $.
\end{proposition}

Note that \eqref{eq:slopes-semi} is related to the fact that a gradient flow w.r.t.~$ \DistName $ turns out to be a gradient flow also w.r.t.~$ \lDistName $ (see \cite[Theorem 3.9]{Muratori-SavareI}).
 
\begin{remark}[The domain of an \EVIshort\lambda-gradient flow]
    \label{rem:D}
If $\phi$ has complete sublevels, the above Proposition shows that it is not restrictive to suppose that the domain $D$ of
existence of an \EVIshort\lambda-gradient flow 
is a closed, invariant subset of $\AmbientSpace$. 
By defining a new functional $\varphi:=\phi+
\mathrm I_D$, where
\begin{equation*}
    \label{eq:indicator}
    \mathrm I_D(x):=
    \begin{cases}
        0&\text{if }x\in D,\\
        +\infty&\text{if }x\notin D,
    \end{cases}
\end{equation*}
we easily check that 
$\varphi$ is a proper functional with complete sublevels and $(\FlowName_t)_{t\ge0}$
is also an \EVIshort\lambda-gradient flow of $\varphi$
defined on the closure of its domain
$\overline{\Dom{\varphi}}$, i.e.~$\varphi$ generates
an \EVIshort\lambda-gradient flow according to Definition
\ref{def:GFlow}.
We can also easily characterize the slope of $\varphi$ 
since 
\begin{equation*}\label{eq-slope-sh}  
\MetricSlope {\varphi}{x} = \PlainSlope{\phi}(x)+
\mathrm I_D(x)\quad \forevery x \in \AmbientSpace ,
\end{equation*}
 thanks to \eqref{eq:slopes-semi}.
These facts suggest that it is not restrictive to 
consider the case when $D=\overline{\Dom\phi}$
and $\phi$ generates
an \EVIshort\lambda-gradient flow, as we will often assume in the following.
\end{remark}

\smallskip 
There is a strong connection between gradient flows and (approximate) convexity, which was first established in \cite[Theorem 3.2]{Daneri-Savare08} and then extended in \cite[Theorem 3.10]{Muratori-SavareI}.

\begin{theorem}[$\EVIshort\lambda$-gradient flows and $\lambda$-convexity] \label{thm:Daneri}
	Let $\phi : \AmbientSpace  \rightarrow (-\infty,+\infty] $ be a proper l.s.c.~functional that admits an \EVIshort\lambda-gradient flow in $D\subset \overline{\Dom\phi}$. Then the following hold: 
	\begin{enumerate}[\upshape (1)]
		\item \label{e-a} if $ x_0, x_1 \in D \cap \Dom{\phi} $, $ \vartheta,\eps \in (0,1) $ and $\Gdc_{\vartheta,\eps} \in D $ is a $(\vartheta,\eps)$-intermediate point between $ x_0 $ and $ x_1 $,
		\begin{equation*}
		\label{eq:94}
		\phi(\FlowName_t(\Gdc_{\vartheta,\eps})) \le (1-\vartheta)\phi(x_0)+\vartheta\phi(x_1)
		-\frac 12 \left(\lambda-\frac{\eps^2}{\sfE{\lambda}t}\right)\vartheta(1-\vartheta) \, \DistSquare{x_0}{x_1} \quad \forevery t>0; 
		\end{equation*}
		\item \label{e-b} if $D$ is an approximate length subset then $\phi$
		is approximately  $\lambda$-convex in $D$;
		\item \label{e-c} if $x_0,x_1 \in D \cap \Dom\phi$ and $\Gdc \in \GeoCon D{x_0}{x_1}$,
		then $\Gdc\in \GeoConPhi D\lambda{x_0}{x_1}$; in particular, if
		for every $x_0,x_1\in D\cap\Dom\phi$ the set $\GeoCon D{x_0}{x_1}$
		is nonempty, then $\phi$ is strongly $\lambda$-convex in $D$.
	\end{enumerate}
\end{theorem}

Having in mind the energy identities \eqref{eq:Cap12:24}, it is natural to introduce the following notions.  
\begin{definition}[EDI and curves of maximal slope]\label{def: max-slope}
	Let $\phi : \AmbientSpace \rightarrow (-\infty,+\infty] $ be a proper l.s.c.~functional and $ v \in  \AC^2_{\rm loc}([0,+\infty);\AmbientSpace) $. We say that $v$ satisfies the \emph{Energy Dissipation Inequality (EDI)} from $t=0$ if
	\begin{equation}
	\label{eq:17}
	v_0\in \Dom\phi,
	\quad
	\int_0^t \left(\frac12\MDS vr	+\frac 12\MetricSlopeSquare\phi{v_r}\right) \d r+\phi(v_t) \le \phi(v_0) \quad \forevery t>0 ,
	\tag{EDI}
	\end{equation}
	and we say that $v$ is a \emph{curve of maximal slope} if the map $t\mapsto \phi(v_t)$ is locally absolutely continuous in $ [0,+\infty) $ and 
	\begin{equation} 
	\label{eq:cap2:20}
	\frac {\d}{\d t}\phi(v_t)\le -\frac12\MDS vt
	-\frac 12\MetricSlopeSquare\phi{v_t}\quad
	\text{for $\Leb 1$-a.e.\ $t>0$}.
	\end{equation}
	
\end{definition}

We will simply say that $v$ is an EDI-curve w.r.t.~$ \phi $ if it complies with \eqref{eq:17}.

Upon integrating \eqref{eq:cap2:20}, it is plain that a curve of maximal slope in particular satisfies \eqref{eq:17}. Conversely, an EDI-curve for which $t\mapsto \phi(v_t)$ is locally absolutely continuous in $ (0,+\infty) $ is a curve of maximal slope. Note that \eqref{eq:cap2:20} is in fact equivalent to the identity
\begin{equation*}
\label{eq:cap2:20-equality}
\frac {\d}{\d t}\phi(v_t) = - \MetricSlopeSquare\phi{v_t} = - \MDS vt \quad
\text{for $\Leb 1$-a.e.\ $t>0$}.
\end{equation*}
For more details, including a more general formulation valid for initial data $ v_0 \notin \Dom\phi $, see \cite[Section 4]{Muratori-SavareI}.

We recall that if $ \phi $ is quadratically bounded from below,
its sublevels are compact in every closed ball of $ \AmbientSpace $,
and the metric slope $ \PlainSlope{\phi} $ is lower semicontinuous,
then for every $ v_0 \in \Dom\phi $ an EDI-curve w.r.t.~$ \phi $
starting from $ v_0 $ exists
(see the proof of \cite[Theorem~2.3.3, formula~(2.3.4)]{AGS08};
the result also holds under weaker assumptions,
e.g.~by replacing the metric compactness of sublevels
with coercivity w.r.t.~an auxiliary weaker topology,
see \cite[Section~2.1 and Remark~2.1.4]{AGS08}).

It is apparent that, thanks to the energy identities \eqref{eq:Cap12:24}, a solution of $\EVI\AmbientSpace\DistName\phi\lambda$ is also a curve of maximal slope (in particular an {EDI}-curve). On the other hand, it was shown in \cite[Theorem 4.2 and Remark 4.3]{Muratori-SavareI} that in fact the two notions coincide whenever $ \phi $ admits an \EVIshort\lambda-gradient flow.

\begin{theorem}[{EDI-curves} and \EVIshort\lambda-gradient flows]\label{thm:MaxSlopeAreGFlows}
Let	$ v \in  \AC^2_{\rm loc}([0,+\infty);\AmbientSpace) $ be a curve that satisfies \eqref{eq:17} w.r.t.~a proper l.s.c.~functional $ \phi: \AmbientSpace \to (-\infty,+\infty] $.
	Suppose in addition that the \EVIshort\lambda-gradient flow $\FlowName_t $ of $\phi$ exists in a subset
	$D\subset \overline{\Dom\phi}$ that contains the image of $ v $. Then $v_t=\Flow t{v_0}$ for every $t\ge0$.
\end{theorem}

\subsection{Ekeland relaxation of the Minimizing Movement scheme}\label{ekeland-move}

By resorting to Ekeland's variational principle (see e.g.~\cite[Theorem 2.8]{Muratori-SavareI}), it was shown in \cite[Section 5]{Muratori-SavareI} that it is always possible to approximate an $ \EVIshort \lambda $-gradient flow (regardless of coercivity hypotheses) through a \emph{discrete} scheme that mimics the celebrated \emph{Minimizing Movement} approach originally due to De Giorgi \cite{DeGiorgi93}. Let us give a brief overview. 

\begin{definition}[Moreau--Yosida--Ekeland resolvent] \label{def:MYE-resolvent}
	Let $\phi:\AmbientSpace\to(-\infty,+\infty]$ be a proper functional. Given $ x \in \AmbientSpace $, $\tau>0$ and $\eta\ge0$, we let $\Resolvent\taueta x$ denote the (possibly empty) set of points
	$x_\taueta\in \Dom\phi$ characterized by the following two conditions:
	$$
		\begin{aligned}
		\label{eq:cap1:90bis}
		\frac1{2\tau}\DistSquare {x_{\tau,\eta}}x+\phi(x_{\tau,\eta})
		&\le\frac1{2\tau}\DistSquare yx+ \phi(y)
		+\frac\eta2\Dist {x_\taueta}x\,\Dist y{x_{\tau,\eta}}
		\quad
		\forevery y\in \AmbientSpace ,\\
		\label{eq:cap1:90}
		\frac1{2\tau}\DistSquare {x_{\tau,\eta}}x+\phi(x_{\tau,\eta})
		&\le \phi(x).
		\end{aligned}
	$$
\end{definition}

Note that $ \eta=0 $ corresponds to the case of an exact \emph{minimizer} attaining the infimum in the quadratic Moreau--Yosida regularization \eqref{eq:1}. In particular, $\Resolvent\taueta x$ (when $\eta>0$) is a very useful substitute  for $\Resolvent{\tau,0}x$ if the latter set is empty.

If $ \phi $ is \emph{not} quadratically bounded from below then the infimum in \eqref{eq:1} is $-\infty $ for all $ \tau>0 $, so that the above approximation is not very meaningful. On the other hand, if $ \phi $ is quadratically bounded from below 
it is readily seen that for every $ \eta \ge 0 $ and $ \tau, \sigma  \in (0,\tau_o) $ s.t.~$ \tau<\sigma $ and $x_{\taueta}\in \Resolvent{\taueta}x$ we have
\begin{equation}
\label{eq:85}
\DistSquare{x_\taueta}x\le \frac{2\tau\sigma}{\sigma-\tau}
\left(\phi(x)-\phi_{\sigma}(x)\right), \quad
\lim_{\tau\downarrow0} \Distphi{x_\taueta}x=0 \quad \text{provided } x \in \Dom{\phi},
\end{equation}
where $ \DistName_\phi $ stands for the reinforced distance 
$$
\DistName_\phi (x,y) := \Dist{x}{y} + \left| \phi(x)-\phi(y) \right| \quad \forevery x,y \in \Dom{\phi} .
$$

Ekeland's variational principle ensures that, under a mild completeness requirement, the sets $\Resolvent\taueta x$ are indeed nonempty (the proof is given in \cite[Theorem 2.10]{Muratori-SavareI}). 
\begin{theorem}[Moreau--Yosida--Ekeland resolvent and slopes] 
	\label{le:slope_by_Ekeland}
	Let $\phi:\AmbientSpace\to(-\infty,+\infty]$ be a proper functional and $ x \in \AmbientSpace $, $ \tau>0 $, $ \eta\ge 0 $. Then every
	$x_\taueta\in \Resolvent\taueta x$ belongs to $\DomainSlope\phi$ and satisfies the bound
	\begin{equation}
	\label{eq:cap1:4}
	\MetricSlope\phi{x_\taueta}\le
	\GSlope{- \frac 1  \tau}\phi{x_\taueta}\le 
	\left(1+\tfrac \eta 2 \tau\right)\frac{\Dist {x_\taueta}x}\tau.
	\end{equation}
	If moreover $\phi$ has complete sublevels (thus it is
	l.s.c.) and is quadratically bounded from below
	according to \eqref{eq:cap1:13},
	then for every $x\in \Dom\phi $,
	$\tau\in (0,\tau_o)$ and $\eta>0$ the set 
	$\Resolvent\taueta x$ is nonempty.
	In particular, $\DomainSlope\phi $ is
	dense in $ ( \Dom\phi , \DistName_\phi ) $.
\end{theorem}

By applying recursively the resolvent $\PlainResolvent\taueta$, one can set up an appropriate iterative scheme that approximates minimizing movements. 
\begin{definition}[Ekeland relaxation of the Minimizing Movement scheme]
	\label{def:MMS}
 Let $\phi:\AmbientSpace\to(-\infty,+\infty]$ be a proper functional. Let us consider a ti\-me step $\tau>0$, a relaxation parameter $\eta\ge0$
	and a discrete initial datum $U^0_\taueta\in \Dom\phi $.
	A \emph{$(\tau,\eta)$-discrete minimizing movement} starting from $U^0_\taueta$
	is any sequence $ \big\{ U^n_\taueta \big\}_{n\in \N} \subset \Dom\phi$ such that
	\begin{equation*}
	\label{eq:74}
	U^n_\taueta\in \Resolvent\taueta {U^{n-1}_\taueta}\quad
	{\forevery n\in \N, \ n \ge 1} ,
	\end{equation*}
	i.e.~each $U^n_\taueta$ is a solution of
	the variational problem
		\begin{equation*}
		\label{eq:cap1:67a}
		\begin{gathered}
		\frac 1{2\tau}\DistSquare{U^{n}_\taueta}{U^{n-1}_\taueta}+
		\phi(U^n_\taueta) \le \frac 1{2\tau}\DistSquare
		V{U^{n-1}_\taueta}+\phi(V) +
		\frac \eta2 \Dist{U^n_\taueta}{U^{n-1}_\taueta}\, \Dist	V{U^n_\taueta} \\
		 \forevery V\in \Dom\phi 
		\end{gathered}
		\end{equation*}
		satisfying the further condition
		\begin{equation*}
		\label{eq:cap4:22a}
		\frac1{2\tau}\DistSquare{U^{n}_\taueta}{U^{n-1}_\taueta}+
		\phi(U^n_\taueta)\le
		\phi(U^{n-1}_\taueta) .
		\end{equation*}
	We let $\discrMM\taueta{U^0_\taueta}\subset \AmbientSpace^\N$ denote the
	collection of all the corresponding $ (\taueta) $-discrete minimizing movements that start from $U^0_\taueta$.
\end{definition}

In view of the above definition and Theorem \ref{le:slope_by_Ekeland}, it is immediate to deduce the following. 
\begin{corollary}[Existence of minimizing movements]\label{exi-mini}
	Let $\phi:\AmbientSpace\to(-\infty,+\infty]$ be a proper functional that has complete sublevels and is quadratically bounded from below. Let $ \tau \in (0,\tau_o) $ and $ \eta>0 $. Then $\discrMM\taueta{U^0_\taueta} $ is nonempty for every $ U^0_\taueta \in \Dom{\phi} $. 
	\end{corollary}

In order to make a $ (\taueta) $-discrete minimizing movement a one-parameter curve, we define its \emph{piecewise-constant interpolant} by setting
\begin{equation}
\label{eq:cap1:66}
\Pc U\taueta(t):= U^n_\taueta \quad \text{if } {\exists n \in \N, \, n \ge 1}: \, t \in \left((n-1)\tau,n\tau\right] , \quad \Pc U\taueta(0) := U^0_\taueta .
\end{equation}
Clearly such interpolation can be used for any sequence, not necessarily a minimizing movement.

\smallskip

In \cite[Lemma 5.3]{Muratori-SavareI}, the following crucial stability estimates were proved (a sort of discrete version of the energy identities \eqref{eq:Cap12:24}). 

\begin{proposition}[Discrete stability estimates] \label{lem:disc-stab} 
 Let $\phi:\AmbientSpace\to(-\infty,+\infty]$ be a proper functional and $ \tau>0 $, $ \eta\ge 0 $. Let $ U^0_\taueta \in \Dom{\phi}  $ and $ \big\{ U^n_\taueta \big\}_{n\in \N} \in \discrMM\taueta{U^0_\taueta}$. Then for every {$n\in \N$, $n \ge 1$,} we have 
	\begin{subequations}
		\begin{align}
		\label{eq:5}
		\left(1-\tfrac\eta2 \tau\right)\MetricSlope\phi{U^n_\taueta} & \le
		\frac{\Dist{U^n_\taueta}{U^{n-1}_\taueta}}{\tau}.
		\intertext{If in addition $ \phi $ is approximately $ \lambda $-convex, we also have}  
		\label{eq:6}
		\left(1-\tfrac {\eta-\lambda}2 \tau\right)\frac{\DistSquare{U^n_\taueta}{U^{n-1}_\taueta}}\tau
		&\le \phi(U^{n-1}_\taueta)-\phi(U^n_\taueta),\\
		\label{eq:cap4:2a}
		\left(1+(\lambda-\eta)\tau\right)\frac{\Dist{U^n_\taueta}{U^{n-1}_\taueta}}{\tau}
		&\le \MetricSlope\phi{U^{n-1}_\taueta}, \quad
		\left(1-\lambda'\tau \right) \MetricSlope\phi{U^n_\taueta}
		\le \MetricSlope\phi{U^{n-1}_\taueta} ,
		\end{align}
	\end{subequations}
	where $\lambda'$ is any number larger than or equal to $ \eta\big(1+\tfrac { \lambda^+}2 \tau\big)-\lambda$. 
\end{proposition}

Upon introducing the notations 
\begin{equation} \label{eq:46} 
\gamma:=2\eta-3\lambda, \quad t_\tau:=\min\left\{k\tau: \, k\in \N , \ k\tau\ge t  \right\} \quad \forevery t\ge0 ,
\end{equation}
we finally state a key result that quantifies the distance between gradient flows and discrete movements satisfying the estimates of Proposition \ref{lem:disc-stab} up to a small perturbation (for the corresponding proof see \cite[Theorem 5.5]{Muratori-SavareI}). 

\begin{theorem}[Uniform error estimate]\label{lem:Error-est-approx}
	Let $ \phi: \AmbientSpace \to (-\infty,+\infty] $ be a proper l.s.c.~functional and $ \lambda \le 0 $. Let the following assumptions hold: 
	\begin{enumerate}[\upshape (1)]
		\item  the \EVIshort\lambda-gradient flow $\FlowName_t$ of $ \phi $ exists in $D \not \equiv \emptyset $; 
		\item given $\tau>0$, $\eta\ge0$ and $ \eps\ge0 $
		such that $ 4\gamma\tau \le  1 $,
		the sequence $ \big\{ U^n_\taueta \big\}_{n\in \N} \subset D \cap \DomainSlope{\phi}  $ satisfies, for all {$ n \in \N $, $ n \ge 1 $},
		\begin{equation} \label{eq:10-est}
		\begin{aligned}
		\tau \left(1-\tfrac \eta 2 \tau \right)^2 \MetricSlopeSquare\phi{U_\taueta^n}  \le & \,
		\frac{\DistSquare{U_\taueta^n}{U_\taueta^{n-1}} } \tau +\eps  ,  \\
		\left(1-\tfrac {\eta-\lambda}2 \tau\right) \frac{\DistSquare{U_\taueta^n}{U_\taueta^{n-1}}} \tau \le & \,
		\phi(U_\taueta^{n-1}) -	\phi(U_\taueta^{n}) +\eps  .
	\end{aligned}
		\end{equation} 
	\end{enumerate} 
	Then, for every $ u_0 \in D $, the following error estimate holds: 
	\begin{equation} \label{eq:24:epsilon}
	\Dist{\FlowName_{t}(u_0)}{\Pc U\taueta(t)}
	\le \rme^{-\lambda t} \Dist{u_0}{U^0_\taueta}  + \left( \sqrt{\tau
		t_\tau} + t_\tau - t \right) \rme^{\gamma t_\tau}
	\MetricSlope\phi{U^0_\taueta} +
	2\sqrt{\frac{\eps}{\tau} t_\tau \, \sfE{2 \gamma}{t_\tau} } \quad \forevery t>0 .
	\end{equation}
	More generally, in order for \eqref{eq:24:epsilon} to hold for a fixed $ t>0 $, it suffices to require the validity of \eqref{eq:10-est} for all {$ n \in \N $, $ n \ge 1 $,} s.t.~$ (n-1)\tau < t $. 
\end{theorem}

\subsection[${\Gamma}$-convergence and gradient flows]{$\boldsymbol{\Gamma}$-convergence and gradient flows}\label{GCGF}

Let us briefly recall some classical notions in $ \Gamma
$-convergence, that we will need in the sequel (a standard reference
is provided by the monograph \cite{DalMaso93}). Given a sequence of
functionals $ \phi^h : \AmbientSpace \rightarrow (-\infty,+\infty] $,
$h\in \N$, one can define the following quantities:
\begin{equation}\label{gamma-conv}
\begin{gathered}
\underset{h\to\infty}{\Gamma(\AmbientSpace,\DistName)\text{-}\liminf}\,\phi^h\,(x) := \lim_{r\downarrow 0} \, \liminf_{h \to \infty} \inf_{y \in \AmbientSpace : \, \Dist{y}{x} < r} {\phi^h}(y)  \quad \forevery x \in \AmbientSpace , \\
\underset{h\to\infty}{\Gamma(\AmbientSpace,\DistName)\text{-}\limsup}\,\phi^h\,(x) := \lim_{r\downarrow 0} \, \limsup_{h \to \infty} \inf_{y \in \AmbientSpace : \, \Dist{y}{x} < r} {\phi^h}(y) \quad \forevery x \in \AmbientSpace . 
\end{gathered}
\end{equation}
The sequence $ \{ \phi^h \}_{h \in \N} $ is said to \emph{$
	\Gamma(\AmbientSpace,\DistName) $-converge} to some limit functional
$ \phi^\infty : \AmbientSpace \rightarrow (-\infty,+\infty] $ 
if
\begin{equation}\label{DefGC}
	\underset{h\to\infty}{\Gamma(\AmbientSpace,\DistName)\text{-}\liminf}\,\phi^h\,(x) = \underset{h\to\infty}{\Gamma(\AmbientSpace,\DistName)\text{-}\limsup}\,\phi^h\,(x) =: \underset{h\to\infty}{\Gamma(\AmbientSpace,\DistName)\text{-}\lim}\,\phi^h\,(x) = \phi^\infty(x) \quad \forevery x \in \AmbientSpace . 
\end{equation}
Note that the quantities in \eqref{gamma-conv} are defined pointwise, and that the infima therein are always taken over the whole of $ \AmbientSpace $. Accordingly, given a subset $ Y \subset \AmbientSpace $, we say that $ \{ \phi^h \}_{h \in \N} $ $ \Gamma(\AmbientSpace,\DistName) $-converges to $ \phi^\infty $ in $ Y $ if \eqref{DefGC} holds for every $ x \in Y $ (if $ Y = \{x\} $ we also say that $ x $ is a point of $ \Gamma(\AmbientSpace,\DistName) $-convergence); in the sequel, $ \Gamma(\AmbientSpace,\DistName) $-convergence will often be required only in suitable subsets of $ \AmbientSpace $, such as $ \Dom{\phi^\infty} $ or $ \DomainSlope{\phi^\infty} $. It is readily seen that both the $ \Gamma(\AmbientSpace,\DistName) $-$ \liminf $ and the $ \Gamma(\AmbientSpace,\DistName) $-$ \limsup $ are lower semicontinuous functionals; in particular, if \eqref{DefGC} holds in the whole of $ \AmbientSpace $, then $ \phi^\infty $ is necessarily lower semicontinuous.

Given $ x \in \AmbientSpace $, in agreement with a standard terminology we say that $ \{ x^h \}_{h \in \N} \subset \AmbientSpace $ is a \emph{recovery sequence} for $ \{ \phi^h \}_{h \in \N} $ with respect to $ \phi^\infty(x) $ if 
$$
\lim_{h\to\infty} \Dist{x^h}{x} = 0 \quad \text{and} \quad \lim_{h\to\infty} \phi^h(x^h) = \phi^\infty(x) .
$$
We stress that, even in this case of $\Gamma$-convergence in $Y$, recovery sequences need not belong to $ Y $.
In fact \eqref{DefGC} is satisfied if and only if for every {$ x \in \AmbientSpace $} there exists a recovery sequence for $ \phi^h $ w.r.t.~$ \phi^\infty({x}) $ and {\emph{every}} sequence $ {x}^h $ converging to $ x $ complies with
$$
{\liminf_{h \to \infty} \phi^h(x^h) \ge \phi^\infty(x)} .
$$
This is the so-called \emph{sequential notion} of $ \Gamma $-convergence. More generally, we have:
$$
\begin{gathered}
\underset{h\to\infty}{\Gamma(\AmbientSpace,\DistName)\text{-}\liminf}\,\phi^h\,(x)  \ge \phi^\infty(x) \quad \Leftrightarrow \quad \liminf_{h\to\infty} \phi^h(x^h) \ge \phi^\infty(x)  \quad \forevery x^h : \, \lim_{h\to\infty} \Dist{x^h}{x} = 0 ,  \\
\underset{h\to\infty}{\Gamma(\AmbientSpace,\DistName)\text{-}\limsup}\,\phi^h\,(x)  \le \phi^\infty(x) \quad \Leftrightarrow \quad \exists x^h : \quad \lim_{h\to\infty} \Dist{x^h}{x} = 0 \quad \text{and} \quad  \limsup_{h\to\infty} \phi^h(x^h) \le \phi^\infty(x)  . 
\end{gathered}
$$

We close this subsection with two crucial results that will be exploited several times in the next sections. The first one yields a uniform bound from below on the exit time of  the flows $ \FlowName^h_t(u_0^h) $ from balls, where {$ u_0^h \in \Dom{\phi^h} $} is any sequence converging to $x \in \AmbientSpace $, under the assumption that both the  $\Gamma(\AmbientSpace,\DistName)$-$\liminf$ and the $\Gamma(\AmbientSpace,\DistName)$-$\limsup$ of $ \phi^h_{} $ at $x  $ be finite. The second one, under the same assumption, provides a uniform quadratic bound from below on the functionals $ \phi^h $.

\begin{lemma}[Uniform exit time from balls]\label{lem:uniform-time}
Let $\phi^h : \AmbientSpace \rightarrow (-\infty,+\infty] $, $ h \in {\N} $, be a sequence of proper l.s.c.~functionals generating the $ \EVIshort\lambda $-gradient flows $ \FlowName^h $.
Let $ u_0^h,u_0 \in \AmbientSpace $ satisfy 
\begin{equation}\label{gamma-liminf-limsup1}
 \Gamma(\AmbientSpace,\DistName)\text{-}\liminf\,\phi^h_{}\,(u_0) > - \infty,\quad 
 \lim_{h\to\infty} \Dist{u_0^h}{u_0} = 0,\quad \limsup_{h\to\infty} \phi^h(u_0^h) < + \infty,
\end{equation}
and let 
$ \mathsf t^h $ denote the following quantity:
\begin{equation*}\label{def-unif-time}
\mathsf t^h(r) : = \sup \left\{ t > 0  : \ \Dist{\FlowName^h_s(u_0^h)}{u_0^h} \le r  \quad \forevery s \in [0,t) \right\},\quad \forevery r>0.
\end{equation*}
Then 
$ \inf_{h \in \N} 
\mathsf t^h(r)>0$ for every $r>0.$
\end{lemma}
\begin{proof}
By virtue of the $ \Gamma(\AmbientSpace,\DistName) $-$\liminf $ condition in \eqref{gamma-liminf-limsup1}, there exists $ r_0>0 $ such that 
\begin{equation}\label{eq: liminf-0}
I_0 := \liminf_{h \to \infty} \inf_{v \in\AmbientSpace, \, \Dist{v}{u_0^h} \le r_0 } \phi^h(v) > - \infty . 
\end{equation}
Given any $ r \in ( 0, r_0] $, suppose by contradiction that $ \lim_{h \to \infty} \mathsf t^h(r) = 0 $ along a subsequence that for convenience we 
keep denoting by $ \mathsf t^h(r) $. 
Because each $t\mapsto \FlowName_t^h(u^h_0)$ 
is a continuous curve, it follows that $ \Dist{\bar u^h}{u_0^h} = r $, where
$\bar u^h:=\FlowName^h_{\mathsf t^h(r)}(u_0^h)$.
As a consequence, inequality \eqref{eq:cap1:78bis} evaluated at $ s=0 $ and $ t \equiv \mathsf t^h(r) $  with  $ \phi \equiv \phi^h $ and $ v\equiv u_0^h$   yields 
\begin{equation}\label{eq:evi-abs}  
\frac {\rme^{\lambda \mathsf t^h(r)}}2 r^2 \le
\sfE \lambda{\mathsf t^h(r)}\left(\phi^h(u_0^h)-\phi^h(\bar u^h)\right) ;
\end{equation}
by passing to the limit in \eqref{eq:evi-abs} as $ h \to \infty $ and exploiting \eqref{eq: liminf-0} along with the fact that $  \limsup_{h \to \infty} \phi^h(u_0^h) < + \infty $,
we easily get a contradiction as the l.h.s.~converges to $ r^2/2 $ whereas the r.h.s.~vanishes. For $ r>r_0 $ the conclusion simply follows by the monotonicity of $ r \mapsto \mathsf t^h(r) $.
\end{proof}
\begin{lemma}[Uniform quadratic lower bound]\label{lem:quad-bd-unif}
Let $\phi^h : \AmbientSpace \rightarrow (-\infty,+\infty] $, $ h \in {\N} $, be a sequence of proper l.s.c.~functionals 
 generating the $ \EVIshort\lambda $-gradient flows $ \FlowName^h $. 
If there exists $ o \in \AmbientSpace $ satisfying
\begin{equation*}\label{gamma-liminf-limsup}
\underset{h\to\infty}{\Gamma(\AmbientSpace,\DistName)\text{-}\liminf}\,\phi^h_{}\,(o) > - \infty \quad \text{and}\quad
 \underset{h\to\infty}{\Gamma(\AmbientSpace,\DistName)\text{-}\limsup}\,\phi^h_{}\,(o) < + \infty,
\end{equation*}
then the functionals $ x \mapsto \phi^h(x) - \frac{\lambda}{2}\DistSquare{x}{o} $ are uniformly linearly bounded from below, in the sense that \eqref{eq:cap1:13-lin} holds with $ \phi \equiv \phi^h - \frac{\lambda}{2}\DistSquare{\cdot}{o}  $ independently of $h\in\N$. In particular, we have
\begin{equation}\label{liminf-extra}
\underset{h\to\infty}{\Gamma(\AmbientSpace,\DistName)\text{-}\liminf}\,\phi^h\,(x)  \ge \phi_o - \ell_o \, \Dist{x}{o} + \frac{\lambda}{2}\DistSquare{x}{o}  \quad \forevery x \in \AmbientSpace,
\end{equation}
for suitable constants $ \phi_o <0 $ and $ \ell_o > 0 $. 
\end{lemma}
\begin{proof}
 In agreement with the notations of Lemma \ref{lem:uniform-time}, let us set $u_0:=o$ and
select points $u_0^h\in \Dom{\phi^h}$ satisfying 
\eqref{gamma-liminf-limsup1};
we also  fix $ r_0>0 $ so small that \eqref{eq: liminf-0} is fulfilled, and set $ \underline{\mathsf t} := \inf_h \mathsf t^h(r_0)>0 $. We know that 
$$ 
\sup_{h \in \N} \Dist{ u_{\underline{\mathsf t}}^h }{ o } \le R_0 , \quad \sup_{h \in \N} \phi^h(u_{0}^h) \le M_0 , \quad \inf_{h \in \N} \phi^h({u_{\underline{\mathsf t}}^h}) \ge -m_1 ,
$$
for some positive constants $ R_0,M_0,m_1 $. The a priori estimate \eqref{eq:2} evaluated at $ t \equiv \underline{\mathsf t} $, with $ \phi \equiv  \phi^h $ and $ v\equiv u_0^h $, in particular yields 
\begin{equation*}\label{eq:evi-abs-2}  
\MetricSlopeSquare{\phi^h}{u_{\underline{\mathsf t}}^h} \le \frac{2}{\sfE\lambda{\underline{\mathsf t}}} \left( M_0+m_1 \right) = : S_0^2 .
\end{equation*}
In order to establish the claimed bound from below, it is enough to exploit the identity $ \MetricSlope{\phi^h}{u_{\underline{ \mathsf t}}^h} = \GSlope \lambda {\phi^h} {u_{\underline{\mathsf t}}^h} $ (recall \eqref{eq:Cap12:24}) as follows:  
\begin{equation*}\label{eq:evi-abs-3}
\begin{aligned}
  \phi^h(x) \ge & \, \phi^h({u_{\underline{\mathsf t}}^h}) - \MetricSlope{\phi^h}{u_{\underline{\mathsf t}}^h} \, \Dist x{u_{\underline{\mathsf t}}^h} +\frac\lambda 2 \DistSquare x{u_{\underline{\mathsf t}}^h} \\
 \ge &   - m_1 -  S_0 \left( \Dist x{o} + R_0 \right) +\frac\lambda 2 \left( \Dist x{u_{\underline{\mathsf t}}^h} \pm \Dist x{o} \right)^2 \\  
 \ge & \underbrace{ - m_1 - \frac{\lambda^-}{2} R_0^2 - S_0 R_0 }_{\phi_o} - \underbrace{\left(S_0+|\lambda|R_0\right)}_{\ell_o} \Dist{x}{o}  + \frac{\lambda}{2} \DistSquare{x}{o}  \quad\forevery x \in \AmbientSpace \text{ and } h \in \N .
\end{aligned} 
\end{equation*}
The above uniform lower bound immediately yields 
\eqref{liminf-extra}.
\end{proof}

\section{A characterization of the $ \boldsymbol{\Gamma} $-$ \boldsymbol{\limsup} $ inequality for the slope}\label{equiv-gamma} 

This section is devoted to proving a key result that, to some extent, relates $ \Gamma $-convergence of the slopes of $ \phi^h_{} $ to pointwise convergence of the Moreau--Yosida regularizations of $ \phi^h_{} $ (see 
Definition \ref{def:psi-yos}
and the precise statement below), which are
closely related to the slope
thanks to \eqref{p4} of Proposition 
\ref{prop:psi}. 
Such a result should be interpreted as an analogue, in the metric setting, of the equivalence between properties (\ref{Hc}) and (\ref{Gconv}) in Theorem \ref{Hilbert}. In fact we are able to treat general Moreau--Yosida regularizations as introduced in Subsection \ref{subsec:MYE}.
Properties (Y1) and (Y2) below
will also play a crucial role
in the corresponding asymptotic results for
the \EVIshort\lambda-gradient flows of
$\phi^h$. The possibility of replacing a condition on the slopes of $\phi^h$ (property (Y2)) by a condition on the behavior of the variational problems associated with the Yosida regularization is crucial in many applications, as we will see in Section \ref{sign-app}.

\begin{theorem}[$ \Gamma $-$ \limsup$ inequality for the slope and Moreau--Yosida regularizations]\label{thm-equiv-yos-psi}
Let $\psi$ be a Yosida nonlinearity, 
and let $\phi^h : \AmbientSpace \rightarrow (-\infty,+\infty] $, 
$ h \in \overline{\N} $, 
be a family of proper functionals
with complete sublevels. Let $x\in \DomainSlope{\phi^\infty}$
be a point of $\Gamma(\AmbientSpace,\DistName)$-convergence
of $\phi^h$ to $\phi^\infty$:
\begin{equation}\label{hyp1-ptwse-conv-limsup-phi-psi}
  \underset{h\to\infty}{\Gamma(\AmbientSpace,\DistName)\text{-}\lim}\,\phi^h_{}\,(x) = {\phi^\infty}(x) ,
\end{equation}
where  all the functionals $ \phi^h_{} $
satisfy the uniform $ \psi $-lower bound
\begin{equation}\label{eq:psi-bound-below-h}
 \phi^h_{}(y) 
 \ge - c - \taustar \, \psi\!\left( \frac{\Dist{y}{x}}{\taustar} \right) \quad \forevery y \in \AmbientSpace , \ \forevery h \in \overline{\N},
\end{equation} 
for some $ c,\taustar> 0 $,
i.e.~$\YosPsi\taustar\psi{\phi^h} x\ge -c$
for every $h\in \overline{\N}$ 
(see also the next Remark \ref{rem:uniform-psi-bound}).

\smallskip\noindent
If 
\begin{itemize} 
\item[\YA] 
the generalized Moreau--Yosida regularizations   comply with 
\begin{equation}\label{yos-psi-est}
\limsup_{\tau \downarrow 0} \frac{1}{\tau} \left(  \liminf_{h \to \infty} \YosPsi \tau \psi {\phi^h_{}} x - \YosPsi \tau \psi {\phi^\infty} x \right) \ge 0 ;
\end{equation}
\end{itemize}
\smallskip
then
\begin{itemize}
\item[\YB] 
the sequence $ \PlainSlope{\phi^h_{}} $ satisfies the $ \Gamma(\AmbientSpace,\DistName) $-$ \limsup $ inequality
\begin{equation}\label{hyp1-ptwse-conv-limsup-slope-psi}
\underset{h\to\infty}{\Gamma(\AmbientSpace,\DistName)\text{-}\limsup}\,\PlainSlope{\phi^h_{}}\,(x) \le {\PlainSlope{\phi^\infty}}(x).
\end{equation} 
\end{itemize}
Moreover,
there exists a joint recovery sequence $x^h \in 
\DomainSlope{\phi^h} $, $h\in \N$,
satisfying 
\begin{equation}
    \label{eq:recovery}
    x^h\to x,\quad 
    \phi^h(x^h)\to\phi^\infty(x),\quad 
    \limsup_{h \to \infty} \MetricSlope{\phi^h}{x^h} \le \MetricSlope{\phi^\infty}{x}
    \quad\text{as }h\to\infty.
\end{equation}
Conversely, 
if all the functionals 
$\phi^h$, for $h\in \N$,
generate an \EVIshort\lambda-gradient flow,
then \YB\ $\Rightarrow$ \YA,
so that they are in fact equivalent. Furthermore, in this case, \YB\ and \eqref{hyp1-ptwse-conv-limsup-phi-psi} directly yield a joint recovery sequence satisfying \eqref{eq:recovery}, without any completeness assumption on the sublevels of $\phi^h$.
\end{theorem}
Before presenting the proof of the above theorem, a few remarks are in order.
\begin{remark}
    \label{rem:gammalimsup-gamma}
    It is not difficult to check 
    that \eqref{yos-psi-est}
     entails the $ \Gamma(\AmbientSpace,\DistName) $-$ \liminf $ inequality for $ \phi^h_{} $ at $x$.
     Indeed, let $ x^h\in 
   \AmbientSpace$ be any sequence converging to $ x $. We have:
$$
\liminf_{h\to\infty} \phi^h(x^h) = \liminf_{h\to\infty} \phi^h(x^h) + \tau  \psi\!\left( \frac{\Dist{x^h}{x}}{\tau} \right)  \ge \liminf_{h\to\infty} \YosPsi \tau\psi{\phi^h_{}}x \quad \forevery \tau \in (0,\taustar] ,
$$
so that by \eqref{yos-psi-est} and \eqref{p3} it follows 
\begin{equation*}\label{usef-1}
\liminf_{h\to\infty} \phi^h(x^h)  \ge \limsup_{\tau \downarrow 0} \, \liminf_{h\to\infty} \YosPsi \tau\psi{\phi^h_{}}x \ge \lim_{\tau \downarrow 0} \YosPsi \tau\psi{\phi^\infty}x = \phi^\infty(x).
\end{equation*}
In particular, assuming 
\eqref{yos-psi-est},
condition \eqref{hyp1-ptwse-conv-limsup-phi-psi}
in the implication \YA\ $\Rightarrow$\ \YB\ 
could be substituted by
the $ \Gamma(\AmbientSpace,\DistName) $-$ \limsup $ inequality 
\begin{equation*}\label{yos-psi-gamma-ls}
\underset{h\to\infty}{\Gamma(\AmbientSpace,\DistName)\text{-}\limsup}\,\phi^h_{}\,(x) \le {\phi^\infty}(x).
\end{equation*}
\end{remark}
\begin{remark}[The validity of 
condition \eqref{eq:psi-bound-below-h}]
    \label{rem:uniform-psi-bound}
    If $\psi$ is a local Yosida nonlinearity, i.e.~$\xi_\infty<\infty$, then 
    condition
    \eqref{eq:psi-bound-below-h}
    is an immediate consequence of 
    the definition of $\Gamma$-$\liminf$ 
    and \eqref{hyp1-ptwse-conv-limsup-phi-psi}.
    
    Let us consider the 
    case when $\psi$ is global,
    $\underset{h\to\infty}{\Gamma(\AmbientSpace,\DistName)\text{-}\lim}\,\phi^h_{}=\phi^\infty$ in 
    $ \Dom{\phi^\infty}$
    and $\phi^h$ generates an \EVIshort\lambda-gradient flow
    for every finite index $h\in \N$;
    if $\lambda\ge0$
    or $\psi$ has at least a quadratic growth
    at infinity (i.e.~$\liminf_{\xi\to\infty}\psi(\xi)/\xi^2>0$)
    then 
    \eqref{eq:psi-bound-below-h}
    is always satisfied.

    In fact, 
    we can apply Lemma \ref{lem:quad-bd-unif}, which guarantees that 
for the choice $o:=x\in \Dom{\phi^\infty}$ there exist 
constants $ \phi_o<0 $ and $ \ell_o>0 $ such that
\begin{equation*}\label{eq-least-quad-1}
\phi^h(y) \ge \phi_o - \ell_o \, \Dist{y}{o} - \frac{\lambda^-}{2} \DistSquare{y}{o} \quad \forevery y \in \AmbientSpace , \ \forevery h \in \N ,
\end{equation*} 
which yields \eqref{eq:psi-bound-below-h}
if $\psi$ has quadratic growth or $\lambda^-=0$
(since $\psi(\xi)\ge a|\xi|-b$ for some 
$a,b>0$)
for a suitable choice of $c$ and $\taustar$.
The validity of \eqref{eq:psi-bound-below-h} with $ h = \infty $ 
then follows 
by the $\Gamma(\AmbientSpace,\DistName)$-convergence of $\phi^h$ to $\phi^\infty$.
\end{remark}
\begin{remark}[A qualified $\Gamma$-$\liminf$ inequality]
    \label{rem:interpretation}
    If we consider the special choice
    of Moreau--Yosida regularization
    $ \psi \equiv \mathrm I_{[0,1)} $,
    it is readily seen that \eqref{yos-psi-est} is equivalent to
\begin{equation}\label{yos-psi-est-special}
\liminf_{h \to \infty} \inf_{y \in \AmbientSpace : \, \Dist{y}{x} < \tau} {\phi^h}(y)  \ge  \inf_{y \in \AmbientSpace : \, \Dist{y}{x} < \tau} {\phi^\infty}(y) + o(\tau) ,
\end{equation}
at least along a vanishing subsequence $ \tau \equiv \tau_n $. Comparing \eqref{yos-psi-est-special} to \eqref{gamma-conv} and recalling that the r.h.s.~converges to $ \phi^\infty(x)$ as $ \tau \downarrow 0 $ by lower semicontinuity, we can refer to \eqref{yos-psi-est-special} as a \emph{qualified} $ \Gamma(\AmbientSpace,\DistName) $-$ \liminf $ {inequality}, in the sense that the remainder is $ o(\tau) $ and not just $ o(1) $.
\end{remark}

 \begin{proof}[Proof of Theorem \ref{thm-equiv-yos-psi}]
	Let us address each implication separately.
	
	\medskip
	\noindent{\bfseries Implication \boldmath\YA$\Rightarrow$\YB.}
First, let us introduce 
a Yosida nonlinearity $\tilde\psi\ge \psi$
in this way: if 
$\psi$ is global or $\lim_{\xi\uparrow\xi_\infty}\psi(\xi)=+\infty$
we just set $\tilde\psi=\psi$;
if $\psi$ is local and bounded on $[0,\xi_\infty)$,
we choose $\tilde \psi$ so that 
$\Dom{\tilde\psi}=[0,\xi_\infty)$ and 
$\lim_{\xi\uparrow\xi_\infty}{\tilde \psi}(\xi)=+\infty$.
Notice that condition \eqref{eq:psi-bound-below-h}
still holds for $\tilde\psi$ and
\eqref{yos-psi-est} yields
\begin{equation}\label{yos-tpsi-est}
\limsup_{\tau \downarrow 0} \frac{1}{\tau} \left(  \liminf_{h \to \infty} \YosPsi \tau {\tilde\psi} {\phi^h_{}} x - \YosPsi \tau \psi {\phi^\infty} x \right) \ge 0.
\end{equation}

Let us first observe that by Lemma \ref{unif-bound-T},
possibly modifying $c$ and $\taustar$, we can
find a radius $r>0$ such that 
\begin{equation*}
    \label{eq:improved-lower-bound}
    \YosPsi{\taustar}{\tilde\psi}{\phi^h}{x'}\ge -c
    \quad \forevery
    h\in \overline\N,\ 
    x'\in \OpenBall xr.
\end{equation*}
Let us now select a recovery sequence
$x^h\in \OpenBall xr\cap\Dom{\phi^h}$ such that 
$x^h\to x$ and $\phi^h(x^h)\to\phi^\infty(x)$.
Applying Corollary 
\ref{cor:estimate} with
$M:=\max(\sup_h \phi^h(x^h),c)$
we can find a
nondecreasing  function $ (0,\taustar)  \ni  \tau \mapsto \zeta(\tau) \in (0,\xi_\star)$, 
$\xi_\star=\xi_\infty\taustar$ 
such that 
$ \lim_{\tau \downarrow 0} \zeta(\tau) = 0 $ and 
\begin{equation}\label{psi-loc-inf}
\YosPsi \tau{\tilde\psi}{\phi^h_{}}{x^h}  = \inf_{y:\Dist{y}{x^h} \le  \zeta(\tau)} \phi^h(y) + \tau {\tilde\psi}\!\left( \frac{\Dist{y}{x^h}}{\tau} \right).
\end{equation}

If ${\tilde\psi}$ is local, it satisfies the coercivity condition 
$\lim_{\xi\uparrow\xi_\infty}{\tilde\psi}(\xi)=+\infty$, hence by virtue of  \eqref{eq:extra} 
the following holds: 
\begin{equation*}\label{eq:extra-proof}
	\text{for every  $\tau\in (0,\taustar/2]$ there exists $b=b(\tau)>0$ such that $ (1+2b(\tau))\frac{\zeta(\tau)}\tau < \xi_\infty $};
\end{equation*}
it is plain that if ${\tilde\psi}$ is instead global, then any constant $b>0$ will do. 

  We now claim that \eqref{yos-tpsi-est} is still satisfied if one replaces $ x $ with $x^h$ in the $ \liminf $. Indeed, the triangle inequality yields
\begin{equation}\label{f2}
\left|  \frac{\Dist{y}{x^h}}{\tau} -  \frac{\Dist{y}{x}}{\tau} \right| \le \frac{\Dist{x^h}{x}}{\tau} ;
\end{equation} 
moreover, we are allowed to take $ h $ so large (possibly depending on $ \tau $: from here on we will not mention it explicitly again) that $ \Dist{x^h}{x} \le b(\tau) \zeta(\tau) $ and 
\begin{equation}\label{eq:mod-cont-1}
\omega \! \left( \frac{\Dist{x^h}{x}}{\tau} \right) \le \tau,
\end{equation}
where $ \tau\le \taustar/2 $ 
and $ \omega(\cdot) $ is the modulus of continuity of $ {\tilde\psi} $ restricted to the compact interval $ [0,(1+b(\tau))\zeta(\tau)/\tau] \subset [0,\xi_\infty) $
(where ${\tilde\psi}$ is continuous).
Hence, by virtue of \eqref{psi-loc-inf}, \eqref{f2} and \eqref{eq:mod-cont-1} it follows that
\begin{equation}\label{psi-loc-inf-4}
\YosPsi \tau{\tilde\psi}{\phi^h_{}}{x^h} \ge 
 \inf_{\Dist{y}{x^h} \le  \zeta(\tau)} \phi^h(y) + \tau \left[ {\tilde\psi}\!\left( \frac{\Dist{y}{x}}{\tau} \right) - \tau \right] \ge \YosPsi \tau{\tilde\psi}{\phi^h_{}}{x} - \tau^2 
\end{equation}  
and thus
\begin{equation*}\label{ineq-xh-x}
\liminf_{h\to\infty} \YosPsi \tau{\tilde\psi}{\phi^h_{}}{x^h} \ge \liminf_{h\to\infty} \YosPsi \tau{\tilde\psi}{\phi^h_{}}{x} - \tau^2 \quad \text{for all } \tau \text{ small enough},
\end{equation*}
which ensures that \eqref{yos-tpsi-est} does hold with $ x $ replaced by $ x^h $ in the $ \liminf $. 

\smallskip\noindent
We can now conclude the proof.
We can choose $\delta>0$ and apply 
Theorem \ref{thm:technical-DeGiorgi} to find
points $x^h_{\tau,\delta}$, $\tau\in (0,\taustar)$, satisfying
\begin{align}
        \label{eq:approx-slope-a}
        {\tilde\psi}^\star(\MetricSlope{\phi^h}{x^h_{\tau,\delta}})
        &\le \frac{1}{\tau}\Big(\phi^h(x^h)-
        \YosPsi\tau{\tilde\psi}{\phi^h} {x^h}\Big)+\delta,\\
        \nonumber
        \phi^h(x^h_{\tau,\delta})+
        \tau{\tilde\psi}\left(\frac{\Dist{x^h_{\tau,\delta}}{x^h}}\tau\right)&\le \phi^h(x^h) .
    \end{align}
By Corollary 
\ref{cor:estimate}
we can find a nondecreasing and infinitesimal function 
$\zeta$ such that 
\begin{equation*}
    \label{eq:step2}
    \Dist{x^h_{\tau,\delta}}{x^h}\le \zeta(\tau),\quad
    \Dist{x^h_{\tau,\delta}}{x}
    \le \zeta(\tau)+d_h,\quad 
    d_h:=\Dist{x^h}{x}\to0\quad\text{as }
    h\to\infty.
\end{equation*}
Applying \eqref{eq:approx-slope-a}
we also get,
for $\tau$ sufficiently small and $h$ sufficiently large so 
that $\zeta(\tau)+d_h<r$,
\begin{align*}
    \inf_{y:\Dist yx<r}&
    {\tilde\psi}^\star(\MetricSlope{\phi^h}{y})
    \le 
    {\tilde\psi}^\star(\MetricSlope{\phi^h}{x^h_{\tau,\delta}})
    \le 
    \delta+
    \frac{1}{\tau}\Big(\phi^h(x^h)-
        \YosPsi\tau{\tilde\psi}{\phi^h} {x^h}\Big)
    \\&
    \le 
    \delta+ 
    \frac 1\tau\Big(
    \phi^h(x^h)-\phi^\infty(x)+
    \phi^\infty(x)-
    \YosPsi\tau\psi{\phi^\infty} x
    +
    \YosPsi\tau\psi{\phi^\infty} x
    -
    \YosPsi\tau{\tilde\psi}{\phi^h} {x^h}
    \Big).
\end{align*}
Taking the $\limsup$ as $h\to\infty$
we get
\begin{align*}
    \limsup_{h\to\infty}\inf_{y:\Dist yx<r}
    {\tilde\psi}^\star(\MetricSlope{\phi^h}{y})
    \le & \, 
    \delta+
    \frac 1\tau\Big(
    \phi^\infty(x)-
    \YosPsi\tau\psi{\phi^\infty} x\Big)
    \\&
     +
    \limsup_{h\to\infty}\frac 1\tau\Big(\YosPsi\tau\psi{\phi^\infty} x
    -
    \YosPsi\tau{\tilde\psi}{\phi^h} {x^h}
    \Big).
\end{align*}
We can now take the $\liminf$ of the right-hand side
as $\tau\down0$ using \eqref{p4} and 
\eqref{yos-tpsi-est}:
\begin{align*}
    \limsup_{h\to\infty}\inf_{y:\Dist yx<r}
    {\tilde\psi}^\star(\MetricSlope{\phi^h}{y})
    \le  & \,
    \delta+
    \limsup_{\tau\down0}\frac 1\tau\Big(
    \phi^\infty(x)-
    \YosPsi\tau\psi{\phi^\infty} x\Big)
    \\&
     +
    \liminf_{\tau\down0}\limsup_{h\to\infty}\frac 1\tau\Big(\YosPsi\tau\psi{\phi^\infty} x
    -
    \YosPsi\tau{\tilde\psi}{\phi^h} {x^h}
    \Big)
    \\ \le & \, 
    \delta+\psi^\star(\MetricSlope{\phi^\infty}{x}) .
\end{align*}
Passing now to the limit as $r\downarrow0$
and eventually as $\delta\downarrow0$
we get
\begin{displaymath}
    \underset{h\to\infty}{\Gamma(\AmbientSpace,\DistName)\text{-}\limsup}\,
    {\tilde\psi}^\star(|\partial \phi^h|)\,(x) \le \psi^\star({\MetricSlope{\phi^\infty}{x})}.
\end{displaymath}
Since ${\tilde\psi}^\star$ is strictly increasing and continuous
we deduce
\begin{displaymath}
    {\tilde\psi}^\star\Big(\underset{h\to\infty}{\Gamma(\AmbientSpace,\DistName)\text{-}\limsup}\,
    |\partial \phi^h|\,(x)\Big) \le \psi^\star({\MetricSlope{\phi^\infty}{x})}.
\end{displaymath}
If $\psi$ is not global or
does not satisfy the coercivity condition
$\lim_{\xi\uparrow\xi_\infty}\psi(\xi)=+\infty$
(so that $\tilde\psi\neq \psi$),
we can take a decreasing sequence
of admissible Yosida nonlinearities
$\tilde\psi_k\downarrow \psi$ in $[0,\xi_\infty)$
so that $(\tilde \psi_k)^\star\uparrow \psi^\star$
locally uniformly. We thus obtain
\begin{displaymath}
    {\psi}^\star\Big(\underset{h\to\infty}{\Gamma(\AmbientSpace,\DistName)\text{-}\limsup}\,
    |\partial \phi^h|\,(x)\Big) \le \psi^\star({\MetricSlope{\phi^\infty}{x})}.
\end{displaymath}
and therefore \eqref{hyp1-ptwse-conv-limsup-slope-psi}.
By a diagonal argument we also get
\eqref{eq:recovery}.

\medskip\noindent{\bfseries Implication \boldmath\YB$\Rightarrow$\YA.} First of all, take any sequence $ \tilde{x}^h  \in \DomainSlope{\phi^h} $ that converges to $x$ and satisfies 
\begin{equation}\label{limsup-xtilde}
\limsup_{h \to \infty} \MetricSlope{\phi^h}{\tilde{x}^h} \le \MetricSlope{\phi^\infty}{x} ,
\end{equation}
which exists by virtue of \eqref{hyp1-ptwse-conv-limsup-slope-psi}; due to \eqref{hyp1-ptwse-conv-limsup-phi-psi}, we also know that $ \liminf_{h \to \infty} \phi^h(\tilde{x}^h)  \ge \phi^\infty(x) $. Consider any other sequence $ y^h \in \AmbientSpace $ that converges to $x$; since $ \MetricSlope{\phi^h}{\tilde{x}^h} = \GSlopeE{\lambda}{\phi^h}(\tilde{x}^h) $ (recall Proposition \ref{char-slope}), from \eqref{eq:cap1:89} we have: 
\begin{equation*}\label{eq:gamma-liminf-pre}
\phi^h(y^h) \ge \phi^h(\tilde{x}^h) -\MetricSlope{\phi^h}{\tilde{x}^h} \, \Dist{y^h}{\tilde{x}^h} + \frac{\lambda}{2} \DistSquare{y^h}{\tilde{x}^h} ,
\end{equation*} 
so that by passing to the limit as $ h \to \infty $ we obtain the $ \Gamma(\AmbientSpace,\DistName) $-$ \liminf $ inequality 
\begin{equation*}\label{eq:gamma-liminf-bis-pre}
\liminf_{h \to \infty} \phi^h(y^h)  \ge \liminf_{h \to \infty} \phi^h(\tilde{x}^h)  \ge \phi^\infty(x) ,
\end{equation*}
which, combined with \eqref{hyp1-ptwse-conv-limsup-phi-psi}, establishes the $ \Gamma(\AmbientSpace,\DistName) $-convergence of $ \phi^h $ to $ \phi^\infty $ at $x$. If we apply the same argument to a recovery sequence $ y^h  \in \Dom{\phi^h} $ for $ \phi^h $ w.r.t.~$ \phi^\infty(x) $, we easily infer that $ \limsup_{h \to \infty} \phi^h(\tilde{x}^h)  \le \phi^\infty(x) $, i.e.~$ \tilde{x}^h $ is also a recovery sequence for $ \phi^h $ w.r.t.~$ \phi^\infty(x) $ as claimed in the statement. 

In order to establish \eqref{yos-psi-est}, let $ \tilde{x}^h $ be as above. More generally, the global $ \lambda $-slope identity $ \MetricSlope{\phi^h}{\tilde{x}^h } = \GSlope{\lambda}{\phi^h}{\tilde{x}^h } $ yields 
\begin{equation*}\label{yospsi-inv-1} 
\phi^h(y) \ge \phi^h(\tilde{x}^h) - \MetricSlope{\phi^h}{\tilde{x}^h} \, \Dist{y}{\tilde{x}^h} + \frac{\lambda}{2} \DistSquare{y}{\tilde{x}^h} \quad \forevery y \in \AmbientSpace ,
\end{equation*}
which can be rewritten as 
\begin{equation}\label{yospsi-inv-1-bis}
\begin{gathered} 
\phi^h(y) + \tau \psi\!\left( \frac{\Dist{y}{\tilde{x}^h}}{\tau} \right) \ge \phi^h(\tilde{x}^h) - \MetricSlope{\phi^h}{\tilde{x}^h} \, \Dist{y}{\tilde{x}^h} + \frac{\lambda}{2} \DistSquare{y}{\tilde{x}^h} + \tau \psi\!\left( \frac{\Dist{y}{\tilde{x}^h}}{\tau} \right) \\
\forevery y \in \AmbientSpace , \quad \forevery \tau \in (0,\taustar] .
\end{gathered} 
\end{equation}
Again, we will first assume $ \xi_\infty=+\infty $ and then discuss the modifications needed to handle the case $ \xi_\infty < +\infty $. Similarly to the proof of implication \YA$ \Rightarrow $\YB, we can claim the existence of some function $ (0,+\infty) \ni \tau \mapsto \rho(\tau) \in (0,+\infty]$ such that $ \lim_{\tau \downarrow 0} \rho(\tau) = 0 $ and 
\begin{equation*}\label{psi-loc-inf-v2}
\YosPsi \tau\psi{\phi^h_{}}{x}  = \inf_{y : \, \Dist{y}{\tilde{x}^h} < \rho(\tau)} \phi^h(y) + \tau \psi\!\left( \frac{\Dist{y}{x}}{\tau} \right)
\end{equation*}
for all $ h $ large enough (depending on $ \tau $). Indeed, if this is not the case, we can still find a sequence $ \tau_n \downarrow 0 $, a subsequence $ h_n \in \N $ and a sequence $ y^n  $ such that $ \Dist{\tilde{x}^{h_n}}{x} \le \tau_n $ and
\begin{equation}\label{eq105}
\phi^{h_n}(\tilde{x}^{h_n}) + \tau_n \, \psi\!\left( \frac{\Dist{\tilde{x}^{h_n}}{x}}{\tau_n} \right) \ge \phi^{h_n}(y^n) + \tau_n \, \psi\!\left( \frac{\Dist{y^n}{x}}{\tau_n} \right) + o(1) , \quad \lim_{n\to\infty} \Dist{y^n}{x} > 0.
\end{equation}
Upon letting $ n \to \infty $ in \eqref{eq105}, using the fact that $ \tilde{x}^{h} $ is a recovery sequence for $ \phi^h $ w.r.t.~$ \phi^\infty(x) $, \eqref{new-conv}, \eqref{eq:psi-bound-below-h} and the superlinearity of $ \psi $, we easily get a contradiction. Therefore, by proceeding analogously to the proof of \eqref{psi-loc-inf-4}, we can assert that 
\begin{equation}\label{psi-loc-inf-v3}
\YosPsi \tau\psi{\phi^h_{}}{x} \ge \inf_{y : \, \Dist{y}{\tilde{x}^{h}} < \rho(\tau)} \phi^h(y) + \tau \psi\!\left( \frac{\Dist{y}{\tilde{x}^{h}}}{\tau} \right) - \tau^2 ,
\end{equation} 
provided again $ \tau $ is small enough and $ h $ is large enough (depending on $ \tau $). By combining \eqref{yospsi-inv-1-bis} (taking the infimum over $\{ y  : \Dist{y}{\tilde{x}^{h}} < \rho(\tau) \} $) and \eqref{psi-loc-inf-v3}, we obtain: 
\begin{equation}\label{yospsi-inv-2}
\begin{aligned}
\YosPsi \tau\psi{\phi^h_{}}{x} \ge & \, \phi^h(\tilde{x}^{h}) - \tau \sup_{y  : \, \Dist{y}{\tilde{x}^{h}} < \rho(\tau)} \left[ \left( \MetricSlope{\phi^h}{\tilde{x}^{h}} + \frac{\lambda^- \rho(\tau)}{2}  \right) \! \frac{\Dist{y}{\tilde{x}^{h}}}{\tau} - \psi\!\left( \frac{\Dist{y}{\tilde{x}^{h}}}{\tau} \right) \right] - \tau^2  \\
\ge & \, \phi^h(\tilde{x}^{h}) - \tau \psi^\star \! \left( \MetricSlope{\phi^h}{\tilde{x}^{h}} + \frac{\lambda^- \rho(\tau)}{2} \right) - \tau^2 .
\end{aligned}
\end{equation} 
If we let $ h \to \infty $ in \eqref{yospsi-inv-2}, exploiting \eqref{limsup-xtilde} along with the continuity and monotonicity of $ \psi^\star $ and the fact that $ \phi^h(\tilde{x}^h) $ converges to $ \phi^\infty(x) $, we can deduce the following inequality: 
\begin{equation}\label{yospsi-inv-3} 
\liminf_{h\to\infty} \YosPsi \tau\psi{\phi^h_{}}{x} \ge \phi^\infty(x) - \tau \psi^\star\!\left(\MetricSlope{\phi^\infty}{x} + \frac{\lambda^- \rho(\tau)}{2} \right) - \tau^2 ,
\end{equation}  
which is equivalent to 
\begin{equation}\label{yospsi-inv-4} 
\frac{1}{\tau} \left(  \liminf_{h\to\infty} \YosPsi \tau\psi{\phi^h_{}}{x} - \YosPsi \tau\psi{\phi^\infty}{x} \right) \ge \frac{\phi^\infty(x)-\YosPsi \tau\psi{\phi^\infty}{x}}{\tau} - \psi^\star\!\left(\MetricSlope{\phi^\infty}{x} + \frac{\lambda^- \rho(\tau)}{2} \right) -\tau .
\end{equation} 
By letting $ \tau \downarrow 0 $ in \eqref{yospsi-inv-4}, recalling \eqref{p4} and the continuity of $ \psi^\star $, we finally deduce \eqref{yos-psi-est}.

If $ \xi_\infty $ is finite, we address separately the two sub-cases $ \lim_{\xi \uparrow \xi_\infty} \psi(\xi) = +\infty $ and $ \lim_{\xi \uparrow \xi_\infty} \psi(\xi) < +\infty $.

As for the first one, we observe that the infimum defining $\YosPsi \tau\psi{\phi^h_{}}{x}$ is automatically restricted to the ball $\{y:\Dist{y}{x}<\xi_\infty\tau\}$. Since the $\phi^h$ are uniformly bounded from below in this ball (by \eqref{eq:psi-bound-below-h}), the infimum is in fact attained in a smaller ball $\{y:\Dist{y}{x}\le \xi_\infty'\tau\}$ for some $\xi_\infty'<\xi_\infty$. Provided $h$ is large enough so that $\Dist{\tilde x^h}{x}\le \tau(\xi_\infty-\xi_\infty')/2$ and the modulus of continuity $\omega$ of $\psi|_{[0,(\xi_\infty'+\xi_\infty)/2]}$ satisfies $\omega(\Dist{\tilde x^h}{x}/\tau)\le \tau$, the triangle inequality yields \eqref{psi-loc-inf-v3} with $\rho(\tau)$ replaced by $\xi_\infty\tau$. Then inequalities \eqref{yospsi-inv-2}--\eqref{yospsi-inv-4} hold with $\rho(\tau)$ replaced by $\xi_\infty\tau$ and the conclusion follows as before.

On the other hand, in the case $ \lim_{\xi \uparrow \xi_\infty} \psi(\xi) < +\infty $ (for convenience we still denote such limit by $ \psi(\xi_\infty) $), we split the infimum defining $\YosPsi \tau\psi{\phi^h_{}}{x}$ into the two regions $\{y:\Dist{y}{x}\le \xi_\infty\tau/2\}$ and $\{y:\Dist{y}{x}> \xi_\infty\tau/2\}$. In the first region, for $h$ large enough so that $\Dist{\tilde x^h}{x}\le \xi_\infty\tau/4$, the triangle inequality and the modulus of continuity of $\psi$ on $[0,3\xi_\infty/4]$ allow us to replace the center $x$ by $\tilde x^h$, with an error of order $\psi(\xi_\infty)\tau^2$. In the second region, again for $h$ large enough so that $\Dist{\tilde x^h}{x}\le \xi_\infty\tau^2/2$, the triangle inequality gives $\Dist{y}{x}/\tau\ge \Dist{y}{\tilde x^h}/(\tau+\tau^2)$, whence the infimum is bounded below by $\YosPsi{\tau+\tau^2}\psi{\phi^h_{}}{\tilde x^h}-\psi(\xi_\infty)\tau^2$. Combining the two estimates yields
\begin{equation}\label{yospsi-inv-5}
\YosPsi \tau\psi{\phi^h_{}}{x} \ge \inf_{y : \, \Dist{y}{\tilde{x}^h} \le \xi_\infty (\tau + \tau^2)} \phi^h(y) + (\tau+\tau^2) \, \psi\!\left( \frac{\Dist{y}{\tilde{x}^h}}{\tau+\tau^2} \right) - \psi(\xi_\infty) \, \tau^2 ,
\end{equation}
provided $ h $ is sufficiently large. Hence, using \eqref{yospsi-inv-1-bis} with $ \tau $ replaced by $ \tau + \tau^2 $ and \eqref{yospsi-inv-5} in place of \eqref{psi-loc-inf-v3}, it is readily seen that
\begin{equation*}\label{yospsi-inv-4-mod}
\begin{aligned}
& \, \frac{1}{\tau+\tau^2} \left(  \liminf_{h\to\infty} \YosPsi \tau\psi{\phi^h_{}}{x} - \YosPsi \tau\psi{\phi^\infty}{x} \right) \\
\ge & \, \frac{\phi^\infty(x)-\YosPsi \tau\psi{\phi^\infty}{x}}{\tau+\tau^2} - \psi^\star\!\left(\MetricSlope{\phi^\infty}{x} + \frac{\lambda^- \xi_\infty (\tau + \tau^2)}{2} \right) -\frac{\psi(\xi_\infty)\,\tau}{1+\tau} ,
\end{aligned}
\end{equation*}
which yields \eqref{yos-psi-est} upon letting $ \tau \downarrow 0 $ and exploiting \eqref{p4}.
\end{proof}

\begin{remark}[$\Gamma$-$\limsup$ and upper bounds for  Moreau--Yosida regularizations]
	\label{lower-bound-everywhere}
If we assume that 
\begin{equation}\label{yos-psi-gamma-ls-every}
\underset{h\to\infty}{\Gamma(\AmbientSpace,\DistName)\text{-}\limsup}\,\phi^h_{}\,(y) \le {\phi^\infty}(y) \quad \forevery y \in \AmbientSpace 
\end{equation}
and $ \psi $ is upper semicontinuous (i.e.~$ \xi_\infty < +\infty \Rightarrow \psi(\xi_\infty) = +\infty $), then the inequality 
\begin{equation*}\label{lower-psi-1}
\limsup_{h \to \infty} \YosPsi \tau \psi {\phi^h_{}} x \le \YosPsi \tau \psi {\phi^\infty} x \quad \forevery \tau \in (0,\taustar]
\end{equation*}
is always true, provided $ x \in \AmbientSpace $ is any point satisfying \eqref{eq:psi-bound-below-h}. 
In particular, 
\eqref{yos-psi-est} implies that 
\begin{equation*}\label{yos-psi-est-exact}
\limsup_{\tau \downarrow 0} \frac{1}{\tau} \left(  \liminf_{h \to \infty} \YosPsi \tau \psi {\phi^h_{}} x - \YosPsi \tau \psi {\phi^\infty} x \right) = 0.
\end{equation*}
Indeed, by the definition of $\PlainYosPsi \tau \psi {\phi^\infty}$, for every $ \eps>0 $ there exists $ y_\eps \in \AmbientSpace $ fulfilling
\begin{equation}\label{lower-psi-2}
\phi^\infty(y_\eps) + \tau \psi\!\left( \frac{\Dist{y_\eps}{x}}{\tau} \right)  \le \YosPsi \tau \psi {\phi^\infty} x + \eps .
\end{equation}
Taking advantage of \eqref{yos-psi-gamma-ls-every}, it is possible to pick a sequence $ y_\eps^h  $ that converges to $ y_\eps $ satisfying $ \limsup_{h \to \infty} \phi^h(y_\eps^h) \le \phi^\infty(y_\eps) $, hence \eqref{lower-psi-2} entails
\begin{equation*}\label{lower-psi-3}
\begin{aligned}
\limsup_{h \to \infty} \YosPsi \tau \psi {\phi^h_{}} x \le  \limsup_{h \to \infty} \phi^h(y_\eps^h) + \tau  \psi\!\left( \frac{\Dist{y_\eps^h}{x}}{\tau} \right) \le & \, \phi^\infty(y_\eps) + \tau \psi\!\left( \frac{\Dist{y_\eps}{x}}{\tau} \right) \\
 \le &  \, \YosPsi \tau \psi {\phi^\infty} x + \eps ,
\end{aligned}
\end{equation*}
and the claim follows by the arbitrariness of $ \eps $. 
\end{remark}

 \begin{remark}
     Concerning implication \YB$ \Rightarrow $\YA, it is clear from the proof that its validity relies purely on the (key) fact that the identity $ \PlainSlope{\phi^h} \equiv  \GSlopeE{\lambda}{\phi^h} $ holds.
     Such an identity also follows
     by $\lambda$-\emph{convexity}, recalling Proposition \ref{lem:app-conv-slope}. 
 \end{remark}

\section{Variational convergence} \label{sec:var-conv}

We are ready to start the analysis of variational convergence of gradient flows when the metric framework $ (\AmbientSpace,\DistName) $ is independent of $ h $. We will first \emph{assume} that the limit functional $ \phi^\infty $ admits a gradient flow $ \FlowName^\infty $ and investigate equivalent formulations for the convergence of $ \FlowName^h $ to $ \FlowName^\infty $. Then we will prove that the limit flow \emph{does exist} as a consequence of the existence of the flows $ \FlowName^h $, at least under additional hypotheses that involve convexity or the fact that $ \phi^\infty $ admits curves of maximal slope. In Section \ref{sign-app}, we will finally provide some relevant classes of sequences $ \phi^h $ for which our results apply. 

\subsection{Convergence to the limit flow \emph{provided it exists}} \label{sect:flow-conv}

The next result can be considered as the counterpart of Theorem \ref{thm-equiv-yos-psi} and of the Hilbertian Theorem \ref{Hilbert} when one is provided with the additional information that the limit flow $ \FlowName^\infty $ exists. We identify sharp conditions guaranteeing the convergence of the solutions of $\EVI\AmbientSpace\DistName{\phi^h}\lambda$ to those of $\EVI\AmbientSpace\DistName{\phi^\infty}\lambda$. 

\begin{theorem}[Characterization of convergence of the flows]\label{lem:conv-flow}
Let $\phi^h : \AmbientSpace \rightarrow (-\infty,+\infty] $,  $ h \in \overline{\N}$, be a family of proper l.s.c.\ functionals, with complete sublevels for all $h \in \N$, 
generating $\EVIshort\lambda$-gradient flows $ \FlowName^h $ 
for all $ h \in \overline{\N} $ and satisfying 
\begin{equation}
\label{eq:Gamma-flow}
\underset{h\to\infty}{\Gamma(\AmbientSpace,\DistName)\text{-}\lim}\,\phi^h_{}\,(x) = {\phi^\infty}(x)
\quad\forevery x\in \DomainSlope{\phi^\infty}.
\end{equation} 
Then the following properties are equivalent: 
\begin{itemize} 
\item[\SGS] For every $ u_0^\infty \in \DomainSlope{\phi^\infty} $ 
there exists a recovery sequence $ u_0^h \in  \Dom{\phi^h} $ for $ \phi^h $ w.r.t.~$ \phi^\infty(u_0^\infty) $ such that  
\begin{equation}\label{eq:conv-ptwse-sg}
\lim_{h \to \infty} \Dist{\FlowName_t^h(u_0^h)}{\FlowName_t^\infty(u_0^\infty)} = 0 \quad \forevery t > 0  .
\end{equation}

\item[\SY]
For every $ u_0^\infty \in \DomainSlope{\phi^\infty} $ 
the quadratic Moreau--Yosida regularizations (according to \eqref{eq:1}) comply with 
\begin{equation*}\label{yosida classica-2}
\limsup_{\tau \downarrow 0} \frac{1}{\tau} \left(  \liminf_{h \to \infty} \phi^h_\tau(u_0^\infty) - \phi^\infty_\tau(u_0^\infty) \right) \ge 0 ;
\end{equation*}

\item[\SL]
 For every $ u_0^\infty \in \DomainSlope{\phi^\infty} $ 
the sequence $ \PlainSlope{\phi^h_{}} $ satisfies the $ \Gamma(\AmbientSpace,\DistName) $-$ \limsup $ inequality
\begin{equation}\label{id-gammalimsup-slope}
\underset{h\to\infty}{\Gamma(\AmbientSpace,\DistName)\text{-}\limsup}\,\PlainSlope{\phi^h_{}}\,(u_0^\infty) \le {\PlainSlope{\phi^\infty}}(u_0^\infty) ; 
\end{equation} 
\item[\SGW] 
For every $ u_0^\infty \in \DomainSlope{\phi^\infty} $ there exists a 
recovery sequence 
 $ u_0^h \in  \Dom{\phi^h} $ such that
\begin{equation}\label{limsup-1}
\lim_{h \to \infty} \Dist{u_0^h}{u_0^\infty} = 0 , \quad \lim_{h \to \infty} \phi^h(u_0^h) = \phi^\infty(u_0^\infty) ,
\end{equation}
and 
\begin{equation}\label{eq:ptwse-conv}
\limsup_{t \downarrow 0} \frac{1}{t} \left(  \liminf_{h \to \infty} \phi^h(\FlowName_t^h(u_0^h)) -  \phi^\infty(\FlowName_t^\infty(u_0^\infty)) \right) \ge 0.
\end{equation}
\end{itemize}
\end{theorem}

\begin{proof}

Let us address each implication separately.

\medskip 

\noindent{\bfseries Implication \boldmath\SGW$\Rightarrow$\SL.}
Let us establish \eqref{id-gammalimsup-slope}. Thanks to Lemma \ref{lem:uniform-time}, we know that for every $ r > 0 $ there exists some $ \underline{\mathsf  t}_r>0 $ such that $ \Dist{u_{t}^h}{u_0^h} \le r $ for all $  t \in (0,\underline{\mathsf t}_r) $ and $ h \in \N $, where $ u_0^h \in  \Dom{\phi^h} $ can be chosen as any recovery sequence for $ \phi^h $ w.r.t.~$ \phi^\infty(u_0^\infty) $. By virtue of the energy identities \eqref{eq:Cap12:24} and the fact that the maps $  t \mapsto \rme^{\lambda t} \MetricSlope{\phi^h}{u_t^h} $ are nonincreasing, we readily deduce the following inequality: 
\begin{equation}\label{eq:gamma-liminf-2}
\MetricSlopeSquare{\phi^h}{u_t^h} \le \frac{\phi^h(u_0^h)-\phi^h(u_t^h)}{\sfE{2\lambda}{t}} \quad \forevery t \in (0,\underline{\mathsf t}_r) ;
\end{equation}
passing to the limit in \eqref{eq:gamma-liminf-2} as $  h \to \infty $, we obtain
\begin{equation}\label{eq:gamma-liminf-3}
\begin{gathered}
\limsup_{h \to \infty} \inf_{v: \, \Dist{v}{u_0^\infty} < 2r} \MetricSlopeSquare{\phi^h}{v} \le \frac{\phi^\infty(u_0^\infty)-\phi^\infty(u_t^\infty)}{\sfE{2\lambda}{t}} + \frac{\phi^\infty(u_t^\infty) -\liminf_{h \to \infty} \phi^h(u_{t}^h)}{\sfE{2\lambda}{t}} \\
\forevery t \in (0,\underline{\mathsf t}_r)  ,
\end{gathered}
\end{equation}
where we have used the fact that $ \Dist{u_{t}^h}{u_0^\infty} < 2r $ for all $ h $ large enough and $ t \in (0,\underline{\mathsf t}_r) $, along with the obvious inclusion $ \{u_t^h\}_{t > 0} \subset \DomainSlope{\phi^h} $. Thus, if we let $ t \downarrow 0 $ in \eqref{eq:gamma-liminf-3} and exploit again the energy identities \eqref{eq:Cap12:24} (at $t=0 $), in view of \eqref{eq:ptwse-conv} we end up with
\begin{equation*}\label{eq:gamma-liminf-4}
\limsup_{h \to \infty} \inf_{v: \, \Dist{v}{u_0^\infty} < 2r} \MetricSlopeSquare{\phi^h}{v} \le \MetricSlopeSquare{\phi^\infty}{u_0^\infty} ,
\end{equation*}
so that \eqref{id-gammalimsup-slope} holds upon letting $ r \downarrow 0 $. 

\medskip 

\noindent{\bfseries Implication \boldmath\SL$\Rightarrow$\SGS.} Let $ u_0^\infty \in \DomainSlope{\phi^\infty} $. Due to the last statement of Theorem \ref{thm-equiv-yos-psi}, we can pick a recovery sequence $ u_0^h \in  \DomainSlope{\phi^h} $ for $ \phi^h $ w.r.t.~$ \phi^\infty(u_0^\infty) $ satisfying $ \limsup_{h \to 	\infty} \MetricSlope{\phi^h}{u_0^h} \le \MetricSlope{\phi^\infty}{u_0^\infty} $. In order to prove \eqref{eq:conv-ptwse-sg}, we assume with no loss of generality that $ \lambda \le 0 $. For all $ t > 0  $ and $ h \in \N $, let us apply the asymptotic expansion \eqref{eq:3} with $ \phi \equiv \phi^h $, $ u_t \equiv u_t^h:=\FlowName^h_t(u_0^h) $ and $ v \equiv [u_t^{\infty}]^h $, the latter being a recovery sequence for $ \phi^h $ w.r.t.~$ \phi^\infty(u_t^\infty) $, where $ u_t^\infty := \FlowName^\infty_t(u_0^\infty) $. Note that the existence  of such a sequence is guaranteed by \eqref{eq:Gamma-flow}, since $ u_t^\infty $ belongs to $ \overline{\Dom{\phi^\infty}} $ by the definition of gradient flow and has finite slope thanks to \eqref{eq:cap2:3}. Passing to the limit as $ h\to\infty $, we obtain: 
\begin{equation}\label{eq:conv-point-1}
       \frac {\rme^{2\lambda t}}2 \limsup_{h\to\infty} \DistSquare{u_t^h}{u_t^\infty}
        \le \frac 12\DistSquare{u_0^\infty}{u_t^\infty} + \sfE{2\lambda} t\left(\phi^\infty(u_t^\infty)-\phi^\infty(u_0^\infty)\right)+
        \frac {t^2}2\MetricSlopeSquare{\phi^\infty}{u_0^\infty}.
\end{equation} 
By exploiting the energy identities \eqref{eq:Cap12:24} and again \eqref{eq:cap2:3} with $ \phi \equiv \phi^\infty $, plus some elementary inequalities, from \eqref{eq:conv-point-1} we deduce that 
\begin{equation}\label{eq:conv-point-2}
\begin{aligned}
       \rme^{2\lambda t} \limsup_{h\to\infty} \DistSquare{u_t^h}{u_t^\infty}
        \le \, & t^2 \, \rme^{-2\lambda t} \MetricSlopeSquare{\phi^\infty}{u_0^\infty} - 2 (\sfE{2\lambda}t)^2 \, \MetricSlopeSquare{\phi^\infty}{u^\infty_t} + {t^2} \, \MetricSlopeSquare{\phi^\infty}{u_0^\infty} \\
        \le \, & 2t^2 \, \rme^{-2\lambda t} \left(  \MetricSlopeSquare{\phi^\infty}{u_0^\infty} - \rme^{6\lambda t} \MetricSlopeSquare{\phi^\infty}{u_t^\infty} \right) .
\end{aligned}
\end{equation} 
In particular \eqref{eq:conv-point-2} yields
\begin{equation}\label{eq:conv-point-est}
\rme^{6\lambda t} \limsup_{h\to\infty} \DistSquare{u_t^h}{u_t^\infty} \le 2t^2 \left( \MetricSlopeSquare{\phi^\infty}{u_0^\infty} - \rme^{6\lambda t} \MetricSlopeSquare{\phi^\infty}{u_t^\infty} \right) .
\end{equation}
The idea is now to replicate the above estimate at sufficiently fine time samples. That is, given any $ \tau>0 $ and $ n \in \N $, let $ [u_{n\tau}^\infty]^h \in  \DomainSlope{\phi^h} $ be a recovery sequence for $ \phi^h $ w.r.t.~$ \phi^\infty(u_{n\tau}^\infty) $ satisfying $ \limsup_{h \to \infty} \MetricSlope{\phi^h}{ [u_{n\tau}^\infty]^h}  \le \MetricSlope{\phi^\infty}{u_{n\tau}^\infty} $. Upon applying \eqref{eq:conv-point-est} with time origin shifted from $ 0 $ to $ n\tau $ and $ t \equiv \tau $ (using the semigroup property \eqref{eq:18}), we infer  
\begin{equation}\label{eq:conv-point-est-1}
\rme^{6\lambda (n+1) \tau} \limsup_{h\to\infty} \DistSquare{\FlowName^h_{\tau}([u_{n\tau}^\infty]^h)}{u^\infty_{(n+1)\tau}} \le 2\tau^2 \underbrace{ \left(  \rme^{6\lambda n \tau} \MetricSlopeSquare{\phi^\infty}{u_{n\tau}^\infty} - \rme^{6\lambda (n+1) \tau} \MetricSlopeSquare{\phi^\infty}{u^\infty_{(n+1)\tau}} \right)}_{A_n} .
\end{equation}
By iterating \eqref{eq:conv-point-est-1} and reasoning similarly to the proof of \cite[Theorem 5.5]{Muratori-SavareI}, we are able to obtain a global estimate for the error between $ u_t^h $ and $ u_t^\infty $. To this aim, let us set $ E_n : = \limsup_{h\to\infty} \rme^{3\lambda n \tau} \Dist{u^h_{n\tau}}{u^\infty_{n\tau}} $, where $ u^h_{n\tau} = \FlowName^h_{n \tau}(u_0^h) $ in agreement with previous notations. Thanks to the $ \lambda $-contraction property \eqref{eq:cap1:81} enjoyed by $ \FlowName^h $, we have:
\begin{equation}\label{eq:conv-point-est-2}
\begin{aligned}
\rme^{3\lambda (n+1) \tau} \Dist{u^h_{(n+1)\tau}}{u^\infty_{(n+1)\tau}} \le \, & \rme^{3\lambda (n+1) \tau} \Dist{u^h_{(n+1)\tau}}{\FlowName^h_{\tau}([u_{n\tau}^\infty]^h)}  + \rme^{3\lambda (n+1) \tau} \Dist{\FlowName^h_{\tau}([u_{n\tau}^\infty]^h)}{u^\infty_{(n+1)\tau}} \\
\le \, &  \rme^{3\lambda n \tau} \Dist{u^h_{n \tau}}{u_{n\tau}^\infty} + \Dist{u^\infty_{n \tau}}{[u_{n\tau}^\infty]^h} + \rme^{3\lambda (n+1) \tau} \Dist{\FlowName^h_{\tau}([u_{n\tau}^\infty]^h)}{u^\infty_{(n+1)\tau}} .
\end{aligned}
\end{equation} 
Passing to the limit in \eqref{eq:conv-point-est-2} as $h \to \infty$ and exploiting \eqref{eq:conv-point-est-1}, we end up with the recurrence relation 
\begin{equation*}\label{eq:conv-point-est-3}
\begin{aligned}
E_{n+1} \le E_n + \tau \sqrt{2A_n} ,
\end{aligned}
\end{equation*} 
whence 
\begin{equation}\label{eq:conv-point-est-4}
E_n \le \tau \sum_{k=0}^{n-1} \sqrt{2 A_k} \le \sqrt{\tau} \, \sqrt{2n\tau} \left(\sum_{k=0}^{n-1} A_k\right)^{\frac12} \le  \sqrt{\tau} \, \sqrt{2n\tau} \, \MetricSlope{\phi^\infty}{u_0^\infty} .
\end{equation} 
Given an arbitrary $ s>0 $, we then let $ \tau = s/n $ and $ n \to \infty $ in  \eqref{eq:conv-point-est-4} to get $ \limsup_{h\to\infty} \Dist{u^h_{s}}{u^\infty_{s}} = 0 $.  

\medskip 

\noindent{\bfseries Implication \boldmath\SGS$\Rightarrow$\SGW.}
In view of \eqref{eq:conv-ptwse-sg} and the $ \Gamma(\AmbientSpace,\DistName) $-$ \liminf $ inequality 
entailed by  \eqref{eq:Gamma-flow}, it follows 
$$
\liminf_{h \to \infty} \phi^h(\FlowName_t^h(u_0^h)) - \phi^\infty( \FlowName_t^\infty(u_0^\infty) ) \ge 0 \quad \forevery t>0 ,
$$
which clearly implies \eqref{eq:ptwse-conv}, whereas \eqref{limsup-1} simply holds because $ u_0^h $ is by assumption a recovery sequence for $ \phi^h $ w.r.t.~$ \phi^\infty(u_0^\infty) $.

\medskip 

\noindent{\bfseries Equivalence \boldmath\SY$\Leftrightarrow$\SL.}
It is a direct consequence of Theorem \ref{thm-equiv-yos-psi}, upon noticing that the family $ \{ \phi^h \}_{h \in \overline{\N}}  $ is uniformly quadratically bounded from below (recall Remark \ref{rem:uniform-psi-bound}).
\end{proof} 
 
\begin{remark}
By virtue of Theorem \ref{thm-equiv-yos-psi} it is apparent that \SL~can be replaced by \YA~(with $ x \equiv u_0^\infty $), provided \eqref{eq:psi-bound-below-h}  holds at every $ x \in  \DomainSlope{\phi^\infty}  $ (with constants $ c ,\taustar$ possibly depending on $x$). Note that, 
by Remark \ref{rem:uniform-psi-bound},  the latter is surely satisfied e.g.~if the function $ \psi $ associated with the corresponding Moreau--Yosida regularization has at least quadratic growth at infinity.
\end{remark}

 \begin{remark}\label{about:impli}
 From the proof of Theorem \ref{lem:conv-flow}, it is not difficult to check that implication \SGW $\Rightarrow$\SL~is still true if existence of the flows $ \FlowName^h $ is replaced by existence of a sequence of curves of maximal slope $ u_t^h $. 
 On the other hand, implication \SGS $\Rightarrow$\SL~even works under the milder assumption that each $ \{  u_t^h \}_{t \ge 0} $ be an EDI-curve, whereas \SGS $\Rightarrow$\SGW~is a pure consequence of $ \Gamma(\AmbientSpace,\DistName) $-convergence. Also, the completeness of the sublevels of $\phi^h$ is only needed for the equivalence \SY $\Leftrightarrow$\SL, but for simplicity we assumed it once and for all.
\end{remark}

Once the pointwise convergence result \eqref{eq:conv-ptwse-sg} has been established, in fact it can be extended and improved in many directions. It is interesting to compare the next result with \cite{SandierSerfaty04}, where convergence of gradient flows is studied in a different context and for a different notion of gradient flow: there, the key assumption on the slopes is a $ \Gamma(\AmbientSpace,\DistName) $-$ \liminf $ inequality, whereas our condition \SL~requires the $ \Gamma(\AmbientSpace,\DistName) $-$ \limsup $ inequality \eqref{id-gammalimsup-slope}.

\begin{corollary}[Improved convergence]\label{coro-flow}
	Let the assumptions of Theorem \ref{lem:conv-flow} hold.  Suppose in addition that any one of \SGS, \SY, \SL~and \SGW~is satisfied.  Then for every $ u_0^\infty \in 
     \overline{\Dom{\phi^\infty}}$ there exists a sequence $ u_0^h \in 
    \DomainSlope{\phi^h} $ such that $ \lim_{h\to\infty} \Dist{u_0^h}{u_0^\infty} = 0 $, and for any such sequence the following properties hold:
\begin{equation}\label{eq:ptwse-conv-strong-a} 
\lim_{h \to \infty} \Dist{\FlowName_t^h(u_0^h)}{\FlowName_t^\infty(u_0^\infty)} =0 \quad \text{locally uniformly for $ t \in [0,+\infty) $} ,
\end{equation}
\begin{equation}\label{eq:ptwse-conv-strong-b}
\lim_{h \to \infty} \phi^h(\FlowName_t^h(u_0^h)) = \phi^\infty(\FlowName_t^\infty(u_0^\infty)) \quad \text{locally uniformly for $ t \in (0,+\infty) $} ,
\end{equation}
\begin{equation}\label{eq:ptwse-conv-strong-c}
\lim_{h \to \infty} \MetricSlope{\phi^h}{\FlowName_t^h(u_0^h)} = \MetricSlope{\phi^\infty}{\FlowName_t^\infty(u_0^\infty)} \quad \text{locally uniformly for }  t \in  (0,+\infty) \setminus \mathcal{C}^\infty,
\end{equation}
where $ \mathcal{C}^\infty $ is the jump set of $ t \mapsto \MetricSlope{\phi^\infty}{\FlowName_t^\infty(u_0^\infty)} $, and 
\begin{equation}\label{eq:ptwse-conv-strong-d}
\begin{gathered}
\MetricSlope{\phi^\infty}{\FlowName_t^\infty(u_0^\infty)} \le \liminf_{h \to \infty} \MetricSlope{\phi^h}{\FlowName_t^h(u_0^h)} \le \limsup_{h \to \infty} \MetricSlope{\phi^h}{\FlowName_t^h(u_0^h)} \le \lim_{s \uparrow t}  \MetricSlope{\phi^\infty}{\FlowName_s^\infty(u_0^\infty)} \\
\forevery  t \in \mathcal{C}^\infty. 
 \end{gathered} 
\end{equation}
 Moreover, we have the $ \Gamma(\AmbientSpace,\DistName) $-convergence of $ \phi^h $ to $ \phi^\infty $ in $ \overline{\Dom{\phi^\infty}} $ and the $ \Gamma(\AmbientSpace,\DistName) $-convergence of both $ \PlainSlope{\phi^h_{}} $ and $ \GSlopeE{\lambda}{\phi^h} $  to $ \PlainSlope{\phi^\infty} \equiv  \GSlopeE{\lambda}{\phi^\infty} $ in $ \overline{\Dom{\phi^\infty}} $.

If $ u_0^\infty \in \Dom{\phi^\infty} $, then for any $ u_0^h \in  \Dom{\phi^h} $ which is a recovery sequence for $ \phi^h $ w.r.t.~$ \phi^\infty (u_0^\infty)$ the convergence in \eqref{eq:ptwse-conv-strong-b} occurs locally uniformly for $ t \in [0,+\infty) $.

If $ u_0^\infty \in \DomainSlope{\phi^\infty} $, then for any $ u_0^h \in  \DomainSlope{\phi^h} $ which is a recovery sequence for $ \PlainSlope{\phi^h_{}} $ w.r.t.~$ \MetricSlope{\phi^\infty}{u_0^\infty}$ the convergences in \eqref{eq:ptwse-conv-strong-b} and \eqref{eq:ptwse-conv-strong-c} occur locally uniformly for $ t \in [0,+\infty) $ and for $ t \in [0,+\infty) \setminus \mathcal{C}^\infty $, respectively.
\end{corollary}
\begin{proof}
\noindent\textit{Step 1: $ \Gamma(\AmbientSpace,\DistName) $-convergence of the slopes in $ \DomainSlope{\phi^\infty} $.}\\[2pt]
First, let us show the $ \Gamma(\AmbientSpace,\DistName) $-convergence of $ \PlainSlope{\phi^h_{}} $ to $ \PlainSlope{\phi^\infty} $ in $ \DomainSlope{\phi^\infty} $; thanks to \eqref{id-gammalimsup-slope}, we only need to establish the $ \Gamma(\AmbientSpace,\DistName) $-$ \liminf $ inequality. Given an arbitrary $ x \in  \DomainSlope{\phi^\infty} $, consider any sequence $ x^h \in  \DomainSlope{\phi^h} $ converging to $ x $. Let $ y $ be another arbitrary element of $ \DomainSlope{\phi^\infty}  $ and $ y^h \in  \Dom{\phi^h} $ be a recovery sequence for $ \phi^h $ w.r.t.~$ \phi^\infty(y) $, which exists by \eqref{eq:Gamma-flow}. In view of the identity $ \PlainSlope{\phi^h} \equiv \GSlopeE{\lambda}{\phi^h} $ in $ \DomainSlope{\phi^h} $, for every $ h \in \N $ we have (recalling \eqref{eq:cap1:89})
\begin{equation*}\label{eq:gamma-liminf-quater}
\phi^h(y^h) \ge \phi^h(x^h) -\MetricSlope{\phi^h}{x^h} \, \Dist{y^h}{x^h} + \frac{\lambda}{2} \DistSquare{y^h}{x^h} ;
\end{equation*} 
letting $ h \to \infty $ and using again \eqref{eq:Gamma-flow}, we obtain 
\begin{equation}\label{eq:gamma-liminf-quater-bis}
 \phi^\infty(y) \ge \phi^\infty(x) - \left( \liminf_{h \to \infty} \MetricSlope{\phi^h}{x^h} \right)  \Dist{y}{x} + \frac{\lambda}{2} \DistSquare{y}{x} \quad \forevery y \in \DomainSlope{\phi^\infty}  .
\end{equation}
Recalling Proposition \ref{char-slope}, it is apparent that \eqref{eq:gamma-liminf-quater-bis} entails the claimed $ \Gamma(\AmbientSpace,\DistName) $-$ \liminf $ inequality for $ \PlainSlope{\phi^h_{}} $ w.r.t.~$ \PlainSlope{\phi^\infty} $ in $ \DomainSlope{\phi^\infty} $.  Note that, upon reasoning as in the proof of Theorem \ref{thm-equiv-yos-psi}, it is easily seen that if $ \tilde{x}^h \in  \DomainSlope{\phi^h} $ is any recovery sequence for $ \PlainSlope{\phi^h} $ w.r.t.~$ \MetricSlope{\phi^\infty}{x} $ then it is also a recovery sequence for $ \phi^h $ w.r.t.~$ \phi^\infty(x) $. 

\medskip\noindent\textit{Step 2: Convergence of the flows \eqref{eq:ptwse-conv-strong-a}, the functionals \eqref{eq:ptwse-conv-strong-b} and the slopes \eqref{eq:ptwse-conv-strong-c}--\eqref{eq:ptwse-conv-strong-d}.}\\[2pt]
 In order to prove \eqref{eq:ptwse-conv-strong-a}, \eqref{eq:ptwse-conv-strong-b}, \eqref{eq:ptwse-conv-strong-c} and \eqref{eq:ptwse-conv-strong-d}, let $ u_0^\infty \in \overline{\Dom{\phi^\infty}} $ and take any $ u_0^h \in \overline{\Dom{\phi^h}} $ such that $ \lim_{h\to\infty} \Dist{u_0^h}{u_0^\infty} = 0 $. Since $ \DomainSlope{\phi^\infty} $ is dense in $ \overline{\Dom{\phi^\infty}} $ (immediate consequence of \eqref{eq: c24}), there exists a sequence $ u_{0n}^\infty \in \DomainSlope{\phi^\infty} $ such that  $ \lim_{n\to\infty} \Dist{u_{0n}^\infty}{u_{0}^\infty} = 0 $. On the other hand, going back to the proof of implication \SL $\Rightarrow$\SGS, we can assert that for each $ n \in \N $ there exists in turn a sequence $ u_{0n}^h \in  \DomainSlope{\phi^h} $ such that $ \lim_{h\to\infty} \Dist{ \FlowName_t^h(u_{0n}^h) }{ \FlowName_t^\infty(u_{0n}^\infty)} =0 $ for all $ t \ge 0 $, which is also a recovery sequence for $  \PlainSlope{\phi^h}  $ w.r.t.~$ \MetricSlope{\phi^\infty}{u_{0n}^\infty} $. Because the maps $ [0,+\infty )  \ni t \mapsto \rme^{\lambda t} \MetricSlope{\phi^h}{\FlowName_t^h(u_{0n}^h)} $ are nonincreasing, we deduce that the sequence $ \big\{ \FlowName_t^h(u_{0n}^h) \big\}_{t\ge 0, h \in \N} $ is locally uniformly Lipschitz (recall again \eqref{eq: c24} and \eqref{eq:Cap12:24}), and therefore it also converges {uniformly} to $ \big \{ \FlowName_t^\infty(u_{0n}^\infty) \big\}_{t \ge 0} $ as $ t $ ranges in compact subsets of $ [0,+\infty) $. The triangle inequality and the $ \lambda $-contraction property (both for $ \FlowName^h $ and $ \FlowName^\infty $) yield
\begin{equation*}\label{eq:dh-dinf-1}
\begin{aligned}
\Dist{\FlowName_t^h(u_{0}^h)}{\FlowName_t^\infty(u_{0}^\infty)} \le & \, \Dist{\FlowName_t^h(u_{0}^h)}{\FlowName_t^h(u_{0n}^h)} + \Dist{\FlowName_t^h(u_{0n}^h)}{\FlowName_t^\infty(u_{0n}^\infty)} + \Dist{\FlowName_t^\infty(u_{0n}^\infty)}{\FlowName_t^\infty(u_{0}^\infty)} \\
\le & \, \rme^{-\lambda t} \left( \Dist{u_{0}^h}{u_{0n}^h} + \Dist{u_{0n}^\infty}{u_{0}^\infty} \right) + \Dist{\FlowName_t^h(u_{0n}^h)}{\FlowName_t^\infty(u_{0n}^\infty)} ; 
\end{aligned}
\end{equation*}
by taking the maximum over $ t \in [0,T] $ (for any fixed $ T>0 $) and letting $ h \to \infty $, we obtain
\begin{equation*}\label{eq:dh-dinf-2}
\limsup_{h \to \infty} \max_{t \in [0,T]} \Dist{\FlowName_t^h(u_{0}^h)}{\FlowName_t^\infty(u_{0}^\infty)} \le 2 \rme^{\lambda^- T} \Dist{u_{0n}^\infty}{u_{0}^\infty} ,
\end{equation*}
 whence \eqref{eq:ptwse-conv-strong-a} upon passing to the limit as $ n \to \infty $. We point out that the existence of a sequence of initial data $ u_0^h \in \overline{\Dom{\phi^h}} $ converging to $ u_0^\infty \in \overline{\Dom{\phi^\infty}} $ is just a consequence of the fact that the latter does exist for data in $ \DomainSlope{\phi^\infty} $ and $ \DomainSlope{\phi^\infty} $ is dense in $ \overline{\Dom{\phi^\infty}} $, along with a standard diagonal argument. As for \eqref{eq:ptwse-conv-strong-b}, we observe that the just proved convergence of $ \FlowName_t^h(u_{0}^h) \in \overline{\Dom{\phi^h}} $ to $ \FlowName_t^\infty(u_{0}^\infty) \in \DomainSlope{\phi^\infty} $ and \eqref{eq:Gamma-flow} entail 
    \begin{equation}
      \label{eq:dh-dinf-4}
\liminf_{h\to\infty} \phi^h(\FlowName_t^h(u_{0}^h)) \ge \phi^\infty(\FlowName_t^\infty(u_{0}^\infty)) > -\infty  \quad \forevery t > 0 .
\end{equation}
Hence, if we fix $ o \in \DomainSlope{\phi^\infty} $ and plug $ v \equiv o^h \in  \Dom{\phi^h} $ in \eqref{eq:2} (with $ \phi \equiv \phi^h $ and $ u_t \equiv \FlowName_t^h(u_0^h) $), the latter being any recovery sequence for $ \phi^h $ w.r.t.~$ \phi^\infty(o) < + \infty $, we infer that $ \MetricSlope{\phi^h}{\FlowName_t^h(u_{0}^h)} $ stays bounded as $h\to\infty$ for every $ t \in (0,+\infty) $. Taking advantage of the global $\lambda$-slope inequality \eqref{eq:cap1:89} with $ \phi \equiv \phi^h $ and $ x \equiv \FlowName_t^h(u_{0}^h) $ and testing it against $  y \equiv [u^\infty_t]^h $, where we let $ [u^\infty_t]^h \in  \Dom{\phi^h} $ denote any recovery sequence for $  \phi^h $ w.r.t.~$  \phi^\infty(\FlowName_t^\infty(u_{0}^\infty) ) $, we deduce that 
    \begin{equation}
      \label{eq:dh-dinf-3}
      \phi^h([u^\infty_t]^h)\ge \phi^h(\FlowName_t^h(u_{0}^h))-\MetricSlope{\phi^h}{\FlowName_t^h(u_{0}^h)}\,\Dist{[u^\infty_t]^h}{\FlowName_t^h(u_{0}^h)} +
      \frac \lambda 2\DistSquare{[u^\infty_t]^h}{\FlowName_t^h(u_{0}^h)} ,
    \end{equation}
whence $ \limsup_{h \to \infty} \phi^h(\FlowName_t^h(u_{0}^h)) \le \phi^\infty(\FlowName_t^\infty(u_{0}^\infty)) $, which along with \eqref{eq:dh-dinf-4} ensures the pointwise convergence of $ \phi^h(\FlowName_t^h(u_{0}^h)) $ to $ \phi^\infty(\FlowName_t^\infty(u_{0}^\infty)) $. Such convergence occurs locally uniformly in $ (0,+\infty) $ because $ t \mapsto \phi^h(\FlowName_t^h(u_{0}^h)) $ is a sequence of nonincreasing maps pointwise converging to the continuous, nonincreasing map $ t \mapsto \phi^\infty(\FlowName_t^\infty(u_{0}^\infty)) $. If in addition $ u_0^\infty \in \Dom{\phi^\infty} $ and $ \lim_{h\to \infty} \phi^h(u_0^h) = \phi^\infty(u_0^\infty) $, then the same argument applies to the interval $ [0,+\infty) $. We are left with establishing \eqref{eq:ptwse-conv-strong-c} and \eqref{eq:ptwse-conv-strong-d}. To this end, it is convenient to exploit the following inequalities (let $t>0$):
\begin{equation}\label{ineq:slope-1}
\begin{gathered}
 \frac{\phi^h(\FlowName_{t}^h(u_{0}^h))-\phi^h(\FlowName_{t+\tau}^h(u_{0}^h))}{\sfE{-2\lambda}{\tau}} \le \MetricSlopeSquare{\phi^h}{\FlowName_t^h(u_{0}^h)} \le \frac{\phi^h(\FlowName_{t-\tau}^h(u_{0}^h))-\phi^h(\FlowName_t^h(u_{0}^h))}{\sfE{2\lambda}{\tau}} \\
 \forevery \tau \in (0,t) , \quad \forevery h \in \N  ,
\end{gathered}
\end{equation}
which hold as a simple consequence of \eqref{eq:cap2:3} and \eqref{eq:Cap12:24} with $ \phi \equiv \phi^h $. By letting first $ h \to \infty $ then $ \tau \downarrow 0 $ in \eqref{ineq:slope-1}, it is readily seen that \eqref{eq:ptwse-conv-strong-d} holds for all $ t>0 $ thanks to \eqref{eq:ptwse-conv-strong-b} and again  \eqref{eq:cap2:3} and \eqref{eq:Cap12:24} with $ \phi \equiv \phi^\infty $. In particular, outside the jump set $ \mathcal{C}^\infty $ of $ t \mapsto \MetricSlope{\phi^\infty}{\FlowName_t^\infty(u_{0}^\infty)} $ we have proved the pointwise convergence of $ \MetricSlope{\phi^h}{\FlowName_t^h(u_{0}^h)} $ to $ \MetricSlope{\phi^\infty}{\FlowName_t^\infty(u_{0}^\infty)} $. Since $ t \mapsto \rme^{\lambda t} \MetricSlope{\phi^h}{\FlowName_t^h(u_{0}^h)} $ is a sequence of nonincreasing maps pointwise converging to the continuous, nonincreasing map $ t \mapsto \rme^{\lambda t} \MetricSlope{\phi^\infty}{\FlowName_t^\infty(u_{0}^\infty)} $ in $ (0,+\infty) \setminus \mathcal{C}^\infty $, such convergence occurs uniformly in compact subsets of $ (0,+\infty) \setminus \mathcal{C}^\infty $. If in addition $ u_0^\infty \in \DomainSlope{\phi^\infty} $ and $ \lim_{h\to \infty} \MetricSlope{\phi^h}{u_0^h} = \MetricSlope{\phi^\infty}{u_0^\infty} $, the same argument applies to the set $ [0,+\infty) \setminus \mathcal{C}^\infty $. Note that in this case also \eqref{eq:ptwse-conv-strong-b} occurs locally uniformly in $ [0,+\infty) $, because $ u_0^h $ is implicitly a recovery sequence for $ \phi^h $ w.r.t.~$ \phi^\infty(u_0^\infty) $ as we have shown above. 

\medskip\noindent\textit{Step 3: $ \Gamma(\AmbientSpace,\DistName) $-convergence of $ \phi^h $ and of the slopes in $ \overline{\Dom{\phi^\infty}} $.}\\[2pt]
Let us address the claimed $ \Gamma(\AmbientSpace,\DistName) $-convergence results. We already know from Theorem \ref{thm-equiv-yos-psi} that our assumptions entail the $ \Gamma(\AmbientSpace,\DistName) $-convergence of $ \phi^h $ to $ \phi^\infty $ in $ \DomainSlope{\phi^\infty} $. Hence, because every $ u_0^\infty \in \overline{\Dom{\phi^\infty}} $ admits a sequence $ u^\infty_{0n} \in \DomainSlope{\phi^\infty} $ such that $ \lim_{n\to\infty} \Dist{u_{0n}^\infty}{u_0^\infty} = 0 $ and $ \lim_{n\to\infty} \phi^\infty(u_{0n}^\infty) = \phi^\infty(u_{0}^\infty) $ (direct consequence of \eqref{eq: c24} and \eqref{eq:Cap1:58}), another diagonal argument yields the existence of a recovery sequence $ u_0^h \in  \Dom{\phi^h} $ for $ \phi^h $ w.r.t.~$ \phi^\infty( u_0^\infty )  $. Thus, we are only left with establishing the $ \Gamma(\AmbientSpace,\DistName) $-$ \liminf $ inequality for $ \phi^h $ in $ \overline{\Dom{\phi^\infty}} \setminus \DomainSlope{\phi^\infty} $. To this aim, take an arbitrary $ u_0^\infty \in \overline{\Dom{\phi^\infty}} $ and any sequence $ v^h \in \AmbientSpace $ converging to $ u_0^\infty $. In fact we can assume with no loss of generality that $ v^h \in \Dom{\phi^h} $ and plug $ v \equiv v^h $ in \eqref{eq:cap1:78bis} with $s=0$, $ \phi \equiv \phi^h $ and $ u_t \equiv \FlowName_t^h(u_0^h) $, where $ u_0^h \in \overline{\Dom{\phi^h}} $ is some sequence converging to $ u_0^\infty $ (which exists by what we have seen above).  Thanks to \eqref{eq:ptwse-conv-strong-b}, we can pass to the limit as $ h \to \infty $ in the corresponding inequality to infer (in particular) that
\begin{equation*}\label{eq:evi-lim-gamma}
    0 \le  \sfE\lambda t \left(  \liminf_{h\to\infty}\phi^h(v^h)  - \phi^\infty(\FlowName_t^\infty(u_0^\infty)) \right) \quad \forevery t>0 , 
\end{equation*}  
whence
$$
\phi^\infty(u_0^\infty) = \lim_{t\downarrow 0} \phi^\infty(\FlowName_t^\infty(u_0^\infty)) \le \liminf_{h\to\infty}\phi^h(v^h) ,
$$
 i.e.~also the $ \Gamma(\AmbientSpace,\DistName) $-$ \liminf $ inequality for $ \phi^h $ holds. Let us turn to slopes. At the beginning of the proof, we have shown the $ \Gamma(\AmbientSpace,\DistName) $-convergence of $ \PlainSlope{\phi^h_{}} $ to $ \PlainSlope{\phi^\infty} $ in $ \DomainSlope{\phi^\infty} $. Hence, upon recalling again the identity $ \PlainSlope{\phi^h} \equiv \GSlopeE{\lambda}{\phi^h} $ in $ \DomainSlope{\phi^h} $ (for all $ h \in \overline{\N} $), we are only left with proving the $ \Gamma(\AmbientSpace, \DistName) $-$ \liminf $ inequality for $ \GSlopeE{\lambda}{\phi^h} $ in $ \overline{\Dom{\phi^\infty}} $. To this aim, take an arbitrary $ u_0^\infty \in \overline{\Dom{\phi^\infty}} $ and any sequence $ x^h \in \AmbientSpace $ converging to $ u_0^\infty $. We can assume with no loss of generality that $ \liminf_{h\to\infty} \GSlope{\lambda}{\phi^h}{x^h} < + \infty $. Given an arbitrary $ y \in \Dom{\phi^\infty} $, let $ y^h \in \Dom{\phi^h} $ be any recovery sequence for $ \phi^h $ w.r.t.~$ \phi^\infty(y) $. By passing to the limit as $ h \to \infty $ in the global $ \lambda $-slope inequality \eqref{eq:cap1:89} with $ \phi \equiv \phi^h $, $ x \equiv x^h $ and $ y \equiv y^h $, and exploiting the just proved $ \Gamma(\AmbientSpace,\DistName) $-convergence of $ \phi^h $ to $ \phi^\infty $, we end up with
\begin{equation}\label{eq:gamma-liminf-last}
\phi^\infty(y) \ge \phi^\infty(u_0^\infty) - \left(  \liminf_{h\to\infty} \GSlope{\lambda}{\phi^h}{x^h} \right) \Dist{y}{u_0^\infty} + \frac{\lambda}{2} \DistSquare{y}{u_0^\infty} \quad \forevery y \in \Dom{\phi^\infty} ,  
\end{equation} 
which implies $ u_0^\infty \in \Dom{\phi^\infty} $ along with the $ \Gamma(\AmbientSpace, \DistName) $-$ \liminf $ inequality for the (global) slope $ \GSlope\lambda{\phi^\infty}{u_0^\infty} \le \liminf_{h\to\infty} \GSlope{\lambda}{\phi^h}{x^h} $.
\end{proof}

\begin{remark}
  In particular, the pointwise convergence
  of the quadratic Moreau--Yosida regularizations
  \eqref{eq:intro-MY-conv}
  is a sufficient condition
  for the convergence of the flows
  (see Corollary~\ref{cor:MY-conv} for a precise statement
  including the existence of the limit flow).
\end{remark}

\subsection{Existence of the limit flow} \label{sect:flow-conv-noflow}

Under $ \Gamma $-convergence assumptions on $ \phi^h $ and $ \PlainSlope{\phi^h} $ in agreement with condition \SL \ of Theorem \ref{lem:conv-flow}, along with a convexity requirement on the limit functional $ \phi^\infty $, we can prove that the $ \EVIshort \lambda $-gradient flow of $ \phi^\infty $ exists \emph{as a consequence} of the existence of the $ \EVIshort \lambda $-gradient flows of $ \phi^h $. 

\begin{theorem}[Existence of the $ \EVIshort{\lambda} $-gradient flow of the limit functional]\label{lem:cauchy}
 Let $\phi^h : \AmbientSpace \rightarrow (-\infty,+\infty] $, $ h \in \overline{\N} $, be a family of proper l.s.c.\ functionals such that:
\begin{itemize}
\item for every $ h \in {\N} $, $ \phi^h $ generates an $\EVIshort\lambda$-gradient flow $ \FlowName^h $;
\item $\phi^\infty$ has complete sublevels and satisfies any one of the following assumptions:
\begin{itemize}
\item[\textbullet] $ \phi^\infty $ is approximately $ \lambda $-convex;
\item[\textbullet]  $ \Dom{\phi^\infty} $  is a geodesic subset of $ \AmbientSpace $;
\item[\textbullet] $ \overline{\Dom{\phi^\infty}} $ is a geodesic subset of $ \AmbientSpace $ and the $ \Gamma(\AmbientSpace,\DistName) $-$ \liminf $ inequality
\begin{equation}\label{extra-gammaliminf}
	\phi^\infty(x)	\le \underset{h\to\infty}{\Gamma(\AmbientSpace,\DistName)\text{-}\liminf}\,\phi^h_{}\,(x) \quad \forevery x \in \overline{\Dom{\phi^\infty}} 
\end{equation}
holds.
\end{itemize}
\end{itemize}
Suppose that for every $ u_0^\infty \in \DomainSlope{\phi^\infty} $ assumptions \eqref{eq:Gamma-flow} and \eqref{id-gammalimsup-slope} hold (note that \eqref{id-gammalimsup-slope} is condition \SL~of Theorem \ref{lem:conv-flow}; equivalently, one can require any of the conditions \SGS~or \SY, with in addition the completeness of the sublevels of every $\phi^h$ in the case of \SY~-- see Remark \ref{about:impli}).

Then the $ \EVIshort \lambda $-gradient flow $ \FlowName^\infty $ of $ \phi^\infty $ exists in $ \overline{\Dom{\phi^\infty}} $, and
all the properties stated in
Corollary \ref{coro-flow} apply. 
\end{theorem}
\begin{proof}
If $ \Dom{\phi^\infty} $ or $ \overline{\Dom{\phi^\infty}} $ is a geodesic subset (together with \eqref{extra-gammaliminf} in the latter case), Proposition \ref{prop:geodesic-convexity} below ensures that $ \phi^\infty $ is strongly $ \lambda $-convex in $ \Dom{\phi^\infty} $, so we can assume without loss of generality that $ \phi^\infty $ is approximately $ \lambda $-convex. 

\medskip 
\noindent\textit{Step 1: Pointwise convergence of $ u_t^h $.}\\[2pt]
	Given any $ u_0^\infty \in \DomainSlope{\phi^\infty} $, thanks to \eqref{eq:Gamma-flow} and \eqref{id-gammalimsup-slope}  Theorem \ref{thm-equiv-yos-psi} ensures that there exists a recovery sequence $ u_0^h \in  \DomainSlope{\phi^h} $ for $ \phi^h $ w.r.t.~$ \phi^\infty(u_0^\infty) $ satisfying $ \limsup_{h \to \infty}  \MetricSlope{\phi^h}{u_0^h} \le \MetricSlope{\phi^\infty}{u_0^\infty}  $. Our first goal is to show that the sequence $ u_t^h := \FlowName^h_t(u_0^h) $ converges to some limit for every fixed $ t>0 $; to this purpose, for the moment we will assume with no loss of generality that $ \lambda \le 0 $. By virtue of the hypotheses on $\phi^\infty  $ and Corollary \ref{exi-mini}, for each $ \tau \in (0,\tau_o^\infty \wedge 1 ) $ and $ \eta>0 $, where $ \tau_o^\infty $ stands for the quantity defined in \eqref{tau-zero} with $ \phi \equiv \phi^\infty $ (recall Proposition \ref{le:bfb}), we can assert that there exists a $(\tau,\eta)$-discrete minimizing movement associated with $ \phi^\infty $ starting from $ U^{0}_\taueta \equiv u_0^\infty $. We let $ \big\{ U^{n}_\taueta \big\}_{n\in \N} \subset \DomainSlope{\phi^\infty} $ denote (any) such movement. Moreover, for every fixed $ n \in \N $ we let $ [  U^{n}_\taueta ]^h \in  \DomainSlope{\phi^h} $ denote any recovery sequence for $ \phi^h $ w.r.t.~$\phi^\infty( U^{n}_\taueta ) $ satisfying $ \limsup_{h \to \infty}  \MetricSlope{\phi^h}{ [  U^{n}_\taueta ]^h } \le \MetricSlope{\phi^\infty}{  U^{n}_\taueta}  $. As a consequence, given an arbitrary $ \delta \in (0,\tau) $ (to be selected more carefully below), we can pick $ h_{\delta,\taueta} \in \N $ so large that 
\begin{equation}\label{thm-cauchy-1} 
\begin{gathered}
\Dist{[U^{n}_\taueta]^h}{U^{n}_\taueta} \le \delta , \quad \left| \phi^h([U^{n}_\taueta]^h)-\phi^\infty(U^{n}_\taueta) \right| \le \delta , \quad \MetricSlopeSquare{\phi^h}{[U^{n}_\taueta]^h} \le  \MetricSlopeSquare{\phi^\infty}{U^{n}_\taueta}  + \delta \\
\forevery n \in \N : \, (n-1) \tau < t , \quad \forevery h \in \N : \, h \ge h_{\delta,\taueta} . 
\end{gathered}
\end{equation}
Note that we implicitly mean $ [U^{0}_\taueta]^h := u_0^h $. Upon requiring in addition that $ 2(\eta-\lambda)\tau \le 1 $, by iterating the rightmost estimate in \eqref{eq:cap4:2a} (applied to $ \lambda' = \eta - \lambda $ and $ \phi\equiv\phi^\infty $) and exploiting the numerical inequality $ 1-\alpha \ge \rme^{-2\alpha} $, valid at least for all $\alpha\in[0,1/2]$, we easily obtain
\begin{equation}\label{eq:cauchy:slope}
\MetricSlope{\phi^\infty}{U^{n}_\taueta} \le \rme^{2(\eta-\lambda)n\tau} \MetricSlope{\phi^\infty}{u_0^\infty} \le  \rme^{2(\eta-\lambda)(t+1)} \MetricSlope{\phi^\infty}{u_0^\infty} =: M_t \quad \forevery n \in \N : \, (n-1) \tau < t .
\end{equation}
In particular, the validity of \eqref{thm-cauchy-1} and \eqref{eq:cauchy:slope} and the leftmost estimate in \eqref{eq:cap4:2a} yield
\begin{equation}\label{eq:cauchy:slope-bis} 
\begin{gathered}
\MetricSlope{\phi^h}{[U^{n}_\taueta]^h} \le \sqrt{M_t^2 + \delta} \le M_t+1 , \quad \frac{\Dist{[U^{n}_\taueta]^h}{[U^{n-1}_\taueta]^h}}{\tau} \le 2 M_t+ \frac{2\delta}{\tau} \le 2(M_t+1) \\ 
\forevery n \ge 1 : \, (n-1) \tau < t , \quad \forevery h \in \N : \, h \ge h_{\delta,\taueta} .
\end{gathered}
\end{equation} 
Hence, thanks to \eqref{thm-cauchy-1}, \eqref{eq:cauchy:slope}, \eqref{eq:cauchy:slope-bis} and \eqref{eq:5}, \eqref{eq:6}, \eqref{eq:cap4:2a}, it is not difficult to deduce the bounds  
\begin{equation}\label{thm-cauchy-2}
\begin{gathered}
\begin{aligned}
   \tau \left(1-\tfrac \eta2 \tau \right)^2 \MetricSlopeSquare{\phi^h}{[U_\taueta^{n}]^h} \le & \, \frac{\DistSquare{[U_\taueta^{n}]^h}{[U_\taueta^{n-1}]^h} } \tau +  \left(8 M_t + 13 \right) \delta , \\
    \left(1-\tfrac {\eta-\lambda}2 \tau\right)\frac{\DistSquare{[U_\taueta^{n}]^h}{[U_\taueta^{n-1}]^h}} \tau
    \le & \,
    \phi^h([U_\taueta^{n-1}]^h)-
    \phi^h([U_\taueta^{n}]^h) +  \left(8 M_t + 6 \right) \delta
\end{aligned}
\\
\forevery n \ge 1 : \, (n-1) \tau < t , \quad \forevery h \in \N : \, h \ge h_{\delta,\taueta} .  
\end{gathered}
\end{equation}
Having at our disposal \eqref{thm-cauchy-2}, we are in a position to apply Theorem \ref{lem:Error-est-approx}. To this aim, for each $ h \in {\N} $
$$ 
\text{let $ \Pch U \taueta $ denote the piecewise-constant interpolant of $ \big\{ [U^{n}_\taueta]^h \big\}_{n \in \N}$}
$$
according to \eqref{eq:cap1:66}, whereas $ \Pc U \taueta $ is the piecewise-constant interpolant of the limit movement $ \big\{  U^{n}_\taueta \big\}_{n \in \N} $. If we let $ \gamma $ and $ t_\tau $ be as in \eqref{eq:46}, put $ M'_t := 8M_t+13 $ and require further that $ 4\gamma \tau \le 1 $, we can indeed invoke Theorem \ref{lem:Error-est-approx} with $ \phi \equiv \phi^h $, $ U^n_\taueta \equiv [U^{n}_\taueta]^h $, $ \eps=M^\prime_t \delta $ and $ \FlowName \equiv \FlowName^h $, so that \eqref{eq:24:epsilon} reads 
	\begin{equation} \label{eq:cauchy-3}
\Dist{u_t^h}{\Pch U \taueta (t)}
\le \left( \sqrt{\tau
	t_\tau} + t_\tau - t \right) \rme^{\gamma t_\tau} 
\MetricSlope{\phi^h}{u_0^h} +
2\sqrt{\frac{M'_t \delta}{\tau} t_\tau \, \sfE{2 \gamma}{t_\tau} } \quad \forevery h \in \N : \, h \ge h_{\delta,\taueta} .
\end{equation}
Now take any sequence $ \tau_k \downarrow 0 $ satisfying $ \tau_k \in (0,\tau_o^\infty \wedge 1 ) $ and $ 4\gamma\tau_k \le 1 $ for all $ k \in \N $; the leftmost estimates in \eqref{thm-cauchy-1} and \eqref{eq:cauchy:slope-bis} plus \eqref{eq:cauchy-3} with $ \tau \equiv \tau_k $ and $ \delta = \tau_k^2 $ in particular yield 
 \begin{equation}\label{eq:cauchy-6-intermedia}
 \begin{gathered}
 \Dist{u_t^h}{\Pc U {\tau_k,\eta} (t)} \le \tau_k^2 +   \left( \sqrt{\tau_k
 	t_{\tau_k}} + t_{\tau_k} - t \right) \rme^{\gamma t_{\tau_k}}  (M_t+1)+
 2\sqrt{M'_t \, \tau_k  \, t_{\tau_k} \, \sfE{2 \gamma}{t_{\tau_k}} }  \\
 \forevery k \in \N , \quad  \forevery h \in \N : \, h \ge h_{\tau^2_k,\tau_k,\eta} =: h_{k,\eta} ,
\end{gathered}
 \end{equation} 
whence we deduce that 
 $$
 \lim_{ (k,j) \to (\infty,\infty) }  \Dist{\Pc U {\tau_k,\eta} (t)}{\Pc U {\tau_j,\eta} (t)} =0 , 
 $$
namely $ \big\{  \Pc U {\tau_k,\eta} (t) \big\}_{k \in \N}  $ is a Cauchy sequence. On the other hand, by construction this sequence lies in the (complete) sublevel $ \{ x \in \AmbientSpace : \phi^\infty(x) \le \phi^\infty(u_0^\infty) < +\infty \} $, thus it  converges to a certain limit $ u_t^\infty \in \Dom{\phi^\infty} $ as $ k \to \infty $, which also belongs to $ \DomainSlope{\phi^\infty} $ thanks to \eqref{eq:cauchy:slope} and the fact that the slope of $ \phi^\infty $ is l.s.c.~(recall the identity $ \PlainSlope{\phi^\infty} \equiv \GSlopeE{\lambda}{\phi^\infty} $ ensured by Proposition \ref{lem:app-conv-slope}). Still \eqref{eq:cauchy-6-intermedia} then implies that $ u_t^h $ converges to the same limit as $ h \to \infty $. Because the argument works for all $ t \ge 0 $, we have therefore established that the sequence of curves $ \{  u_t^h \}_{t \ge 0}  $ converges pointwise to a curve $ \{  u_t^\infty \}_{t \ge 0} \subset \DomainSlope{\phi^\infty} $. Note that such a limit curve is continuous (in fact locally Lipschitz on $[0,+\infty)$) as a consequence of the estimate $ \MetricSlope{\phi^h}{u_t^h} \le \rme^{-\lambda t}  \MetricSlope{\phi^h}{u_0^h} $, which is stable as $h \to \infty$.  
 
\medskip\noindent\textit{Step 2: The limit curve solves the $ \EVIshort\lambda $-inequality.}\\[2pt]
 At this point we can drop the assumption $ \lambda \le 0 $. In order to prove that $\{  u_t^\infty \}_{t \ge 0} $ is in fact a solution of $ \EVI \AmbientSpace \DistName {\phi^\infty} \lambda$ starting from $ u_0^\infty $, by virtue of Theorem \ref{thm:uniqueness} it is enough to show that it satisfies \eqref{eq:cap1:78bis} w.r.t.~$ \phi^\infty $ for all $ t>s\ge 0 $. Given any $ v^\infty \in \DomainSlope{\phi^\infty} $ and a recovery sequence $ v^h \in  \Dom{\phi^h} $ for $ \phi^h $ w.r.t.~$ \phi^\infty(v^\infty) $, still \eqref{eq:cap1:78bis} with $ \phi \equiv \phi^h $, $ u_t \equiv u_t^h $ and $ v \equiv v^h $ entails 
\begin{equation}\label{evi-zero}
    \frac {\rme^{\lambda(t-s)}}2\DistSquare{u_t^h}{v^h}-
    \frac 12 \DistSquare{u_s^h}{v^h}\le
    \sfE\lambda{t-s}\left(\phi^h(v^h)-\phi^h(u_t^h)\right) \quad \forevery t,s \ge 0 : \, t >s .
\end{equation}
We can then pass to the limit in \eqref{evi-zero} as $ h \to \infty $ upon exploiting the $ \Gamma(\AmbientSpace,\DistName) $-convergence of $ \phi^h_{} $ to $ \phi^\infty $ in $ \DomainSlope{\phi^\infty} $ along with the just established convergence of $ u_t^h $ to $ u_t^\infty \in \DomainSlope{\phi^\infty} $, obtaining 
\begin{equation*}\label{evi-zero-bis}
\frac {\rme^{\lambda(t-s)}}2\DistSquare{u_t^\infty}{v^\infty}-
\frac 12 \DistSquare{u_s^\infty}{v^\infty}\le
\sfE\lambda{t-s}\left(\phi^\infty(v^\infty)-\phi^\infty(u_t^\infty)\right) \quad \forevery t,s \ge 0 : \, t >s ,
\end{equation*}
i.e.~the desired $  \EVIshort \lambda  $-inequality up to the fact that $ v^\infty $ belongs to $\DomainSlope{\phi^\infty} $. Nevertheless, in order to extend it to all $ v^\infty \in \Dom{\phi^\infty} $, it suffices to invoke the density of $ \DomainSlope{\phi^\infty} $ in $ \Dom{\phi^\infty} $ w.r.t.~$ \DistName_{\phi^\infty} $ (Theorem \ref{le:slope_by_Ekeland}). As $ u_0^\infty \in \DomainSlope{\phi^\infty} $ is arbitrary, we have thus proved the existence of the $ \EVIshort \lambda $-gradient flow $ \FlowName^\infty $ of $ \phi^\infty $ at least in $ \DomainSlope{\phi^\infty} $; on the other hand, thanks to Proposition \ref{cor:gf} and again Theorem \ref{le:slope_by_Ekeland}, we can finally assert that $ \FlowName^\infty $ exists in the whole $ \overline{\Dom{\phi^\infty}} $. 
\end{proof}

\begin{remark}
	From the above proof, it is clear that the statement remains true under the milder requirement that $ \phi^\infty $ be approximately $ \lambda_0 $-convex for some $ \lambda_0 \le \lambda $.
\end{remark}

 We complement Theorem \ref{lem:cauchy} with two results clarifying the role of the $ \Gamma $-convergence hypotheses and of approximate $ \lambda $-convexity.

\subsubsection[$ {\Gamma} $-convergence consequences of the assumptions]{$ \boldsymbol{\Gamma} $-convergence consequences of the assumptions}\label{cons-assumpt}

The following result clarifies the consequences of the $ \Gamma $-convergence hypotheses \eqref{eq:Gamma-flow} and \eqref{id-gammalimsup-slope} alone, independently of the existence of the limit flow or of convexity assumptions on $ \phi^\infty $.

\begin{proposition}[$ \Gamma $-convergence consequences of the assumptions]\label{prop:gamma-consequences}
Let $\phi^h : \AmbientSpace \rightarrow (-\infty,+\infty] $, $ h \in \overline{\N} $, be a family of proper l.s.c.~functionals generating $\EVIshort\lambda$-gradient flows $ \FlowName^h $ for all $ h \in {\N} $. Suppose that $ \phi^\infty $ has complete sublevels and that assumptions \eqref{eq:Gamma-flow} and \eqref{id-gammalimsup-slope} hold for every $ u_0^\infty \in \DomainSlope{\phi^\infty} $. Then:
\begin{enumerate}[\upshape (a)]
\item\label{gamma-cons-a} The $ \Gamma(\AmbientSpace,\DistName) $-convergence of $ \phi^h $ to $ \phi^\infty $, and of $ \PlainSlope{\phi^h_{}} $ and $ \GSlopeE{\lambda}{\phi^h} $ to $ \PlainSlope{\phi^\infty} \equiv \GSlopeE{\lambda}{\phi^\infty} $, holds in $ \Dom{\phi^\infty} $.
\item\label{gamma-cons-b} If in addition $ \phi^\infty $ is approximately $ \lambda $-convex, all the above convergences extend to $ \overline{\Dom{\phi^\infty}} $.
\end{enumerate}
\end{proposition}
\begin{proof}
Note first that $ \phi^\infty $ is automatically quadratically bounded from below: indeed, Lemma \ref{lem:quad-bd-unif} ensures that the $ \phi^h $'s are uniformly quadratically bounded from below, and the $ \Gamma(\AmbientSpace,\DistName) $-$ \limsup $ inequality in \eqref{eq:Gamma-flow} preserves such a bound. Indeed, let us denote by $ Q(x) $ the uniform quadratic bound from below given by the r.h.s.~of \eqref{liminf-extra}. By passing to the limit as $ h \to \infty $ (using a recovery sequence) we readily obtain 
\begin{equation}\label{qb}
\phi^\infty(x) \ge Q(x) \quad \forevery x \in \DomainSlope{\phi^\infty} . 
\end{equation}
Let $ \hat{x} \in \Dom{\phi^\infty} \setminus \DomainSlope{\phi^\infty} $. By using, for instance, Theorem \ref{thm:technical-DeGiorgi} with $ \psi \equiv \mathrm{I}_{[0,1)} $ (note that the corresponding functional $\YosPsi\taustar\psi{\phi^\infty}{\hat{x}}$ is certainly finite for $ \tau_\star $ small enough by lower semicontinuity), for any $ \tau \in (0,\taustar) $ we can find $ x_\tau \in  \DomainSlope{\phi^\infty} $ satisfying $ \Dist{x_\tau}{\hat{x}} < \tau $ and $ \phi^\infty(x_\tau)  \le \phi^\infty(\hat{x}) $, which is enough to pass to the limit in \eqref{qb} with $  x \equiv x_\tau $ as $ \tau \to 0 $, guaranteeing that \eqref{qb} does hold in the whole of $ \Dom{\phi^\infty} $. 

\medskip\noindent\eqref{gamma-cons-a}
From Theorem \ref{thm-equiv-yos-psi} we know that the $ \Gamma (\AmbientSpace,\DistName)$-convergence of $ \phi^h $ takes place in $ \DomainSlope{\phi^\infty} $. Moreover, upon exploiting the identity $ \PlainSlope{\phi^h} \equiv \GSlopeE{\lambda}{\phi^h} $ in $ \DomainSlope{\phi^h} $, one can reason similarly to the beginning of the proof of Corollary \ref{coro-flow} to infer that \eqref{eq:gamma-liminf-quater-bis} holds for every $ y \in \DomainSlope{\phi^\infty} $. In order to pass from such an inequality to the $ \Gamma(\AmbientSpace,\DistName) $-$\liminf$ bound $ \liminf_{h\to\infty} \MetricSlope{\phi^h}{x^h} \ge \MetricSlope{\phi^\infty}{x} $, we cannot rely on Proposition \ref{char-slope} (which requires the existence of $ \FlowName^\infty $). Nevertheless, since $ \phi^\infty $ has complete sublevels and is quadratically bounded from below, Theorem \ref{le:slope_by_Ekeland} guarantees that $ \DomainSlope{\phi^\infty} $ is dense in $ \Dom{\phi^\infty} $ w.r.t.~$ \DistName_{\phi^\infty} $, whence \eqref{eq:gamma-liminf-quater-bis} actually holds for every $ y \in \Dom{\phi^\infty} $ and therefore $ \PlainSlope{\phi^h_{}} $ satisfies the $ \Gamma(\AmbientSpace,\DistName) $-$\liminf$ inequality in $ \DomainSlope{\phi^\infty} $ w.r.t.~$ \GSlopeE{\lambda}{\phi^\infty} $. A completely analogous argument (we refer to \eqref{eq:gamma-liminf-last}) ensures the same for $ \GSlopeE{\lambda}{\phi^h} $. Combined with \eqref{id-gammalimsup-slope}, we deduce the $ \Gamma(\AmbientSpace,\DistName) $-convergence of both $ \PlainSlope{\phi^h_{}} $ and $  \GSlopeE{\lambda}{\phi^h}  $ to $ \PlainSlope{\phi^\infty} \equiv \GSlopeE{\lambda}{\phi^\infty}  $ in $ \DomainSlope{\phi^\infty} $.

In order to extend these convergences to $ \Dom{\phi^\infty} $, given an arbitrary $ y \in \Dom{\phi^\infty}  $ and any sequence $ y^h \in \AmbientSpace $ converging to $ y $, for all $ x \in \DomainSlope{\phi^\infty} $ we pick a recovery sequence $ x^h \in  \DomainSlope{\phi^h} $ such that $ \phi^h(x^h) $ and $ \MetricSlope{\phi^h}{x^h} $ converge to $ \phi^\infty(x) $ and $ \MetricSlope{\phi^\infty}{x} $, respectively (which exists by the just established $ \Gamma(\AmbientSpace,\DistName) $-convergence in $ \DomainSlope{\phi^\infty} $). Passing to the limit in the global $ \lambda $-slope inequality \eqref{eq:cap1:89} with $\phi \equiv \phi^h$, $ x \equiv x^h $ and $ y \equiv y^h $, we obtain
\begin{equation}\label{eq:rem-assumption-1}
\liminf_{h\to\infty} \phi^h(y^h) \ge \phi^\infty(x) - \MetricSlope{\phi^\infty}{x}\,\Dist{y}{x} + \frac{\lambda}{2}\DistSquare{y}{x} .
\end{equation}
Choosing $ x \equiv  y_{\taueta} $ in \eqref{eq:rem-assumption-1} and letting $ \tau \downarrow 0 $, by combining \eqref{eq:85} (e.g.~with $ \tau_o \equiv 2\tau $) and \eqref{eq:cap1:4}, recalling \eqref{p3}, the r.h.s.~of \eqref{eq:rem-assumption-1} converges to $ \phi^\infty(y) $, which establishes the $ \Gamma(\AmbientSpace,\DistName) $-$ \liminf $ inequality for $ \phi^h  $ w.r.t.~$ \phi^\infty $ in $ \Dom{\phi^\infty} $. The $ \Gamma(\AmbientSpace,\DistName) $-$ \limsup $ inequality for $ \phi^h_{} $ in $ \Dom{\phi^\infty} $ follows from the validity of the latter in $ \DomainSlope{\phi^\infty} $ and the density of $ \DomainSlope{\phi^\infty} $ in $ \Dom{\phi^\infty} $ w.r.t.~$ \DistName_{\phi^\infty} $, by a standard diagonal argument. The $ \Gamma(\AmbientSpace,\DistName) $-convergence of $ \PlainSlope{\phi^h_{}} $ and $ \GSlopeE{\lambda}{\phi^h} $ to $ \PlainSlope{\phi^\infty} \equiv \GSlopeE{\lambda}{\phi^\infty} $ in $ \Dom{\phi^\infty} $ then follows as in the last part of the proof of Corollary \ref{coro-flow}.

\medskip\noindent\eqref{gamma-cons-b}
The approximate $ \lambda $-convexity of $ \phi^\infty $ ensures the existence of $ \FlowName^\infty $ in $ \overline{\Dom{\phi^\infty}} $ (Theorem \ref{lem:cauchy}) and therefore the validity of the conclusions of Corollary \ref{coro-flow}, which yield all the $ \Gamma(\AmbientSpace,\DistName) $-convergence properties in $ \overline{\Dom{\phi^\infty}} $.
\end{proof}

\subsubsection{The geodesic case}\label{geodesic-case}

The local inequalities of Proposition \ref{lem:disc-stab}, applied to the $ (\taueta) $-discrete minimizing movement associated with $ \phi^\infty $, are a crucial tool in the proof of Theorem \ref{lem:cauchy}. Indeed, thanks to \eqref{thm-cauchy-2} and Theorem \ref{lem:Error-est-approx} applied to  $ \FlowName^h $ and the approximate movement $ \big\{  [U^{n}_\taueta]^h \big\}_{n \in \N} $, we can infer that the piecewise-constant interpolant of the latter is quantitatively close to $ u_t^h = \FlowName_{t}^h(u_0^h) $ and thus establish the key Cauchy estimate that eventually allows one to prove that $ \{ u_t^h \}_{h \in \N} $ is convergent. This is the only point where we take advantage of the assumption of approximate $ \lambda $-convexity for $ \phi^\infty $. On the other hand, from Theorem \ref{thm:Daneri} we know that if $ \Dom{\phi^\infty} $ is an approximate length subset of $ \AmbientSpace $ (which is true e.g.~whenever $ \AmbientSpace \equiv \overline{\Dom{\phi^\infty}} $ is a length space) and the $ \EVIshort \lambda $-gradient flow of $ \phi^\infty $ exists in $ \Dom{\phi^\infty} $, then $ \phi^\infty $ must be (approximately) $ \lambda $-convex. Hence, to some extent, it is a necessary assumption.

The following result shows that, if $\Dom{\phi^\infty}$ is known to be a geodesic subset, the $\lambda$-convexity of $\phi^\infty$ is in fact a consequence of the remaining hypotheses.

\begin{proposition}[Strong $\lambda$-convexity in the geodesic case]\label{prop:geodesic-convexity}
Under the hypotheses of Proposition \ref{prop:gamma-consequences}, the following implications hold:
\begin{enumerate}[\upshape (a)]
\item\label{geod-a} If $\overline{\Dom{\phi^\infty}}$ is a geodesic subset of $\AmbientSpace$ {(}Definition \ref{geo-geo}{)} and the $ \Gamma(\AmbientSpace,\DistName) $-$ \liminf $ inequality \eqref{extra-gammaliminf} holds, then $\Dom{\phi^\infty}$ is also a geodesic subset.
\item\label{geod-b} If $\Dom{\phi^\infty}$ is a geodesic subset of $\AmbientSpace$, then $\phi^\infty$ is strongly $\lambda$-convex in $\Dom{\phi^\infty}$.
\end{enumerate}
In particular, in both cases $\phi^\infty$ is approximately $\lambda$-convex.
\end{proposition}
\begin{proof}
Note that $\phi^\infty$ is automatically quadratically bounded from below, as observed in the proof of Proposition \ref{prop:gamma-consequences}. Let $ x_0 , x_1 \in \Dom{\phi^\infty} $ and $ \vartheta \in (0,1) $, and let $\Gdc$ be a geodesic in $\overline{\Dom{\phi^\infty}}$ {(}for \eqref{geod-a}{)} or in $\Dom{\phi^\infty}$ {(}for \eqref{geod-b}{)} connecting $x_0$ to $x_1$. By Proposition \ref{prop:gamma-consequences}\eqref{gamma-cons-a}, it is possible to pick recovery sequences $ x_0^h , x_1^h \in  \Dom{\phi^h} $ for $ \phi^h $ w.r.t.~$ \phi^\infty(x_0) , \phi^\infty(x_1) $, respectively. If $ \Gdc_\vartheta \in \Dom{\phi^\infty} $, the same proposition provides a recovery sequence $ \Gdc_\vartheta^h \in \Dom{\phi^h} $ converging to $ \Gdc_\vartheta $. If, on the contrary, $ \Gdc_\vartheta \in \overline{\Dom{\phi^\infty}} \setminus \Dom{\phi^\infty} $ {(}which may only occur in case \eqref{geod-a}{)}, a diagonal argument based on the $ \Gamma(\AmbientSpace,\DistName) $-$ \limsup $ inequality at points of $ \Dom{\phi^\infty} $ close to $ \Gdc_\vartheta $ still yields a sequence $ \Gdc_\vartheta^h \in \Dom{\phi^h} $ converging to $ \Gdc_\vartheta $. 

Upon reasoning similarly to the proof of Theorem \ref{thm:Daneri}\eqref{e-a} provided in \cite{Muratori-SavareI}, we easily obtain the following estimate:
\begin{equation}\label{eq:conv-app-1}
\phi^h(\FlowName_t^h(\Gdc_\vartheta^h)) \le (1-\vartheta)\phi^h(x_0^h) + \vartheta\phi^h(x_1^h) + \frac{(1-\vartheta)\DistSquare{\Gdc_\vartheta^h}{x_0^h} + \vartheta\DistSquare{\Gdc_\vartheta^h}{x_1^h} - \rme^{\lambda t}\vartheta(1-\vartheta) \DistSquare{x_0^h}{x_1^h} }{2 \sfE \lambda t} ,
\end{equation}
for all $ h \in \N $ and $ t>0 $. Recall that \eqref{eq:conv-app-1} can be deduced by using \eqref{eq:cap1:78bis} with $s=0$, $ \phi \equiv \phi^h $, $ u_t \equiv \FlowName_t^h(\Gdc_\vartheta^h)  $, first applied to $ v\equiv x_0^h $  then to $ v \equiv x_1^h $, multiplying the two resulting estimates by $ 1-\vartheta $ and $ \vartheta $, respectively, and summing them up exploiting the numerical inequality $ (1-\vartheta)a^2 + \vartheta b^2 \ge \vartheta(1-\vartheta)(a+b)^2 $. 

Now, let $ r>0 $ and fix $ z \in \Dom{\phi^\infty} $ such that $ \Dist{z}{\Gdc_\vartheta} < r $, along with a corresponding recovery sequence $  z^h \in \Dom{\phi^h}  $. Taking advantage of Lemma \ref{lem:uniform-time} at $ u_0 \equiv z$ and $ u_0^h \equiv z^h $ (adopting the corresponding notations), we can claim that there exists $ \underline{\mathsf t}_r>0 $ independent of $h$ such that $ \FlowName_t^h(z^h)  \in B(z^h,2r) $ for every $ h \in \N $ and every $ t \in (0,\underline{\mathsf t}_r) $. Moreover, we may assume that $h$ is so large and $ t \in (0,\underline{\mathsf t}_r) $ is so small (independently of $h$) that $ \Dist{z^h}{\Gdc_\vartheta} \le r $ and $ \rme^{\lambda^- t} \Dist{\Gdc_\vartheta^h}{z^h} \le r $; thanks to the $\lambda$-contraction property, this yields
$$
\Dist{\FlowName_t^h(\Gdc_\vartheta^h)}{\Gdc_\vartheta} \le \rme^{-\lambda t} \Dist{\Gdc_\vartheta^h}{z^h}  + \Dist{\FlowName_t^h(z^h)}{z^h}   +  \Dist{z^h}{\Gdc_\vartheta} < 4r . 
$$
Hence, if we let $ h\to\infty $ in \eqref{eq:conv-app-1} evaluated at any such $t$, we end up with
\begin{equation}\label{eq:conv-app-2}
\liminf_{h \to \infty} \inf_{v: \, \Dist{v}{\Gdc_\vartheta} < 4 r } \phi^h(v) \le (1-\vartheta)\phi^\infty(x_0) + \vartheta\phi^\infty(x_1) - \frac{\lambda}{2} \vartheta(1-\vartheta)\,\DistSquare{x_0}{x_1} .
\end{equation}
Finally, upon letting $ r \downarrow 0 $ in \eqref{eq:conv-app-2}, the $ \Gamma(\AmbientSpace,\DistName) $-$ \liminf $ inequality at $ \Gdc_\vartheta $ (recall the extra assumption \eqref{extra-gammaliminf} in case \eqref{geod-a}) yields
\begin{equation}\label{eq:conv-app-3}
 \phi^\infty(\Gdc_\vartheta) \le (1-\vartheta)\phi^\infty(x_0) + \vartheta\phi^\infty(x_1) - \frac{\lambda}{2} \vartheta(1-\vartheta)\,\DistSquare{x_0}{x_1} ,
\end{equation}
which, in particular, entails $ \Gdc_\vartheta \in \Dom{\phi^\infty} $ in case \eqref{geod-a} as well. Since this holds for every $ \vartheta \in (0,1) $ and every geodesic $ \Gdc $ in $ \overline{\Dom{\phi^\infty}} $ connecting $ x_0 $ to $ x_1 $, we can deduce that $ \Dom{\phi^\infty} $ is itself a geodesic subset. In both cases, \eqref{eq:conv-app-3} shows that $ \phi^\infty $ is strongly $ \lambda $-convex in $ \Dom{\phi^\infty} $.
\end{proof}

\begin{remark}\label{rem:geodesic-vs-length}
The above argument fails in general if $ \Gdc_\vartheta $ is merely a $ (\vartheta,\eps) $-intermediate point between $ x_0 $ and $ x_1 $. Indeed, in this case the r.h.s.~of \eqref{eq:conv-app-2} is perturbed by the term
$$
\frac{\eps^2 \vartheta^2(1-\vartheta)^2}{2\sfE \lambda t} \, \DistSquare{x_0}{x_1}
$$
subject to $  t \in (0,\underline{\mathsf{t}}_r) $, which blows up as $ r \downarrow 0 $. Hence, in our strategy, the assumption that $ \overline{\Dom{\phi^\infty}} $ is a geodesic subset cannot be weakened to merely requiring that it is an approximate length subset.
\end{remark}

\subsection[Existence of the limit flow: the {EDI} case]{Existence of the limit flow: the {\textrm{EDI}} case} \label{sect:flow-conv-edi}

The approximate $ \lambda $-convexity of $ \phi^\infty $ assumed in Theorem \ref{lem:cauchy} can be replaced by the {requirement} that $ \phi^\infty $ admits {EDI-curves} (recall Definition \ref{def: max-slope}) starting from every point in $ \DomainSlope{\phi^\infty} $.
In particular, this is the case if
$ \phi^\infty $ has sublevels that are compact
in every closed ball of $ \AmbientSpace $
and $ \PlainSlope{\phi^\infty} $ is lower semicontinuous.
We stress that no compactness assumption on the sublevels
of the approximating functionals $ \phi^h $ is required.

\begin{theorem}[Existence of the $ \EVIshort{\lambda} $-gradient flow: the {EDI} case]\label{energy-dissipation-convergence}
Let $\phi^h : \AmbientSpace \rightarrow (-\infty,+\infty] $, $ h \in \overline{\N} $, be a family of proper l.s.c.~functionals such that:
\begin{itemize}
\item for every $ h \in {\N} $, $ \phi^h $ generates an $\EVIshort\lambda$-gradient flow $ \FlowName^h $;
\item $\phi^\infty$ has complete sublevels and for every $ u_0 \in \DomainSlope{\phi^\infty} $ there exists an EDI-curve w.r.t.~$ \phi^\infty $ starting from $u_0$.
\end{itemize}
Suppose that for every $ u_0^\infty \in \DomainSlope{\phi^\infty} $ assumptions \eqref{eq:Gamma-flow} and \eqref{id-gammalimsup-slope} hold (note that \eqref{id-gammalimsup-slope} is condition \SL~of Theorem \ref{lem:conv-flow}; equivalently, one can require any of the conditions \SGS~or \SY, with in addition the completeness of the sublevels of every $\phi^h$ in the case of \SY~-- see Remark \ref{about:impli}).

Then the $ \EVIshort \lambda $-gradient flow $ \FlowName^\infty $ of $ \phi^\infty $ exists in $ \overline{\Dom{\phi^\infty}} $, and
all the properties stated in
Corollary \ref{coro-flow} apply.
\end{theorem}
\begin{proof}
 The main idea is to suitably adapt the strategy of proof of Theorem \ref{thm:MaxSlopeAreGFlows} provided in \cite{Muratori-SavareI}; however, several technical details need to be adjusted.

\medskip\noindent\textit{Step 1: Convergence of $ \FlowName^h $ to the {\textrm{EDI}}-curve.}\\[2pt]
 We show that for every $ v_0 \in \DomainSlope{\phi^\infty} $ and every {EDI}-curve $ \{ v_t \}_{t \ge 0} $ w.r.t.~$ \phi^\infty $ starting from $ v_0 $, there exists a sequence $ u_0^h \in \overline{\Dom{\phi^h}} $ with $ \lim_{h \to \infty} \Dist{u_0^h}{v_0} = 0 $ such that
		\begin{equation}\label{identity-edi-s}
 \lim_{h \to \infty} \Dist{\FlowName_{t}^h(u_0^h)}{v_t}	= 0 \quad \text{locally uniformly for } t \in [0,+\infty) .
	\end{equation}
To this aim, we suppose with no loss of generality that $\lambda\le 0$. Let $ v_0 \in \DomainSlope{\phi^\infty} $ and let $ \{ v_t \}_{t \ge 0} $ be an {EDI}-curve w.r.t.~$ \phi^\infty $ starting from $ v_0 $. Let us fix $ s,\eps \in (0,1) $ s.t.~$ s>\eps $. Since the map $t\mapsto \MetricSlopeSquare{\phi^\infty}{v_t}$ is Lebesgue measurable and belongs to $L^1((s,T))$ for every $T>s+2\eps$, by virtue of \cite[Lemma 4.4]{Muratori-SavareI} there exist $ \bar{t} \in (0,1) $ and $ \tau_\eps \in (0,\eps) $ such that, upon letting $t^{\eps}_{\n}:= s + \tau_\eps( \bar{t} +\n) $ and $v^{\eps}_{\n}:=v_{t^{\eps}_{\n}}$ for all $ \n \in 	\N $ satisfying  $ n \le  N_\eps $, where $ N_\eps \ge 1 $ is the unique integer complying with $ \tau_\eps( \bar{t} +N_\eps)  \le T - s < \tau_\eps( \bar{t} +N_\eps+1)$, we have 
	\begin{equation}
	\label{eq:cap2:21}
	\sum_{\n=1}^{N_{\eps}+1}\left|\tau_{\eps}\MetricSlopeSquare{\phi^\infty}{v^{\eps}_{\n-1}} -\int_{t^{\eps}_{\n-1}}^{t_{\n}^{\eps}} \MetricSlopeSquare{\phi^\infty}{v_r}\,\d r\right| < \eps .
	\end{equation}
  In particular, due to \eqref{eq:cap2:21}, $ v^{\eps}_{\n} \in \DomainSlope{\phi^\infty} $ for all $ \n$ as above. Hence, thanks to \eqref{eq:Gamma-flow} and \eqref{id-gammalimsup-slope} (with $ u_0^\infty \equiv v^{\eps}_{\n}  $) and recalling the last statement of Theorem \ref{thm-equiv-yos-psi}, we can assert that for each $ v^{\eps}_{\n} $ there exists a recovery sequence $ [v^{\eps}_{\n}]^h \in  \DomainSlope{\phi^h} $ for $ \phi^h $ w.r.t.~$ \phi^\infty(v^{\eps}_{\n}) $ satisfying $ \limsup_{h \to \infty} \MetricSlope{\phi^h}{[v^{\eps}_{\n}]^h} \le \MetricSlope{\phi^\infty}{v^{\eps}_{\n}}  $. As a result, one can take $ h_\eps \in \N $ so large that 
 \begin{equation}\label{edi-s-h}
 \begin{gathered}
\Dist{[v^{\eps}_{\n}]^h}{v^{\eps}_{\n}} \le \tau_\eps^3 , \quad \left| \phi^h([v^{\eps}_{\n}]^h) - \phi^\infty(v^{\eps}_{\n}) \right| \le \tau_\eps^2, \quad \MetricSlopeSquare{\phi^h}{[v^{\eps}_{\n}]^h} \le \MetricSlopeSquare{\phi^\infty}{v^{\eps}_{\n}}  + \tau_\eps \\
\forevery n \in \N : \, n \le N_\eps , \quad \forevery h \in \N : \,  h \ge h_\eps .
\end{gathered}
 \end{equation}
 For notational convenience, we set $ u_n^h := \FlowName_{\n\tau_{\eps}}^h( [v^{\eps}_0]^h ) $ and $ w_n^h  := \FlowName_{\tau_{\eps}}^h( [v^{\eps}_{\n-1}]^h ) $, for all $ n \in \N $ s.t.~$ 1 \le n \le N_\eps $. Taking advantage of the semigroup property \eqref{eq:18} and the $ \lambda $-contraction property \eqref{eq:cap1:81} applied to $  \FlowName \equiv \FlowName^h$, we obtain the following recurrence relation:
	\begin{displaymath}
	\rme^{\lambda t^{\eps}_{\n}}\Dist{[v^{\eps}_{\n}]^h}{u^{h}_{\n}}\le
	\rme^{\lambda t^{\eps}_{\n}}
	\left(\Dist{[v^{\eps}_{\n}]^h}{w^{h}_{\n}}+
	\Dist{w^{h}_{\n}}{u^{h}_{\n}}\right)
   \le
	\rme^{\lambda t^\eps_{\n}}\Dist{[v^{\eps}_{\n}]^h}{w^{h}_{\n}}+
	\rme^{\lambda t^{\eps}_{\n-1}}\Dist{[v^{\eps}_{\n-1}]^h}{u^{h}_{\n-1}},
	\end{displaymath}
	whence, a telescoping sum plus the trivial inequality $\lambda t^\eps_\n \le \lambda\tau_\eps$ yield
	\begin{equation}
	\label{eq:cap2:26}
	\max_{n \in \N: \, 1\le \n\le N_{\eps}} \rme^{\lambda t^{\eps}_{\n}} \Dist{[v^{\eps}_{\n}]^h}{u^{h}_{\n}}
	\le \sum_{\n=1}^{N_{\eps}} \rme^{\lambda\tau_{\eps}}\Dist{[v^{\eps}_{\n}]^h}{w^{h}_{\n}}.
	\end{equation}
	Let us focus on estimating the quantity $\Dist{[v^{\eps}_{\n}]^h}{w^{h}_{\n}}$. To this aim, upon applying the asymptotic expansion \eqref{eq:3} with $ t \equiv \tau_\eps $, $ \phi \equiv \phi^h $, $ u_t \equiv \FlowName_{t}^h( [v^{\eps}_{\n-1}]^h )$ and $ v \equiv [v^{\eps}_{\n}]^h $, we infer that  
	\begin{equation}
	\label{eq:cap2:22}
	\frac {\rme^{2\lambda \tau_{\eps}}}2\DistSquare{w^{h}_{\n}}{[v^{\eps}_{\n}]^h}-
	\frac 12\DistSquare{[v^{\eps}_{\n-1}]^h}{[v^{\eps}_{\n}]^h}\le
	\sfE{2\lambda}{\tau_{\eps}}\left(\phi^h([v^{\eps}_{\n}]^h)-\phi^h([v^{\eps}_{\n-1}]^h)\right)
	+\frac{\tau_\eps^2}2\MetricSlopeSquare{\phi^h}{[v^{\eps}_{\n-1}]^h};
	\end{equation}
	on the other hand, if we set $ C_T:= 8 \max_{t \in [0,T]} \Dist{v_t}{v_0} +9 $, from \eqref{edi-s-h} and \eqref{eq:cap2:22} it follows that
		\begin{equation}
		\begin{gathered}
	\label{eq:cap2:22-limit}
	 {\rme^{2\lambda \tau_{\eps}}} \DistSquare{w^{h}_{\n}}{[v^{\eps}_{\n}]^h}
	\le \DistSquare{v^{\eps}_{\n-1}}{v^{\eps}_{\n}} + 
	2\sfE{2\lambda}{\tau_{\eps}}\left(\phi^\infty(v^{\eps}_{\n})-\phi^\infty(v^{\eps}_{\n-1})\right)
	+{\tau_\eps^2}\,\MetricSlopeSquare{\phi^\infty}{v^{\eps}_{\n-1}} + C_T \, \tau_\eps^3  \\
	\forevery n \in \N : \, 1 \le n \le N_\eps , \quad \forevery h \in \N : \,  h \ge h_\eps .
	\end{gathered}
	\end{equation}
	Let us put 
	 	\begin{equation*}
	 \label{eq:36}
	 I^\eps_\n := \frac{2\sfE{2\lambda}{\tau_{\eps}}}{\tau_\eps} \left( \phi^\infty(v^{\eps}_{\n})-\phi^\infty(v^{\eps}_{\n-1}) \right)  + \int_{t_{\n-1}^{\eps}}^{t_{\n}^{\eps}}\left(\MDS vr+\MetricSlopeSquare{\phi^\infty}{v_r}\right) \d r ;
	 \end{equation*}
	by the definition of metric slope and H\"older's inequality, we have:
	\begin{equation}
	\label{eq:cap2:23}
	\DistSquare{v_{\n-1}^{\eps}}{v_{\n}^{\eps}}\le
	\tau_{\eps} \int_{t_{\n-1}^{\eps}}^{t_{\n}^{\eps}} \MDS vr\,\d r=
	\tau_\eps \, I^\eps_\n - 2\sfE{2\lambda}{\tau_{\eps}} \left( \phi^\infty(v^{\eps}_{\n})-\phi^\infty(v^{\eps}_{\n-1}) \right) - \tau_{\eps}
	\int_{t_{\n-1}^{\eps}}^{t_{\n}^{\eps}}\MetricSlopeSquare{\phi^\infty}{v_r}\,\d r . 
	\end{equation}
Upon rearranging terms in \eqref{eq:cap2:22-limit} and \eqref{eq:cap2:23}, we end up with 
\begin{equation*}	\label{eq:cap2:25}
	\begin{gathered}
	{\rme^{2\lambda \tau_{\eps}}} \DistSquare{w^{h}_{\n}}{[v^{\eps}_{\n}]^h}
	\le \tau_{\eps} \left( I_\n^\eps  +c_{\n}^{\eps}+ C_T \, \tau_\eps^2 \right) ,
	\quad c_{\n}^{\eps}:=
	\tau_{\eps} \MetricSlopeSquare{\phi^\infty}{v_{\n-1}^{\eps}} -
	\int_{t_{\n-1}^{\eps}}^{t_{\n}^{\eps}} \MetricSlopeSquare{\phi^\infty}{v_r} \,\d r \\
		\forevery n \in \N : \, 1 \le n \le N_\eps , \quad \forevery h \in \N : \,  h \ge h_\eps .
	\end{gathered}
	\end{equation*} 
	Going back to \eqref{eq:cap2:26} and using a discrete H\"older's inequality, it follows that
	\begin{equation}
	\label{eq:cap2:27}
	\max_{n \in \N: \, 1\le \n\le N_{\eps}} \rme^{\lambda t^{\eps}_{\n}} \Dist{[v^{\eps}_{\n}]^h}{u^{h}_{\n}} 
	\le \sqrt T \, \sqrt{ C_T  T \eps  + \sum_{\n=1}^{N_{\eps}} I_\n^\eps  + c_{\n}^{\eps}  } \quad \forevery h \in \N : \,  h \ge h_\eps .
	\end{equation} 
	Letting $ T_\eps := t^\eps_{N_\eps} $ and $ s_\eps := t_{0}^{\eps} $, another telescoping sum plus \eqref{eq:cap2:21} yield 
	\begin{equation*}\label{telescopic-y}
  \sum_{\n=1}^{N_{\eps}} I_\n^\eps + c_{\n}^{\eps} \le \frac{2\sfE{2\lambda}{\tau_{\eps}}}{\tau_\eps} \left( \phi^\infty(v_{T_\eps})-\phi^\infty(v_{s_\eps}) \right)   +  \int_{s_\eps}^{T_\eps} \left(\MDS vr+\MetricSlopeSquare{\phi^\infty}{v_r}\right) \d r + \eps .
	\end{equation*}
   Since $ v_t \in \DomainSlope{\phi^\infty} $ for $\Leb 1$-a.e.~$ t>0 $, we can assume with no loss of generality that $ v_T \in \DomainSlope{\phi^\infty} $, while $ v_{T_\eps} \in \DomainSlope{\phi^\infty} $ by virtue of \eqref{eq:cap2:21}. Reasoning as above, we can therefore pick two recovery sequences $ v_T^h \in  \Dom{\phi^h} $ and $ v_{T_\eps} ^h \in  \DomainSlope{\phi^h} $ for $ \phi^h $ w.r.t.~$ \phi^\infty(v_T)$ and $ \phi^\infty(v_{T_\eps}) $, respectively, such that $ \limsup_{h \to \infty} \MetricSlope{\phi^h}{v_{T_\eps}^h} \le \MetricSlope{\phi^\infty}{v_{T_\eps}}  $. In particular, passing to the limit as $ h \to \infty $ in the global $ \lambda $-slope inequality \eqref{eq:cap1:89} with $ \phi \equiv \phi^h $, $ x \equiv v_{T_\eps}^h $ and $ y \equiv v_T^h $, we obtain 
	\begin{equation*}\label{global-slope-trajectory}
	\phi^\infty(v_T) \ge \phi^\infty(v_{T_\eps}) -  \MetricSlope{\phi^\infty}{v_{T_\eps}}  \, \Dist{v_T}{v_{T_\eps}} + \frac{\lambda}{2} \DistSquare{v_T}{v_{T_\eps}}  ,
	\end{equation*} 
	which implies 
		\begin{equation}\label{global-slope-trajectory-bis}
	\phi^\infty(v_T) \ge \phi^\infty(v_{T_\eps}) - \sqrt{\tau_\eps} \MetricSlope{\phi^\infty}{v_{T_\eps}}  \, \sqrt{ \int_{T_\eps}^T \MDS vr \, \d r} + \frac{\lambda}{2} \DistSquare{v_T}{v_{T_\eps}}  .  
	\end{equation} 
	Clearly $ T_\eps \to T $ and $ s_\eps \to s $ as $ \eps \downarrow 0 $, thus $ \Dist{v_T}{v_{T_\eps}} \to 0 $ and $ \Dist{v_s}{v_{s_\eps}} \to 0 $ by the continuity of the curve $ t \mapsto v_t $. On the other hand, still \eqref{eq:cap2:21} implies that $ \sqrt{\tau_\eps} \MetricSlope{\phi^\infty}{v_{T_\eps}}  $ stays bounded (actually vanishes), hence the property $ v \in \AC^2_{\rm loc}((0,+\infty);\AmbientSpace) $ guarantees that also the central term in the r.h.s.~of \eqref{global-slope-trajectory-bis} goes to zero. As a consequence, due to the lower semicontinuity of $ \phi^\infty $, we deduce that 
	\begin{equation}\label{T-s-convergence}
	\lim_{\eps \downarrow 0}  \phi^\infty(v_{T_\eps}) = \phi^\infty(v_{T}) , \quad  \liminf_{\eps \downarrow 0} \phi^\infty(v_{s_\eps}) \ge \phi^\infty(v_{s}) .
	\end{equation}
	We are finally in a position to prove \eqref{identity-edi-s}. Because $ t \mapsto v_t $ is continuous down to $ t=0 $ and, as observed above, $ v_t \in \DomainSlope{\phi^\infty} $ for $\Leb 1$-a.e.~$ t>0 $, there exists $ t_k \downarrow 0 $ such that $ v_{t_k} \in \DomainSlope{\phi^\infty} $ and $ \lim_{k \to \infty} \Dist{v_{t_k}}{v_0} =0 $, so that the $ \Gamma(\AmbientSpace,\DistName) $-convergence of $ \phi^h_{} $ to $ \phi^\infty $ in $ \DomainSlope{\phi^\infty} $ plus a diagonal argument easily yield the existence of a sequence $ u_0^h \in \overline{\Dom{\phi^h}} $ as in \eqref{identity-edi-s}. Given any such sequence and an arbitrary (but fixed) $ \rho>0 $, in the spirit of Lemma \ref{lem:uniform-time} we claim that it is possible to select some finite $ \underline{\mathsf t}_\rho>0 $ in such a way that 
	    \begin{equation}\label{cruciale-unif-zero}
	\Dist{\FlowName_t^h(u_0^h)}{u_0^h} \le \rho \quad \forevery t \in [0,\underline{\mathsf t}_\rho ) , \ \forevery h \in \N .
	\end{equation}
Note that it suffices to establish \eqref{cruciale-unif-zero} for all $ h $ large enough, as for a finite number of $ h $'s it simply follows by the continuity of each $ t \mapsto \FlowName_t^h(u_0^h) $ down to $ t=0 $. Let us pick $ k \in \N  $ as above so large that $ \Dist{v_{t_k}}{v_0} < \rho/3 $, along with a recovery sequence $ v^h_{t_k} \in  \Dom{\phi^h} $ for $ \phi^h $ w.r.t.~$ \phi^\infty(v_{t_k}) $.  Thanks to Lemma \ref{lem:quad-bd-unif}, we know that $ \{ \phi^h \}_{h \in \N} $ is uniformly quadratically bounded from below, which in particular entails the existence of some constants $ \alpha_k,\beta_k >0 $ such that
	    \begin{equation}\label{cruciale-unif-zero-quad}
 \phi^h(x)  \ge -\alpha_k -  \beta_k \, \DistSquare{x}{v^h_{t_k}}  \quad \forevery x \in \AmbientSpace , \ \forevery h \in \N .
	\end{equation}
By plugging $ v \equiv v^h_{t_k} $ in \eqref{eq:cap1:78bis} with $s  = 0$, $ \phi\equiv\phi^h $ and $ u_t\equiv \FlowName_t^h(u_0^h) $ and exploiting \eqref{cruciale-unif-zero-quad} with $ x \equiv\FlowName_t^h(u_0^h) $, we obtain the inequality
	    \begin{equation}\label{r-t}
	    \begin{aligned}
	\frac {\rme^{\lambda t}}2\DistSquare{\FlowName_t^h(u_0^h)}{v^h_{t_k}} \le & \, \sfE\lambda t\left(\phi^h(v^h_{t_k}) - \phi^h(\FlowName_t^h(u_0^h)) \right) + 
	\frac 12\DistSquare{u_0^h}{v^h_{t_k}} \\
	 \le & \, \sfE\lambda t\left( \alpha_k + \beta_k \, \DistSquare{\FlowName_t^h(u_0^h)}{v^h_{t_k}}  + \phi^h(v^h_{t_k}) \right) + 
	 \frac 12\DistSquare{u_0^h}{v^h_{t_k}}  ,
    \end{aligned}
	\end{equation}
 valid	for all $ t \ge 0 $ and $ h \in \N $. Assuming $ h $ to be so large that $ \phi^h(v^h_{t_k}) \le \phi^\infty(v_{t_k}) + 1  $ and $ \Dist{u_0^h}{v_{t_k}^h} \le \rho/3 $, upon rearranging terms in \eqref{r-t} and using the triangle inequality we end up with
	$$
 \Dist{\FlowName_t^h(u_0^h)}{u_0^h}  \le \sqrt{ \frac{ 2 \sfE\lambda t  \left( \alpha_k + \phi^\infty(v_{t_k}) + 1 \right) + \frac{\rho^2}{9} }{\rme^{\lambda t} - 2\beta_k \sfE\lambda t  } } + \frac{\rho}{3} ,
	$$  
	provided $ \rme^{\lambda t} - 2\beta_k \sfE\lambda t >0 $, whence \eqref{cruciale-unif-zero} by choosing $ \underline{\mathsf t}_\rho $ small enough. In the sequel we will extensively employ, without further mention, the semigroup property \eqref{eq:18}, the $\lambda $-contraction property \eqref{eq:cap1:81}, the energy identities \eqref{eq:cap2:3} and \eqref{eq:Cap12:24} all applied to $ \FlowName \equiv \FlowName^h $, along with \eqref{cruciale-unif-zero} and the triangle inequality. In order to estimate the distance between $ \FlowName_t^h(u_0^h) $ and $ v_t $, it is not restrictive to require that $ s + \eps \in (0,\underline{\mathsf t}_\rho) $. We can thus proceed as follows: 
	\begin{equation}\label{final-sup-est-1}
	\begin{aligned}
    & \max_{t \in [0,T/2]} \rme^{\lambda T} \Dist{\FlowName_t^h(u_0^h)}{v_t} \\
    \le & \max_{t \in [s+\eps,T-\eps]}  \rme^{\lambda T} \Dist{\FlowName_t^h(u_0^h)}{v_t}  + \max_{t \in [0,s+\eps]} \rme^{\lambda T} \Dist{\FlowName_t^h(u_0^h)}{v_t}  \\ 
    \le &  \max_{t \in [s+\eps,T-\eps]}  \rme^{\lambda T} \Dist{\FlowName_{t-s}^h([v^{\eps}_0]^h)}{v_t}  + \Dist{\FlowName_s^h(u_0^h)}{[v^{\eps}_0]^h}   +  \max_{t \in [0,s+\eps]} \Dist{v_t}{v_0} + \Dist{u_0^h}{v_0} + \rho \\
    \le &  \max_{t \in [s+\eps,T-\eps]}  \rme^{\lambda T} \Dist{\FlowName_{t-s}^h([v^{\eps}_0]^h)}{v_t}  + \Dist{u_0^h}{[v^{\eps}_0]^h}   +  \max_{t \in [0,s+\eps]} \Dist{v_t}{v_0} + \Dist{u_0^h}{v_0} +2 \rho .
   \end{aligned} 
	\end{equation}
	Let us focus on the leftmost term in the last line of \eqref{final-sup-est-1}. Recalling the definition of $ u^{h}_{\n} $, we have: 
		\begin{equation}\label{final-sup-est-2}
	\begin{aligned}
	&\max_{t \in [s+\eps,T-\eps]}  \rme^{\lambda T} \Dist{\FlowName_{t-s}^h([v^{\eps}_0]^h)}{v_t} \\ 
    \le &  \max_{n \in \N: \, 1\le \n\le N_{\eps}} \max_{t_{n-1}^\eps \le t \le t_{n}^\eps}  \rme^{\lambda T} \Dist{\FlowName_{t-s}^h([v^{\eps}_0]^h)}{v_t} \\ 
	 \le & \max_{n \in \N: \, 1\le \n\le N_{\eps}} \max_{t_{n-1}^\eps \le t \le t_{n}^\eps} \rme^{\lambda T} \Dist{\FlowName_{t-s}^h([v^{\eps}_0]^h)}{\FlowName_{n \tau_\eps}^h([v^{\eps}_0]^h)} \\
	  & + \max_{t_1,t_2 \in [0,T]: \, |t_1-t_2| < \eps  } \Dist{v_{t_1}}{v_{t_2}}  + \max_{n \in \N: \, 1\le \n\le N_{\eps}} \rme^{\lambda t^{\eps}_{\n}} \Dist{[v^{\eps}_{\n}]^h}{u^{h}_{\n}}  +  \max_{n \in \N: \, 1\le \n\le N_{\eps}}  \Dist{[v_n^\eps]^h}{v_n^\eps} . 
	   \end{aligned} 
	\end{equation}
	As for the first term in the r.h.s.~of the last inequality of \eqref{final-sup-est-2}, we put $ \tau_n(t) := |t-n\tau_\eps-s|  $ to deduce the following estimate: 
			\begin{equation}\label{final-sup-est-3}
	\begin{aligned}
  \max_{n \in \N: \, 1\le \n\le N_{\eps}} \max_{t_{n-1}^\eps \le t \le t_{n}^\eps} \rme^{\lambda T} \Dist{\FlowName_{t-s}^h([v^{\eps}_0]^h)}{\FlowName_{n \tau_\eps}^h([v^{\eps}_0]^h)}
  \le & \max_{n \in \N: \, 1\le \n\le N_{\eps}} \max_{t_{n-1}^\eps \le t \le t_{n}^\eps} \rme^{\lambda \tau_\eps} \Dist{\FlowName_{\tau_n(t)}^h([v^{\eps}_0]^h)}{[v^{\eps}_0]^h}  \\
  \le & \, \tau_\eps \MetricSlope{\phi^h}{[v^{\eps}_0]^h} ,
		   \end{aligned} 
	\end{equation}
	upon observing that $ t_{n-1}^\eps \le t \le t_{n}^\eps $ entails $  \tau_n(t)  \le  \tau_\eps $. By letting $ h \to \infty $ in \eqref{final-sup-est-1}, using \eqref{eq:cap2:27}, \eqref{final-sup-est-2} and \eqref{final-sup-est-3}, we obtain: 
		\begin{equation*}\label{final-sup-est-4}
	\begin{aligned}
	& \, \limsup_{h\to\infty} \max_{t \in [0,T/2]} \rme^{\lambda T} \Dist{\FlowName_t^h(u_0^h)}{v_t} \\
	\le &  \,  \tau_\eps \MetricSlope{\phi^\infty}{v_{s_\eps}} +  \max_{t_1,t_2 \in [0,T]: \, |t_1-t_2| < \eps  } \Dist{v_{t_1}}{v_{t_2}}   + \Dist{v_0}{v_{s_\eps}}   +  \max_{t \in [0,s+\eps]} \Dist{v_t}{v_0} + 2 \rho \\
	    & +  \sqrt T \, \sqrt{\left(   C_T  T \eps  + \frac{2\sfE{2\lambda}{\tau_{\eps}}}{\tau_\eps} \left( \phi^\infty(v_{T_\eps})-\phi^\infty(v_{s_\eps}) \right)   +  \int_{s_\eps}^{T_\eps} \left(\MDS vr+\MetricSlopeSquare{\phi^\infty}{v_r} \right) \d r + \eps \right)^+} .
	\end{aligned} 
	\end{equation*}
	We then let $ \eps \downarrow 0 $ taking advantage of \eqref{T-s-convergence} and the fact that, still by virtue of \eqref{eq:cap2:21}, the quantity $ \sqrt{\tau_\eps} \MetricSlope{\phi^\infty}{v_{s_\eps}}  $ stays bounded. As a result, in view of the uniform continuity of $ [0,T] \ni t \mapsto v_t $, we have
			\begin{equation}\label{final-sup-est-5}
	\begin{aligned}
	& \, \limsup_{h\to\infty} \max_{t \in [0,T/2]} \rme^{\lambda T} \Dist{\FlowName_t^h(u_0^h)}{v_t} \\
	\le & \, \Dist{v_0}{v_{s}}   +  \max_{t \in [0,s]} \Dist{v_t}{v_0} + 2 \rho +  \sqrt T \, \sqrt{ \left( 2 \left( \phi^\infty(v_{T})-\phi^\infty(v_{s}) \right)   +  \int_{s}^{T} \left(\MDS vr+\MetricSlopeSquare{\phi^\infty}{v_r}\right) \d r \right)^+}.
	\end{aligned} 
	\end{equation}
	By eventually passing to the limit in \eqref{final-sup-est-5} as $ s \downarrow 0 $, using {\eqref{eq:17}} with $ t \equiv T $ and $ \phi \equiv \phi^\infty $, we end up with
				\begin{equation*}\label{final-sup-est-6}
				\limsup_{h\to\infty} \max_{t \in [0,T/2]} \rme^{\lambda T} \Dist{\FlowName_t^h(u_0^h)}{v_t}  \le 2\rho ,
				\end{equation*}
				so that \eqref{identity-edi-s} is established in view of the arbitrariness of both $ \rho $ and $ T $. 

\medskip\noindent\textit{Step 2: The limit curve solves the $ \EVIshort\lambda $-inequality.}\\[2pt]
Thanks to the just proved convergence \eqref{identity-edi-s}, we now show that $ \{ v_t \}_{t \ge 0} $ is actually a solution of $\EVI \AmbientSpace\DistName{\phi^\infty}\lambda$ (at this stage we can drop the assumption $ \lambda \le 0 $). Indeed, by the $ \Gamma(\AmbientSpace,\DistName) $-$ \liminf $ assumption in \eqref{eq:Gamma-flow} we have
\begin{equation}\label{phi-h-below}
\liminf_{h \to \infty}  \phi^h(\FlowName_t^h(u_0^h)) \ge \phi^\infty(v_t) \quad \forevery t>0 : \, v_t \in \DomainSlope{\phi^\infty},
\end{equation}
namely for $\Leb 1$-a.e.~$ t>0 $. Given any $ v^\infty \in \DomainSlope{\phi^\infty} $, thanks to \eqref{eq:Gamma-flow} we can pick a recovery sequence $ v^h \in \Dom{\phi^h} $ for $ \phi^h $ w.r.t.~$ \phi^\infty(v^\infty) $ and plug $ v \equiv v^h $ in \eqref{eq:cap1:78bis} with $ \phi \equiv\phi^h $ and $ u_t \equiv \FlowName^h_t(u_0^h)  $. This yields
$$
\begin{gathered}
    \frac {\rme^{\lambda(t-s)}}2\DistSquare{\FlowName^h_t(u_0^h) }{v^h}-
\frac 12\DistSquare{\FlowName^h_s(u_0^h) }{v^h} \le
\sfE\lambda{t-s}\left(\phi^h(v^h)-\phi^h(\FlowName^h_t(u_0^h))\right)  \\
 \forevery t,s \ge 0: \, t>s ,
\end{gathered}
$$
whence
\begin{equation}\label{evi-limit}
	\begin{gathered}
    \frac {\rme^{\lambda(t-s)}}2\DistSquare{ v_t }{v^\infty}-
\frac 12\DistSquare{v_s }{v^\infty}\le
\sfE\lambda{t-s}\left(\phi^\infty(v^\infty)-\phi^\infty(v_t)\right) \\
 \forevery s \ge 0, \ \text{for $\Leb 1$-a.e.~} t>s ,
\end{gathered}
\end{equation}
 upon letting $ h \to \infty $ and using \eqref{phi-h-below}. Nevertheless, the map $ t \mapsto \phi^\infty(v_t) $ being lower semicontinuous, it is apparent that \eqref{evi-limit} can be extended to every $ t>s $, i.e.~$ \{ v_t \}_{t \ge 0} $ satisfies \eqref{eq:cap1:78bis} with $ \phi \equiv \phi^\infty $ for all $ v^\infty \in \DomainSlope{\phi^\infty} $. In order to extend the $ \EVIshort \lambda $-inequality to all $ v^\infty \in \Dom{\phi^\infty} $, it suffices to invoke the density of $ \DomainSlope{\phi^\infty} $ in $ \Dom{\phi^\infty} $ w.r.t.~$ \DistName_{\phi^\infty} $ (Theorem \ref{le:slope_by_Ekeland}). As $ v_0 \in \DomainSlope{\phi^\infty} $ is arbitrary, we have thus proved the existence of the $ \EVIshort \lambda $-gradient flow $ \FlowName^\infty $ of $ \phi^\infty $ in $ \DomainSlope{\phi^\infty} $; thanks to Proposition \ref{cor:gf} and Theorem \ref{le:slope_by_Ekeland}, we can finally assert that $ \FlowName^\infty $ exists in the whole $ \overline{\Dom{\phi^\infty}} $. 
\end{proof}

\begin{remark}
	If $ \{  v_t \}_{t\ge s} $ is in addition a \emph{curve of maximal slope} for all $s>0$, then $ \phi^h(\FlowName_t^h(u_0^h)) $ converges locally uniformly to $ \phi^\infty(v_t) $ for $ t \in (0,+\infty) $, whereas $ \MetricSlope{\phi^h}{\FlowName_t^h(u_0^h)} $ converges to $ \MetricSlope{\phi^\infty}{v_t} $ for every $ t > 0 $ which is a Lebesgue point of the map $  t \mapsto \MetricSlopeSquare{\phi^\infty}{v_t} $. Indeed, by reasoning exactly as in the proof of Corollary \ref{coro-flow} (we refer to \eqref{eq:dh-dinf-4} and \eqref{eq:dh-dinf-3}) and using \eqref{eq:cap2:3}, it can readily be shown that the maps $ t \mapsto \phi^h(\FlowName_t^h(u_0^h))  $ are locally uniformly Lipschitz and converge to $ \phi^\infty(v_t) $ for every $ t>0 $ such that $ v_t \in \DomainSlope{\phi^\infty} $. Since $ t \mapsto \phi^\infty(v_t) $ is (locally absolutely) continuous, in fact such convergence occurs locally uniformly for $ t \in (0,+\infty) $. As for the slopes, it is enough to exploit \eqref{ineq:slope-1} once the convergence of $ t \mapsto \phi^h(\FlowName_t^h(u_0^h)) $ is proved. Finally, let us observe that $ \{  v_t \}_{t\ge s} $ is actually a curve of maximal slope for all $s>0$ provided the $ \Gamma(\AmbientSpace,\DistName) $-convergence of $ \phi^h_{} $ to $ \phi^\infty $ holds at least for every $ x \in \Dom{\phi^\infty} $, because in that case one can proceed again similarly to the proof of Corollary \ref{coro-flow} (we omit details) to infer that $ t \mapsto \phi^h(\FlowName_t^h(u_0^h)) $ converges everywhere to a locally Lipschitz function $ t \mapsto f_t $ such that~$ f_t = \phi^\infty(v_t) $ for $\Leb 1$-a.e.~$ t>0 $ and $ f_t \le \phi^\infty(v_t)  $  for every $ t>0 $. However, $ t \mapsto \phi^\infty(v_t) $ being l.s.c., it must equal $ t \mapsto f_t $ everywhere and thus is locally Lipschitz (recall the discussion at the end of Subsection \ref{sec:evigf}).  
	\end{remark}

\subsection{Sharpness of the slope condition}\label{simple-ex}

The following example shows that the
$ \Gamma(\AmbientSpace,\DistName) $-$ \limsup $ condition
\eqref{id-gammalimsup-slope}
on the slopes cannot be removed from the hypotheses
of Theorem~\ref{lem:conv-flow},
even if all the functionals are convex
and the $ \Gamma(\AmbientSpace,\DistName) $-convergence of $ \phi^h $ to $ \phi^\infty $
holds everywhere.

Take a separable Hilbert space $ \mathbb{H}  $ with its orthonormal basis $ \{ e_k \}_{k \ge 1} $, let $ x_0 = 0 $, and define the metric space $ \AmbientSpace := \bigcup_{k=1}^\infty \{ \alpha e_k , \, \alpha \in \R \} $, endowed with the length distance $ \DistName $ induced by the Hilbertian distance on $ \mathbb{H} $. It is easy to check that $ (\AmbientSpace,\DistName) $ is complete and geodesic. For each $ h \ge 1 $, consider the following functional:
 $$
 \phi^h(x) :=
 \begin{cases}
 \alpha & \text{if } x= \alpha e_h , \\
 |\alpha| & \text{if } x= \alpha e_k \ (k \neq h) .
 \end{cases}
 $$
 Note that $ \MetricSlope{\phi^h}{x} = 1 $ for every $ x \in \AmbientSpace $ and $ \phi^h  $ is (strongly) convex. The $ \EVIshort 0 $-gradient flow $ \FlowName^h $ of $ \phi^h $ exists in the whole $ \AmbientSpace $ and it simply consists of moving towards $ x_0 $ and then turning to the direction identified by $ e_h  $, with constant speed. More precisely, for every $ t \ge 0 $ we have:
 $$
 \FlowName^h_t(x) =
 \begin{cases}
 (\alpha-t) \, e_h & \text{if } x= \alpha e_h , \\
 [\alpha-(\operatorname{sign}\alpha)t]\mathbbm{1}_{(-\infty,|\alpha|)}(t) \, e_k + (|\alpha|-t)  \mathbbm{1}_{ [|\alpha|,+\infty)}(t) \, e_h & \text{if } x= \alpha e_k \ (k \neq h) .
 \end{cases}
 $$
 As $ h \to \infty $, the sequence $ \phi^h $ converges pointwise and $ \Gamma(\AmbientSpace,\DistName) $-converges to the functional $ \phi^\infty(x) = \Dist{x}{x_0} $, everywhere in $ \AmbientSpace $. Also $ \phi^\infty $ is strongly convex and gives rise in $ \AmbientSpace $ to the $ \EVIshort 0 $-gradient flow
 $$
 \FlowName^\infty_t(x) =
 \begin{cases}
 x_0 & \text{if } x=x_0 ,  \\
 \left(1-\frac{t}{\Dist{x}{x_0}}  \right)^+x  & \text{elsewhere}
 \end{cases}
 \quad \forevery t \ge 0 .
 $$
 However, $ \FlowName^h $ \emph{does not converge} to $ \FlowName^\infty $. Indeed, for all $ x \in \AmbientSpace $ and any sequence $ x^h \in \AmbientSpace $ converging to $ x $, it is readily seen that
 $$
 \Dist{\FlowName^h_t(x^h)}{\FlowName^\infty_t(x)} \ge \left(  t-\Dist{x}{x_0}  \right)^+ - \Dist{x^h}{x}  \quad \forevery t \ge 0 , \ \forevery h \in \N .
 $$
Since $ \MetricSlope{\phi^\infty}{x} = \mathbbm{1}_{\AmbientSpace \setminus \{ x_0 \} }(x) $ for every $ x \in \AmbientSpace $, we can observe that $ \PlainSlope{\phi^h} $ converges pointwise and $ \Gamma(\AmbientSpace,\DistName) $-converges to $ \PlainSlope{\phi^\infty}  $ everywhere \emph{except} at $ x=x_0 $, where the $ \Gamma(\AmbientSpace,\DistName) $-$ \limsup $ inequality fails. In agreement with Theorem~\ref{lem:conv-flow}, such a bad behavior of the slopes at this single point is the cause of the non-convergence of the gradient flows.

Note that $ \AmbientSpace $ is a $ \mathrm{CAT}(0) $ space
(being a metric tree embedded in $ \mathbb{H} $).
The $ \Gamma $-$ \liminf $ inequality
w.r.t.~the weak convergence also fails
at $ x = x_0 $:
the sequence $ x^h := -\eps \, e_h $
converges weakly to $ x_0 $
in $ \mathbb{H} $
(and, as is readily checked, it also Delta-converges to $ x_0 $)
for every $ \eps > 0 $,
but $ \phi^h(x^h) = -\eps < 0 = \phi^\infty(x_0) $.
In particular, $ \phi^h $ \emph{does not} Mosco-converge
to~$ \phi^\infty $.

\section{Examples and applications}\label{sign-app}

We provide here relevant classes of sequences of functionals for which, with little effort, one can guarantee that the hypotheses of Theorem \ref{lem:cauchy} are fulfilled. We will take for granted that each $ \phi^h : \AmbientSpace \rightarrow (-\infty,+\infty]  $ is proper, l.s.c.~and generates an $ \EVIshort \lambda$-gradient flow $ \FlowName^h $.

\subsection{Convergence via Moreau--Yosida regularizations}\label{MY-conv}

As a direct consequence of
Theorems~\ref{thm-equiv-yos-psi} and~\ref{lem:cauchy},
we obtain the following result,
which is the natural metric counterpart
of property~(\ref{Hc}) in Theorem~\ref{Hilbert}.

\begin{corollary}[The metric analogue of Attouch's equivalence]\label{cor:MY-conv}
  Let $ \phi^h : \AmbientSpace \to (-\infty,+\infty] $,
  $ h \in \overline{\N} $,
  be a family of proper functionals with complete sublevels
  such that $ \phi^h $ generates
  an $ \EVIshort\lambda $-gradient flow $ \FlowName^h $
  for every $ h \in \N $.
  Suppose that $ \phi^\infty $ is either approximately $ \lambda $-convex,
  or has a geodesic domain $ \Dom{\phi^\infty} $ and is quadratically bounded from below.
  If there exists a vanishing sequence
  $ \tau_n \downarrow 0 $ such that
  the quadratic Moreau--Yosida regularizations
  converge pointwise:
  \begin{equation}\label{eq:MY-conv-app}
    \lim_{h \to \infty} \phi^h_{\tau_n}(x)
    = \phi^\infty_{\tau_n}(x)
    \quad \forevery x \in \AmbientSpace ,
    \ \forevery n \in \N ,
  \end{equation}
  then the $ \EVIshort\lambda $-gradient flow
  $ \FlowName^\infty $ of $ \phi^\infty $ exists
  in $ \overline{\Dom{\phi^\infty}} $,
  and all the convergence properties stated in
  Corollary~\ref{coro-flow} hold.
\end{corollary}
\begin{proof}
First of all, we notice that \eqref{eq:MY-conv-app} entails the uniform quadratic bound from below
\begin{equation}\label{bbelow}
\phi^h(y) \ge  \phi^h_{\tau_n}(x) - \frac{\DistSquare{y}{x}}{2\tau_n} \ge  \phi^\infty(x) -1 - \frac{\DistSquare{y}{x}}{2\tau_n} \quad \forevery y \in \AmbientSpace ,
\end{equation}	
for any fixed $x \in \Dom{\phi^\infty} $, any fixed $ n \in \N $ (large enough) and all $h$ large enough (depending on $x$ and $n$ only). Recalling Theorem \ref{thm:main1} and the assumptions on $\phi^\infty$, we can then obtain a uniform quadratic bound from below that holds for all $ h \in \overline{\N} $. 
Now, it is plain that  \eqref{eq:MY-conv-app} implies \eqref{yos-psi-est}
  (with $ \psi(\xi) = \xi^2/2 $),
  so that Remark~\ref{rem:gammalimsup-gamma} is applicable and
  yields the $ \Gamma(\AmbientSpace,\DistName) $-$ \liminf $
  inequality at every $x \in \AmbientSpace$.
   On the other hand,
  \eqref{eq:MY-conv-app} and \eqref{bbelow}
  also imply the
  $ \Gamma(\AmbientSpace,\DistName) $-$ \limsup $
  inequality at every $ x \in \Dom{\phi^\infty} $. Indeed, let $x^h_n$ be approximate minimizers of $y\mapsto\phi^h(y)+\DistSquare{y}{x}/(2\tau_n)$, up to an error $\tau_n$. By \eqref{eq:MY-conv-app} and  \eqref{bbelow}, we have $\limsup_{h\to\infty}\phi^h(x^h_n)\le\phi^\infty(x)+\tau_n$ and $\limsup_{h\to\infty}\DistSquare{x^h_n}{x}\le C\tau_n$, for a constant $C$ independent of $n$; a diagonal argument then yields a recovery sequence for $\phi^h$ w.r.t.~$\phi^\infty(x)$. Hence, having established that $  \Gamma(\AmbientSpace,\DistName)  $-convergence holds on $\Dom{\phi^\infty}$, the conclusion follows from
  Theorem~\ref{lem:cauchy} and Corollary~\ref{coro-flow}.
\end{proof}

\begin{remark}
  In the framework of Mosco-convergent
  $ \Top $-coercive sequences
  (Proposition~\ref{prop:mosco}),
  the approximate $ \lambda $-convexity
  of $ \phi^\infty $ need not be assumed:
  it is \emph{deduced} from the
  Mosco-type hypotheses
  (see the proof of Proposition~\ref{prop:mosco}).
\end{remark}

\subsection{Nonincreasing sequences}\label{noninc-subsec}

 A natural source of examples arises when the approximating functionals satisfy {$ \phi^h \ge \phi^\infty $}. Recall that, for a pointwise nonincreasing sequence $ \phi^{h+1} \le \phi^h $, the pointwise limit $ \bar\phi := \lim_{h \to \infty} \phi^h $ always exists but need not be lower semicontinuous; the $ \Gamma(\AmbientSpace,\DistName) $-limit is then the l.s.c.~relaxation $ \mathrm{sc}^-(\bar\phi) $, i.e.~the greatest l.s.c.~functional below $\bar \phi $ (see \cite[Proposition~5.4]{DalMaso93}). Therefore, $ \Gamma(\AmbientSpace,\DistName) $-convergence to a prescribed limit $ \phi^\infty $ is equivalent to the requirement that the pointwise limit $ \bar\phi $ has $ \phi^\infty $ as its l.s.c.~relaxation.

In fact, the monotonicity of the sequence $ \phi^h $ plays no role in the results below: the key assumptions are the inequality {$ \phi^h \ge \phi^\infty $} and the $ \Gamma(\AmbientSpace,\DistName) $-convergence of $ \phi^h $ to $ \phi^\infty $.

\begin{proposition}[Lower bound and $\Gamma$-convergence]\label{prop-decreas-1}
Let $\phi^h : \AmbientSpace \rightarrow (-\infty,+\infty] $, $ h \in \overline{\N} $, be a family of proper functionals with complete sublevels generating $\EVIshort\lambda$-gradient flows $ \FlowName^h $ for all $ h \in \overline{\N} $. Assume moreover that
\begin{equation}\label{dec-1}
{\phi^{h}(x) \ge \phi^{\infty}(x)} \quad \forevery x \in \AmbientSpace  , \ \forevery h \in \N
\end{equation}
and
\begin{equation}\label{dec-2}
\underset{h\to\infty}{\Gamma(\AmbientSpace,\DistName)\text{-}\lim}\,\phi^h\,(x) = {\phi^\infty}(x) \quad \forevery x \in \AmbientSpace  .
\end{equation}
Then, for every $x \in \overline{\Dom{\phi^\infty}}$ and every sequence $ x^h \in \overline{\Dom{\phi^h}} $ such that $  \lim_{h \to \infty} \Dist{x^h}{x} = 0 $, we have
\begin{equation}\label{eq:conv-ptwse-decreasin}
\lim_{h \to \infty} \Dist{\FlowName_t^h(x^h)}{\FlowName_t^\infty(x)} = 0 \quad \forevery t > 0  .
\end{equation}
\end{proposition}
\begin{proof}
The family $ \{ \phi^h \}_{h \in \overline{\N}} $ is uniformly quadratically bounded from below (Lemma \ref{lem:quad-bd-unif}). Therefore, the corresponding quadratic Moreau--Yosida regularizations are well defined for all $ \tau \in (0,\tau_o ) $, for a suitable $\tau_o>0$ independent of $h$, and due to \eqref{dec-1} we have
$$
\phi^h_\tau(x) \ge  \phi^\infty_\tau(x) \quad \forevery x \in \AmbientSpace  , \ \forevery \tau \in (0,\tau_o) , \ \forevery h \in \N  ,
$$ 
which trivially implies, along with \eqref{dec-2}, that property \SY \ in Theorem \ref{lem:conv-flow} is fulfilled. Hence \eqref{eq:conv-ptwse-decreasin} is a consequence of the just mentioned theorem and Corollary \ref{coro-flow}.
\end{proof}

\begin{theorem}[Lower bound and $\Gamma$-convergence yield the limit flow]\label{prop-decreas}
 Let $\phi^h : \AmbientSpace \rightarrow (-\infty,+\infty] $, $ h \in \overline{\N} $, be a sequence of proper functionals with complete sublevels generating $\EVIshort\lambda$-gradient flows $ \FlowName^h $ for all $ h \in {\N} $. Assume moreover that \eqref{dec-1} and \eqref{dec-2} hold and that $ \overline{\Dom{\phi^\infty}} $ is an approximate length subset. Then the  $\EVIshort\lambda$-gradient flow of $\phi^\infty$ exists in $ \overline{\Dom{\phi^\infty}} $. 
\end{theorem}
\begin{proof}
We need to prove that $\phi^\infty$ is approximately $\lambda$-convex, so that we can appeal to Theorem \ref{lem:cauchy}. In order to do it, we proceed similarly to Subsection \ref{geodesic-case}. Given any two elements $ x_0,x_1 \in \Dom{\phi^\infty} $ ($ x_0 \neq x_1 $) and arbitrary $ \vartheta,\eps,\delta \in (0,1) $, let $ \Gdc_{\vartheta,\delta} \in \Dom{\phi^\infty} $ be a $ (\vartheta,\delta) $-intermediate point between $ x_0 $ and $ x_1 $, which exists because $ \Dom{\phi^\infty} $ is also an approximate length subset. We point out that $\vartheta$ and $\eps$ are fixed once and for all, whereas $\delta$ will be carefully chosen below. Let $ x_0^h , x_1^h , \Gdc_{\vartheta,\delta}^h \in \Dom{\phi^h} $ be three recovery sequences for $ x_0 $, $x_1$ and, respectively, $ \Gdc_{\vartheta,\delta} $. Clearly, there exists $ h_\delta \in \N $ so large that
\begin{equation}\label{mid-1}
\Dist{x_0^h}{x_0} + \sqrt{\left| \phi^h(x_0^h) - \phi^\infty(x_0) \right|} \le \frac{\eps^2 \vartheta^2(1-\vartheta)^2}{10}\Dist{x_0}{x_1} ,
\end{equation}
\begin{equation}\label{mid-2}
\Dist{x_1^h}{x_1} + \sqrt{\left| \phi^h(x_1^h) - \phi^\infty(x_1) \right|} \le \frac{\eps^2 \vartheta^2(1-\vartheta)^2}{10}\Dist{x_0}{x_1} ,
\end{equation}
\begin{equation}\label{mid-3}
    \frac{\DistSquare{x_0^h}{\Gdc_{\vartheta,\delta}^h}}\vartheta+
    \frac{\DistSquare{\Gdc_{\vartheta,\delta}^h}{x_1^h}}{1-\vartheta}\le \DistSquare{x_0^h}{x_1^h}(1+2\delta^2\vartheta(1-\vartheta)) 
    \end{equation}
and 
\begin{equation}\label{mid-3-bis}
 (1-\delta) \Dist{x_0}{x_1}  \le  \Dist{x_0^h}{x_1^h} \le \frac{1+2\delta}{1+\sqrt 2 \delta}  \Dist{x_0}{x_1} ,
\end{equation}
for all $h \ge h_\delta$. Let $ t_\eps>0 $ denote the minimum between the exit times of $\{  \FlowName_t^h(x_0^h) \}_{t \ge 0} $ and $ \{  \FlowName_t^h(x_1^h) \}_{t \ge 0} $ from the balls of radius $ \eps^2 \vartheta^2(1-\vartheta)^2\Dist{x_0}{x_1}/10 $ centered at $ x_0^h $ and, respectively, $x_1^h$; without loss of generality we can suppose it to be finite and independent of $ h  $, thanks to Lemma \ref{lem:uniform-time}. If $ \lambda<0 $ we further require that $ -\lambda t_\eps \le \log(1+\eps^2\vartheta(1-\vartheta)/10) $. As a result, taking advantage of the triangle inequality, \eqref{mid-1}, \eqref{mid-2}, \eqref{mid-3}, \eqref{mid-3-bis}, the $ \lambda $-contraction property for $ \FlowName^h $ and Remark \ref{alternative-midpoint}, we end up with the following estimates:  
\begin{equation}\label{mid-4}
\begin{aligned}
\Dist{\FlowName^h_{t_\eps}(\Gdc_{\vartheta,\delta}^h)}{x_0} \le & \, \rme^{-\lambda t_\eps} \Dist{  \Gdc_{\vartheta,\delta}^h }{x_0^h} + \Dist{\FlowName^h_{t_\eps}(x_0^h)}{x_0^h} + \Dist{x_0^h}{x_0} \\
\le & \left( 1+\frac{\eps^2\vartheta(1-\vartheta)}{10}  \right)  (1+2\delta)  \vartheta  \Dist{x_0}{x_1} + \frac{\eps^2  \vartheta^2(1-\vartheta)^2}{5}\Dist{x_0}{x_1} \\
\le &  \left[ 1 + \frac{3 \eps^2\vartheta(1-\vartheta)}{10} + 2 \delta \left( 1+\frac{\eps^2\vartheta(1-\vartheta)}{10}  \right) \right] \vartheta  \Dist{x_0}{x_1}
\end{aligned}
\end{equation}
and, with an analogous chain of inequalities, 
\begin{equation}\label{mid-5}
\Dist{\FlowName^h_{t_\eps}(\Gdc_{\vartheta,\delta}^h)}{x_1} \le \left[ 1 + \frac{3 \eps^2\vartheta(1-\vartheta)}{10} + 2 \delta \left( 1+\frac{\eps^2\vartheta(1-\vartheta)}{10}  \right) \right] (1-\vartheta) \Dist{x_0}{x_1} ,
\end{equation}
still for all $ h \ge h_\delta $. 
The same argument that led to \eqref{eq:conv-app-1}, plus the fact that {$ \phi^h \ge \phi^\infty $}, entails
$$
\begin{aligned}
& \phi^\infty(\FlowName_{t_\eps}^h(\Gdc_{\vartheta,\delta}^h)) \\
\le & (1-\vartheta)\phi^h(x_0^h) + \vartheta\phi^h(x_1^h) + \frac{(1-\vartheta)\DistSquare{\Gdc_{\vartheta,\delta}^h}{x_0^h} + \vartheta\DistSquare{\Gdc_{\vartheta,\delta}^h}{x_1^h} - \rme^{\lambda t_\eps}\vartheta(1-\vartheta) \DistSquare{x_0^h}{x_1^h} }{2 \sfE \lambda {t_\eps}} ,
\end{aligned}
$$
which, by virtue of \eqref{mid-3}, yields 
\begin{equation*}%
\phi^\infty(\FlowName_{t_\eps}^h(\Gdc_{\vartheta,\delta}^h)) \le  (1-\vartheta)\phi^h(x_0^h) + \vartheta\phi^h(x_1^h) - \left( \frac{\lambda}{2} - \frac{\delta^2 \vartheta(1-\vartheta)}{\sfE \lambda {t_\eps}}  \right) \! \vartheta(1-\vartheta)\,\DistSquare{x_0^h}{x_1^h} ;
\end{equation*}
upon applying \eqref{mid-1}, \eqref{mid-2} and  \eqref{mid-3-bis}, we finally obtain (for $\lambda \le 0$)
\begin{equation}\label{lambda-c-mid-2}
\phi^\infty(\FlowName_{t_\eps}^h(\Gdc_{\vartheta,\delta}^h)) \le  (1-\vartheta)\phi^\infty(x_0) + \vartheta\phi^\infty(x_1) - \left( \frac{\lambda}{2} - \frac{\delta^2}{\sfE \lambda {t_\eps}} - \frac{\eps^4}{100} \right) \left( 1+2\delta \right)^2 \vartheta(1-\vartheta)\,\DistSquare{x_0}{x_1} .
\end{equation}
If $ \lambda>0 $, using the lower estimate in \eqref{mid-3-bis}, we just replace the factor $ \lambda (1+2\delta)^2$ with $ \lambda(1-\delta)^2 $. To conclude, from \eqref{mid-4} and \eqref{mid-5} (along with Remark \ref{alternative-midpoint})  and \eqref{lambda-c-mid-2}, we infer that we can choose $ \delta $ (depending only on $ \vartheta,\eps,t_\eps,\lambda $) so small that $\FlowName^h_{t_\eps}(\Gdc_{\vartheta,\delta}^h) $, for any $h \ge h_\delta$, is a $ (\vartheta,\eps) $-intermediate point between $ x_0 $ and $ x_1 $ satisfying \eqref{eq:cap1:60-bis} with $ \phi = \phi^\infty $. This establishes the claimed approximate $ \lambda $-convexity of $ \phi^\infty $.
\end{proof}

 The next result provides a general setting that falls within the framework of the above results.

\begin{proposition}[Approximation by restrictions to nondecreasing closed subsets]\label{funzionali-W2}
 Suppose that $ (\AmbientSpace,\DistName) $ is a complete geodesic space. Let $ \phi: \AmbientSpace \to (-\infty,+\infty] $ be a proper l.s.c.~functional with $ \overline{\Dom{\phi}} = \AmbientSpace $, and let $ \{ D^h \}_{h \in \N} $ be a nondecreasing sequence of closed subsets of $ \AmbientSpace $, with $ D^\infty := \bigcup_h D^h $, such that
\begin{equation}\label{approx-compact}
\begin{gathered}
\text{for every $x \in \Dom{\phi}$ there exists $ \{ x^k \} \subset D^\infty $ such that} \\
\lim_{k\to\infty} \Dist{x^k}{x}=0 \quad \text{and} \quad \lim_{k\to\infty} \phi(x^k)=\phi(x)  .
\end{gathered}
\end{equation}
For each $ h \in \N $, let $\phi^h$ be the l.s.c.~functional
\begin{equation*}\label{funct-local}
\phi^h (x) :=
\begin{cases}
    \phi(x) & \text{if } x \in D^h  , \\
    +\infty  & \text{elsewhere} .
\end{cases}
\end{equation*}
Assume moreover that $\phi^h$ generates an $\EVIshort\lambda$-gradient flow $ \FlowName^h $ for each $h \in \N$. Then the $ \EVIshort\lambda $-gradient flow $ \FlowName^\infty $ of $ \phi $ exists in $ \AmbientSpace $, and for every $x \in \AmbientSpace $ and every sequence $x^h \in \overline{\Dom{\phi^h}} $ such that $ \lim_{h \to \infty} \Dist{x^h}{x} = 0$, we have
\begin{equation}\label{eq:conv-monotone}
\lim_{h \to \infty} \Dist{\FlowName_t^h(x^h)}{\FlowName_t^\infty(x)} = 0 \quad \forevery t > 0  .
\end{equation}
In particular, all the conclusions of Corollary \ref{coro-flow} follow. 
\end{proposition}
\begin{proof}
 Since $ D^h $ is closed and $ \phi $ is l.s.c., the functional $ \phi^h $ is l.s.c.\ and satisfies $ \phi \le \phi^h $. Moreover, $ \phi $ has complete sublevels, since its sublevels are closed subsets of the complete space $ \AmbientSpace $. As $ \overline{\Dom{\phi}} = \AmbientSpace $ is geodesic, Proposition \ref{prop:geodesic-convexity}\eqref{geod-a} ensures that $ \Dom{\phi} $ is geodesic and $ \phi $ is strongly $ \lambda $-convex; note that the $ \Gamma(\AmbientSpace,\DistName) $-$ \liminf $ inequality holds in the whole of $ \AmbientSpace $ as an immediate consequence of $ \phi \le \phi^h $ and the lower semicontinuity of $ \phi $.

It remains to check the $ \Gamma(\AmbientSpace,\DistName) $-convergence of $ \phi^h $ to $ \phi $, that is, the validity of the $ \Gamma(\AmbientSpace,\DistName)  $-$ \limsup $ inequality. Given $ x \in \Dom{\phi} $, let $ \{ x^k \} \subset D^\infty $ be an approximating sequence as in \eqref{approx-compact}. Since $ D^h $ is nondecreasing, each $ x^k $ belongs to $ D^h $ for all $ h $ sufficiently large; we can therefore find a strictly increasing sequence $ h_k \in \N $ such that $ x^k \in D^{h_k} $ for all $ k $. Setting
$$
y^h := x^k \quad \text{if } h_k \le h < h_{k+1} ,
$$
we obtain $ y^h \in D^h $ and $ \lim_{h \to \infty} \Dist{y^h}{x} = 0 $, $ \lim_{h \to \infty} \phi^h(y^h) = \phi(x) $, which gives the desired recovery sequence. The existence of $ \FlowName^\infty $ then follows from Theorem \ref{lem:cauchy}, and the convergence \eqref{eq:conv-monotone} from Proposition \ref{prop-decreas-1}.
\end{proof}

\begin{corollary}[Nonlinear diffusion equations on Riemannian manifolds]\label{funzionale-pme-o-agg}
   Let $M$ be a complete and noncompact $N$-dimensional Riemannian manifold ($N \ge 3$) with nonnegative Ricci curvature and volume measure $\mu$. Assume that $M$ is exhaustible by an increasing sequence of open and bounded sets $ \{ \Omega^h \}_{h \in \N} $ whose closures are convex, in the sense that every minimal geodesic of $M$ joining two points of $\overline{\Omega^h}$ is contained in $\overline{\Omega^h}$. Let $ F \in C^0([0,+\infty)) \cap C^1((0,+\infty)) $ satisfy the following assumptions:
   \begin{equation}\label{cond-F}
F(0)=0, \quad   \rho F'(\rho) - F(\rho) \ge 0 \quad \forevery \rho \in (0,+\infty)  , \quad \rho \mapsto \rho^N  F\!\left( \rho^{-N} \right) \text{ is convex on } (0,+\infty)  .
   \end{equation}
   Let $V: M \to \R $ be a $\lambda$-convex function, and let
   $$
\phi(\nu):=
\begin{cases}
\int_M F(\rho) \, \d\mu + \int_M V \, \d\nu & \text{if } \rho = \frac{\d \nu}{\d \mu} \in L^1(M)  , \\
+ \infty & \text{elsewhere} .
\end{cases}
   $$
   For every $h \in \N$ let
   $$
\phi^h(\nu):=
\begin{cases}
\int_M F(\rho) \, \d\mu + \int_M V\, \d\nu & \text{if } \rho = \frac{\d \nu}{\d \mu} \in L^1(M) \text{ and } \supp \nu \subset \overline{\Omega^h}  , \\
+ \infty & \text{elsewhere} .
\end{cases}
$$
Then each $\phi^h$ is (strongly) $\lambda$-convex in $ \AmbientSpace := (\ProbabilitiesTwo{M} , \WDistName )$ and gives rise to an $\EVIshort\lambda$-gradient flow $ \FlowName^h $ in $ D^h $, the latter being the subset of elements of $\ProbabilitiesTwo{M} $ whose support lies in $ \overline{\Omega^h} $. Moreover, $\hat \rho_t^h \mu = \FlowName^h_t(\hat \nu_0)  $, for every $ \hat{\nu}_0 \in D^h $, is the solution of the nonlinear-diffusion Cauchy--Neumann problem
   \begin{equation}\label{eq-cau-neu}
   \begin{cases}
       \partial_t \hat \rho^h  = \mathrm{div} \! \left[\hat \rho^h  \nabla \! \left( F'(\hat \rho^h)+ V \right) \right] & \text{in } \Omega^h \times \R^+ , \\
      \hat \rho^h \, \partial_n \!\left( F'(\hat \rho^h) + V \right) = 0  & \text{on } \partial \Omega^h \times \R^+, \\
     \hat \rho^h = \hat{\nu}_0 & \text{on } \overline{\Omega^h} \times \{ 0 \}   .
     \end{cases} 
   \end{equation}
The functional $ \phi $ is (strongly) $ \lambda $-convex in $ \AmbientSpace $ and gives rise to an $\EVIshort\lambda$-gradient flow $ \FlowName $ in $ \AmbientSpace $. Furthermore, $ \rho_t \mu = \FlowName_t(\nu_0) $, for every $ \nu_0 \in \ProbabilitiesTwo{M}  $, is the solution of the nonlinear-diffusion Cauchy problem
   \begin{equation}\label{eq-cau}
   \begin{cases}
       \partial_t \rho  = \mathrm{div} \! \left[ \rho  \nabla \! \left( F'(\rho)+ V \right) \right] & \text{in } M \times \R^+ , \\
     \rho \mu = \nu_0 & \text{on } M \times \{ 0 \}   .
     \end{cases}
   \end{equation}
Finally, for every $ \nu_0 \in \ProbabilitiesTwo{M} $ and every sequence $ \nu^h_0 \in D^h $ such that $ \lim_{h \to \infty} \WDistName(\nu^h_0,\nu_0 ) = 0$, we have 
\begin{equation}\label{eq:conv-monotone-ex}
\lim_{h \to \infty} \WDistName\!\left({\FlowName_t^h(\nu_0^h)},{\FlowName_t(\nu_0)}\right) = 0 \quad \forevery t > 0  ,
\end{equation}
and all the conclusions of Corollary \ref{coro-flow} follow, up to the obvious changes of notation. In particular, upon setting $\rho^h_t \mu = \FlowName^h_t( \nu_0^h)  $, we have 
\begin{equation}\label{conv-F}
 \lim_{h \to \infty} \int_{\Omega^h} F(\rho^h_t) \, \d\mu + \int_{\Omega^h} V\, \rho_t^h \, \d\mu =  \int_{M} F(\rho_t) \, \d\mu + \int_M V\, \rho_t \, \d\mu  \quad \forevery t>0
\end{equation}
and
\begin{equation}\label{conv-F-slope}
 \lim_{h \to \infty} \int_{\Omega^h} \left| \nabla \!\left(F'(\rho^h_t) + V \right) \right|^2 \rho^h_t \, \d\mu = \int_{M} \left| \nabla \! \left( F'(\rho_t) + V \right) \right|^2 \rho_t \, \d\mu  \quad \forevery t \in (0,+\infty) \setminus \mathcal{C}  ,
\end{equation}
where $\mathcal{C}$ is the jump set of the r.h.s.~of \eqref{conv-F-slope} as a function of $t$.
\end{corollary}
\begin{proof}
Under the running assumptions, $\phi$ is (strongly) $\lambda$-convex in $\AmbientSpace=(\ProbabilitiesTwo{M} ,\WDistName)$ by \cite[Theorem 1.3 and Remark 1.4]{Sturm05}: indeed, with the notations therein, $F(\rho)=\rho\,U(\log\rho)$ for a nondecreasing function $U$ such that $r\mapsto U(-N\log r)$ is convex (McCann's condition \cite{McCann97}), which corresponds precisely to \eqref{cond-F}, while, since $\mathrm{Ric}\ge0$ and $U'\ge0$, condition (1.10) in \cite{Sturm05} reduces to the $\lambda$-convexity of $V$ along every geodesic of $M$. As a consequence, each $\phi^h=\phi+\mathrm I_{D^h}$, with $D^h:=\{\nu\in \AmbientSpace:\ \supp\nu\subset\overline{\Omega^h}\}$, is (strongly) $\lambda$-convex as well. Indeed, it suffices to consider absolutely continuous $\nu_0,\nu_1\in D^h$; the unique geodesic connecting them is $\nu_s=(F_s)_\sharp\nu_0$, where $s\mapsto F_s(x)$ is a suitable minimal geodesic of $M$ joining $x\in\overline{\Omega^h}$ to $F_1(x)\in\overline{\Omega^h}$ for $\nu_0$-a.e.~$x$ \cite[Lemma 3.1]{Sturm05}, so that $\nu_s\in D^h$ by the convexity of $\overline{\Omega^h}$ along arbitrary minimal geodesics.

The $\lambda$-convexity of $ \phi^h $ then ensures the existence of the $\EVIshort\lambda$-gradient flow $ \FlowName^h $ in $D^h$: rigorously, this is a consequence of the results of our forthcoming work \cite{Muratori-SavareIII}, but it had already been observed in \cite[Theorem 7]{Savare07} that $\lambda$-convex functionals generate $\EVIshort\lambda$-gradient flows on $( \ProbabilitiesTwo{M} , \WDistName  ) $ if the Ricci curvature of $M$ is bounded below by a constant (see also \cite[Theorem 11.2.1]{AGS08}, where a slightly more restrictive convexity assumption is required). The fact that the corresponding solutions satisfy the local Neumann problems \eqref{eq-cau-neu} just follows from the standard identification of the ``minimal subgradient'' of integral functionals (see \cite[Theorems 10.4.13, 11.1.3 and Subsection 11.2.1]{AGS08}) and the obvious property $ \supp \rho^h_t \subset \overline{\Omega^h} $.

 Since $ M $ has nonnegative Ricci curvature, $ ( \ProbabilitiesTwo{M}  , \WDistName  ) $ is a complete geodesic space and $ \overline{\Dom{\phi}} = \AmbientSpace $. In order to apply Proposition \ref{funzionali-W2} with the above $D^h$, we are left with proving that $\phi$ enjoys the approximation property \eqref{approx-compact}. Given any $ \nu \in \ProbabilitiesTwo{M} $ such that (without loss of generality) $ \rho = \frac{\d\nu}{\d\mu} \in L^1(M)  $, let us define the following approximating sequence of localized probability measures:
 $$
 \nu^k := \mathbbm{1}_{\Omega^k} \nu + \tfrac{ 1-\nu(\Omega^k) }{\mu(A)} \mathbbm{1}_{A} \mu ,
 $$
 where  we recall that $ \mathbbm{1}_B $ denotes the characteristic function of a set $ B $ (see the list of main notations) and $ A $ is any fixed Borel set such that $ \rho \le 1 $ on $A$, $ \mu(A)>0 $ and $A \subset \Omega^k $ for all $k$ large enough; note that, correspondingly,
 $$
   \rho^k := \frac{\d\nu^k}{\d\mu}  = \mathbbm{1}_{\Omega^k} \rho + \tfrac{ 1-\nu(\Omega^k) }{\mu(A)} \mathbbm{1}_{A}  .
 $$
In view of the assumptions on $V$, along with the plain fact that $ \{ \nu^k \} $ weakly converges to $ \nu $, it is not difficult to deduce that
$$
\lim_{k \to \infty}  \WDistName(\nu^k,\nu ) = 0  \quad \text{and} \quad \lim_{k \to \infty} \int_M V \, \d\nu^k = \int_M V \, \d\nu  .
$$
Let us then focus on the energy functional $ \int_M F(\rho) \, \d\mu $; first of all, it is convenient to split the integral as follows:
$$
  \int_M F(\rho^k) \, \d\mu =    \int_{M \setminus A} F(\rho^k) \, \d\mu +   \int_A F(\rho^k) \, \d\mu .
$$
By monotone convergence, we have 
\begin{equation}\label{conv-F_+}
\lim_{k \to \infty}  \int_{M \setminus A} F^+(\rho^k) \, \d\mu  = \lim_{k \to \infty}  \int_{M \setminus A} F^+(\mathbbm{1}_{\Omega^k} \rho ) \, \d\mu  = \int_{M \setminus A} F^+(\rho) \, \d\mu  .
\end{equation}
On the other hand, from the properties of $ A $ it follows that $ \{ \rho^k  \} $ is uniformly bounded in $L^\infty(A)$ and converges pointwise to $\rho$, hence by dominated convergence (recall the continuity of $F$) we also have
$$
\lim_{k \to \infty}  \int_{A} F(\rho^k) \, \d\mu   = \int_{ A} F(\rho) \, \d\mu  .
$$
Finally, from the rightmost property in \eqref{cond-F} it is readily seen that there exist two numerical constants $c_1,c_2>0$ such that
\begin{equation*}
F(\rho) \ge -c_1 \rho -c_2 \rho^{\frac{N-1}{N}} \quad \forevery \rho \ge 0  .
\end{equation*}
Because $\mu$ has at most Euclidean growth (consequence of $\mathrm{Ric}_M \ge 0$) and $N \ge 3$, a routine application of H\"older's inequality yields (for another numerical constant $c_3>0$)
\begin{equation}\label{bdd-below-F}
\int_M F^-(\rho) \, \d\mu \le c_1 + c_3 \left(  \int_M \Dist{x}{o}^2 \, \rho(x) \, \d\mu\right)^{\frac{N-1}{N}}  < + \infty ,
\end{equation}
where $ \DistName$ is the geodesic distance on $M$ and $o \in M$ is a given reference point. From \eqref{bdd-below-F} and the inequality $ F^-(\rho^k) \le F^-(\rho) $ on $ M \setminus A  $, still by dominated convergence we infer that the counterpart of \eqref{conv-F_+} for $F^-$ is also true, whence we can indeed deduce that
$$
\lim_{k \to \infty} \phi(\nu^k) =  \phi(\nu) .
$$
 Proposition \ref{funzionali-W2} then yields the existence of the $ \EVIshort\lambda $-gradient flow $ \FlowName $ of $ \phi $ in $ \AmbientSpace $ and the convergence \eqref{eq:conv-monotone-ex}. 
 The identification of $ \FlowName_t(\nu_0) $ with the solution of \eqref{eq-cau} and the convergences \eqref{conv-F} and \eqref{conv-F-slope} follow from Corollary \ref{coro-flow} and the minimal subgradient identifications recalled above.
\end{proof}

The requirement that the manifold $M$ admit a convex exhaustion, in the sense of the statement, is necessary to guarantee that the localized Neumann problems \eqref{eq-cau-neu} also give rise to an $\EVIshort\lambda$-gradient flow. In general, the nonnegativity of the Ricci curvature is not enough to make sure that such an exhaustion exists, but sufficient conditions are available, for instance the nonnegativity of the \emph{sectional} curvatures \cite[Proposition 3]{GW}. On the contrary, if the sectional curvatures are nonpositive it is well known that geodesic balls are convex (see e.g.~\cite[Corollary 4.8.2]{Jost05}). However, it was recently proved in \cite{DMO} that, in general, for \emph{nonlinear diffusions} the $\lambda$-contraction property \eqref{eq:cap1:81} w.r.t.~$ \WDistName $ fails if the curvature is strictly negative, thus there is no hope to interpret \eqref{eq-cau} as an $\EVIshort\lambda$-gradient flow in this context unless the diffusion is linear (this is in fact also a consequence of \cite[Theorem 1.3]{Sturm05}).

\begin{remark}[Why the results can be useful even if $ \FlowName $ is already known]
The main purpose of Proposition \ref{funzionali-W2} and Corollary \ref{funzionale-pme-o-agg} is to provide a way to approximate an existing flow in $ \AmbientSpace $ with localized flows that might be easier to treat, especially when one aims to establish properties that entail integration by parts or more general global arguments that, a priori, are difficult to prove in the whole space $ \AmbientSpace $. As an example, we can quote \emph{smoothing effects} for nonlinear diffusions, which are usually easier to establish rigorously on precompact domains than in the whole space, see e.g.~\cite[Proposition 4.3]{DMO}.
\end{remark}

\subsection{Locally lower semi-uniformly convergent sequences}\label{semi-uniform}

 The pointwise inequality {$ \phi^h \ge \phi^\infty $} of the previous subsection
can be replaced by a weaker, local condition from below.

\begin{proposition}[Locally lower semi-uniform convergence]\label{prop:semi-uniform}
Let $ \phi^h : \AmbientSpace \rightarrow (-\infty,+\infty] $, $ h \in \overline{\N} $,
be a sequence of proper functionals with complete sublevels
generating $ \EVIshort\lambda $-gradient flows $ \FlowName^h $ for all $ h \in \N $.
Suppose that:
\begin{enumerate}[\upshape (a)]
\item\label{su-a}
  the $ \Gamma(\AmbientSpace,\DistName) $-$ \limsup $ inequality
  holds at every $ x \in \DomainSlope{\phi^\infty} $:
  \begin{equation}\label{gammalimsup-esempio-1}
    \underset{h\to\infty}{\Gamma(\AmbientSpace,\DistName)\text{-}\limsup}\,
    \phi^h\,(x) \le {\phi^\infty}(x) ;
  \end{equation}
\item\label{su-b}
  {(}locally lower semi-uniform convergence{)}
  for every $ x \in \DomainSlope{\phi^\infty} $ there exists
  $ r > 0 $ {(}possibly depending on $ x ${)} such that
  \begin{equation}\label{gammalimsup-esempio-2}
    \lim_{h \to \infty}
    \sup_{y \in \Dom{\phi^h} : \, \Dist{y}{x} < r}
    \left( \phi^h(y) - \phi^\infty(y) \right)^- = 0  ;
  \end{equation}
\item\label{su-c}
  $ \phi^\infty $ is approximately $ \lambda $-convex,
  or $ \Dom{\phi^\infty} $
  {(}or its closure
  $ \overline{\Dom{\phi^\infty}} ${)}
  is a geodesic subset of $ \AmbientSpace $.
\end{enumerate}
Then the $ \EVIshort\lambda $-gradient flow of $ \phi^\infty $
exists in $ \overline{\Dom{\phi^\infty}} $, and all the conclusions
of Corollary \ref{coro-flow} apply.
\end{proposition}

\begin{proof}
  Condition \eqref{gammalimsup-esempio-2} requires
  that the sequence $ \phi^h - \phi^\infty $
  satisfies the uniform condition only from below and
  only on small balls
  (hence the name ``locally lower semi-uniform'' convergence).
  It readily implies
  \begin{equation*}
    \liminf_{h \to \infty}
    \inf_{y \in \AmbientSpace : \, \Dist{y}{x} < \tau}
    \phi^h(y)
    \ge
    \inf_{y \in \AmbientSpace : \, \Dist{y}{x} < \tau}
    \phi^\infty(y)
    \quad \forevery \tau \in (0,r] ,
  \end{equation*}
  which means that condition \eqref{yos-psi-est} is satisfied
  at every $ x \in \DomainSlope{\phi^\infty} $ for the
  generalized Moreau--Yosida regularization associated with
  $ \psi \equiv \mathrm I_{[0,1)} $
  {(recall \eqref{eq:local-per-eccellenza})}.
  Combined with \eqref{gammalimsup-esempio-1},
  Theorem~\ref{thm-equiv-yos-psi}
  ensures that all the hypotheses of
  Theorem~\ref{lem:cauchy} are fulfilled.
\end{proof}

\begin{remark}\label{rem:semi-uniform}
  If \eqref{gammalimsup-esempio-2} holds \emph{for every} $ r > 0 $,
  by reasoning as in the proof of Theorem~\ref{prop-decreas}
  one can show that the approximate $ \lambda $-convexity
  of $ \phi^\infty $ is guaranteed whenever
  $ \Dom{\phi^\infty} $ is an approximate length subset.
  In particular, condition \eqref{su-c}
  in Proposition~\ref{prop:semi-uniform}
  can be dropped if
  $ \overline{\Dom{\phi^\infty}} $ is a length space.
\end{remark}

 A fundamental application arises from the approximation scheme
introduced by Sturm in \cite{Sturm18} to construct
gradient flows of semiconvex functionals on
locally compact $ \mathrm{RCD}(K,\infty) $ metric measure spaces.
Our convergence results make it possible to remove the local
compactness assumption.

\begin{theorem}[Application to $ \mathrm{RCD}(K,\infty) $ spaces without local compactness]\label{thm:Sturm-RCD}
  Let $ (\AmbientSpace,\DistName,\mm) $ be a complete separable
  geodesic metric measure space, where $ \mm $ is a locally finite
  Borel measure with full topological support, satisfying the
  $ \mathrm{RCD}(K,\infty) $-condition for some $ K \in \R $.
  Let $ V : \AmbientSpace \to (-\infty,+\infty] $ be a proper, continuous (w.r.t.~the natural topology of $ (-\infty,+\infty] $) and $ \lambda $-convex functional
  (Definition~\ref{def:lambda_convexity}). 
  Then the $ \EVIshort\lambda $-gradient flow of $ V $
  exists in $ \overline{\Dom{V}} $.
\end{theorem}
\begin{proof}[Proof {(}sketch{)}]
  We apply the abstract convergence theory
  to the complete metric space
  \begin{equation*}\label{eq:Sturm-WSpace}
    \cX := \big(\ProbabilitiesTwo{\overline{\Dom{V}}},\WDistName\big) ,
  \end{equation*}
  following the strategy of \cite{Sturm18}.
  For each $ h \in \N $, set
  $ \mm_h := \rme^{-hV}\mm|_{\overline{\Dom{V}}} $;
  because $ \mm $ has full support, it is plain that each
  $ \mm_h $ is a locally finite measure
  with full support in $ \overline{\Dom{V}} $.
  Now, define
  \begin{equation*}\label{eq:Sturm-Sh}
    \phi^h(\mu) := \frac{1}{h}\,\mathrm{Ent}(\mu|\mm)
    + \int_{\AmbientSpace} V \, \d\mu
    = \frac{1}{h}\,\mathrm{Ent}(\mu|\mm_h) ,
    \quad \mu \in \cX ,
  \end{equation*}
  where
  $ \mathrm{Ent}(\mu|\mm) := \int_\AmbientSpace \rho \log \rho \, \d\mm $
  if $ \mu = \rho\,\mm $ and $ +\infty $ otherwise.
  Hence the gradient flow of $ \phi^h $ on
  $ \cX $ is just a time rescaling of
  the gradient flow of the Boltzmann entropy
  $ \mathrm{Ent}(\cdot\,|\mm_h) $.
  
  Since the $ \lambda $-convexity of $ V $ implies that
  $ (\overline{\Dom{V}},\DistName,\mm_h) $ is an
  $ \mathrm{RCD}(K+h\lambda,\infty) $ space, the $ \EVIshort{K/h+\lambda} $-gradient flow of $ \phi^h $
  exists on $ \cX $. Specifically, we refer to \cite[Lemma~1, parts~(ii)--(v)]{Sturm18}, where local compactness is used only to prove the $ \lambda $-convexity of $ \mu \mapsto \int_{\AmbientSpace} V \, \d\mu $, which we obtain below by a measurable selection argument; see also
  \cite{Ambrosio-Gigli-Savare14b,Erbar-Kuwada-Sturm15,Ambrosio-Mondino-Savare15}
  for the general theory of $ \mathrm{RCD} $ perturbations under
  convex weights,
  which does not require local compactness.
  
  In particular, as $ \lambda_h := \lambda + K/h \ge \bar\lambda := \lambda + \min\{K,0\} $, all the functionals $ \phi^h $ generate $ \EVIshort{\bar\lambda} $-gradient flows, so that we can apply Proposition~\ref{prop:semi-uniform}, with $ \bar\lambda $ in place of $ \lambda $, to the limit functional $ \phi^\infty(\mu) := \int_{\AmbientSpace} V \, \d\mu $. Let us explain why the corresponding assumptions are met. 
  First of all, Proposition~\ref{le:bfb} applied to $ V $, which is $ \lambda $-convex and has complete sublevels in the complete metric space $ \overline{\Dom{V}} $, yields $ V(x) \ge -C \big(1 + \DistSquare{x}{o}\big) $ for some $ o \in \Dom{V} $ and $ C > 0 $; hence $ \phi^\infty $ is well defined, l.s.c.~and has complete sublevels in $ \cX $. Similarly, Proposition~\ref{le:bfb} applied to $ \mathrm{Ent}(\cdot\,|\mm) $, which is $ K $-convex and has complete sublevels by the $ \mathrm{RCD}(K,\infty) $ condition, yields (possibly with a larger $ C $)
  \begin{equation*}\label{eq:Sturm-semiunif}
  	\phi^h(\mu) - \phi^\infty(\mu)
  	= \frac{1}{h}\,\mathrm{Ent}(\mu|\mm)
  	\ge -\frac{C}{h}
  	\big(1 + \WDistSquare{\mu}{\delta_{o}}\big) \quad \forevery \mu \in \Dom{\phi^h}  ,
  \end{equation*}
  whence the locally lower semi-uniform convergence condition
  \eqref{gammalimsup-esempio-2} is satisfied for every~$ r>0 $.
  As for \eqref{gammalimsup-esempio-1}, we notice that every $ \mu \in \Dom{\phi^\infty} $ is the $ \WDistName $-limit of measures $ \mu_\eps $ with $ \mathrm{Ent}(\mu_\eps|\mm) < +\infty $ and $ \limsup_{\eps \downarrow 0} \int_\AmbientSpace V \, \d\mu_\eps \le \int_\AmbientSpace V \, \d\mu $: indeed, by tightness one can reduce to measures with compact support in the open set $ \Dom{V} $, and then use the heat flow combined with a truncation to a closed neighborhood of the support where $ V $ is bounded and renormalized, as in \cite[Lemma~2(iv)]{Sturm18} (local compactness plays no role in this step). A recovery sequence is then given by $ \mu_{\eps(h)} $, with $ \eps(h) \downarrow 0 $ chosen so that $ \mathrm{Ent}(\mu_{\eps(h)}|\mm)/h \to 0 $.
  We are left with checking the $ \lambda $-convexity of $\phi^\infty $ in $ \cX $. To this end, given $ \mu_0,\mu_1 \in \Dom{\phi^\infty} $ and an optimal plan $ \pi $ between them, a measurable selection argument provides (see e.g.~\cite[Theorem 2.10 and Lemma 2.11]{Ambrosio-Gigli13}), for $ \pi $-a.e.~$ (x_0,x_1) $, a geodesic $ \Gdc^{x_0,x_1} $ connecting $ x_0 $ to $ x_1 $ along which \eqref{eq:cap1:60} holds for $ V $; then $ \mu_\vartheta := (\mathrm e_\vartheta)_\sharp \Pi $, where $ \Pi $ is the push-forward of $ \pi $ through $ (x_0,x_1) \mapsto \Gdc^{x_0,x_1} $, is a geodesic in $ \cX $ along which $ \phi^\infty $ satisfies \eqref{eq:cap1:60}.
  
  Proposition~\ref{prop:semi-uniform} is thus applicable, providing both the convergence of the flows of $ \phi^h $ and the existence of the $ \EVIshort{\bar\lambda} $-gradient flow of $ \phi^\infty $ in $ \overline{\Dom{\phi^\infty}} $. Since $ \lambda_h \to \lambda $, passing to the limit in the integrated $ \EVIshort{\lambda_h} $-inequalities (as in Step~2 of the proof of Theorem~\ref{lem:cauchy}) shows that it is in fact an $ \EVIshort\lambda $-gradient flow.
  To conclude the proof, we observe that such a gradient flow 
  maps Dirac masses to Dirac masses:
  if $ \mu_0 = \delta_{\bar x} $,
  then $ \mu_t = \delta_{x_t} $ for a curve
  $ (x_t)_{t \ge 0} $ in~$ \overline{\Dom{V}} $ which is the unique
  $ \EVIshort\lambda $-gradient flow of~$ V $
  starting at~$ \bar x $.
 This follows from the variance decay
 $ \mathrm{Var}_2(\mu_t)
 \le \rme^{-2\lambda t}\,\mathrm{Var}_2(\mu_0) = 0 $ (where $ \mathrm{Var}_2(\mu) := \iint_{\AmbientSpace^2} \DistSquare{x}{y} \, \d\mu(x) \, \d\mu(y) $ vanishes if and only if $\mu$ is a Dirac mass),
 which is a consequence of the $ \EVIshort\lambda $~property only
 (cf.~\cite[Corollary~1 and Lemma~3]{Sturm18}).
\end{proof}

\begin{remark}
  When $ \mm $ is a finite measure,
  one can normalize it to a probability measure,
  so that $ \mathrm{Ent}(\cdot\,|\mm) \ge 0 $ by Jensen's inequality.
  In that case the sequence $ \phi^h $ is genuinely nonincreasing
  and one can apply Proposition~\ref{prop-decreas-1}
  and Theorem~\ref{prop-decreas} in place of the
  semi-uniform framework.
\end{remark}

\subsection{Strongly coercive sequences}\label{compact}
 
 We say that a sequence $ \phi^h $ is \emph{strongly coercive}
if, given any subsequence
$ \{ h_n \}_{n \in \N} \subset \N $,
\begin{equation}\label{strong-coerc}
  \text{every bounded sequence }
  \{ x^n \}_{n \in \N}
  \text{ s.t.~}
  \sup_{n \in \N} \phi^{h_n}(x^{n}) < + \infty
  \text{ has a convergent subsequence},
\end{equation}
i.e.~$ \phi^h $ is coercive with respect to the topology
induced by $ \DistName $.

\begin{proposition}[Strongly coercive sequences]\label{prop:strongly-coercive}
  Let $ \phi^h : \AmbientSpace \rightarrow (-\infty,+\infty] $, $ h \in \N $,
  be a strongly coercive sequence of proper l.s.c.~functionals
  generating $ \EVIshort\lambda $-gradient flows $ \FlowName^h $.
  Suppose that
  \begin{equation}\label{gamma-lim-coercive}
    \underset{h\to\infty}
    {\Gamma(\AmbientSpace,\DistName)\text{-}\lim}\,
    \phi^h\,(x) = \phi^\infty(x) > - \infty
    \quad \forevery x \in \AmbientSpace
  \end{equation}
  for some proper functional $ \phi^\infty $.
  Then the $ \EVIshort\lambda $-gradient flow of $ \phi^\infty $
  exists in $ \overline{\Dom{\phi^\infty}} $, and all the conclusions
  of Corollary \ref{coro-flow} apply.
  In particular, it is not necessary to require that
  $ \phi^\infty $ is approximately $ \lambda $-convex,
  nor that $ \Dom{\phi^\infty} $ is an approximate length subset.
\end{proposition}

\begin{proof}[Proof {(}sketch{)}]
  Note that $ \phi^\infty $ is l.s.c.\
  (being a $ \Gamma(\AmbientSpace,\DistName) $-limit)
  and its bounded sublevels are compact, hence complete, as a consequence of
  \eqref{strong-coerc} and \eqref{gamma-lim-coercive}.

  For every $ u_0^\infty \in {\Dom{\phi^\infty}} $
  we pick a recovery sequence
  $ u_0^h \in \Dom{\phi^h} $
  for $ \phi^h $ w.r.t.~$ \phi^\infty(u_0^\infty) $
  and consider the corresponding gradient-flow curves
  $ u_t^h := \FlowName_t^h(u_0^h) $.
  Thanks to the coercivity assumption,
  the energy monotonicity
  $ \phi^h(u_t^h) \le \phi^h(u_0^h) $,
  the estimates \eqref{eq:2}, \eqref{eq:3-lessreg},
  the energy identities \eqref{eq:Cap12:24}
  (each applied to $ \phi \equiv \phi^h $ and
  $ u_t \equiv u_t^h $) and the uniform quadratic
  lower bound of Lemma~\ref{lem:quad-bd-unif},
  the curves $ \{ u_t^h \}_{t \ge 0} $ are locally
  uniformly bounded and Lipschitz for
  $ t \in (0,+\infty) $, and admit a subsequence
  converging locally uniformly in $ t \in (0,+\infty) $
  to a limit curve
  $ \{ u_t^\infty \}_{t \ge 0}
  \subset \Dom{\phi^\infty} $.
  Passing to the limit in \eqref{evi-zero}
  along such subsequence, using the
  $ \Gamma(\AmbientSpace,\DistName) $-$ \liminf $
  hypothesis in \eqref{gamma-lim-coercive}
  and invoking Theorem~\ref{thm:uniqueness},
  we deduce that
  $ \{ u_t^\infty \}_{t \ge 0} $
  solves $ \EVI \AmbientSpace\DistName{\phi^\infty}\lambda $
  starting from $ u_0^\infty $.
  Since the same argument applies to every
  subsequence, the whole family
  $ \{ u_t^h \}_{t \ge 0, \, h \in \N} $ converges
  to $ \{ u_t^\infty \}_{t \ge 0} $.
  The compactness of the bounded sublevels
  of $ \phi^\infty $ then yields
  the existence of the $ \EVIshort\lambda $-gradient flow
  in $ \overline{\Dom{\phi^\infty}} $.
\end{proof}

\begin{remark}[$\Gamma$-convergence via Moreau--Yosida regularizations]\label{rem:strongly-coercive}
  Under the coercivity assumption \eqref{strong-coerc},
  the $ \Gamma(\AmbientSpace,\DistName) $-convergence
  of $ \phi^h $ to $ \phi^\infty $ is equivalent to the
  \emph{pointwise convergence} of the quadratic Moreau--Yosida
  regularizations everywhere in $ \AmbientSpace $
  (or in a dense subset),
  for all $ \tau \in (0,1/\lambda^-) $.
  In view of Lemma~\ref{lem:quad-bd-unif},
  this can be shown exactly as in
  \cite[Theorems~9.7 and 9.16]{DalMaso93},
  where nonnegative functionals are considered.
  The same result holds for the generalized Moreau--Yosida
  regularizations
  $ \PlainYosPsi \tau \psi {\phi^h} $
  for all $ \tau \in (0,\taustar) $,
  provided \eqref{eq:psi-bound-below-h} holds
  (with $ c, \taustar $ possibly depending locally on $ x $)
  and $ \psi $ is in addition \emph{continuous}
  (as a function with values in $ [0,+\infty] $).
\end{remark}
 
 \subsection[Mosco-convergent $ \Top $-coercive sequences]{Mosco-convergent $ \boldsymbol{\Top} $-coercive sequences}\label{mosco}
  In several applications it is important to relax the strong
coercivity assumption of Subsection~\ref{compact},
requiring it only with respect to a (typically) \emph{weaker topology}
available in $ \AmbientSpace $, and modify the
$ \Gamma $-convergence hypotheses accordingly.
A standard example is the interplay between the strong and the
weak topology in Hilbert spaces, leading to the well-known notion
of \emph{Mosco-convergence}
\cite{Mosco69, Attouch84}
(cf.~Theorem~\ref{Hilbert}).
A similar notion of Mosco-convergence
has been developed in $ \mathrm{CAT}(0) $ (Hadamard) spaces,
where the role of weak convergence
is played by the Delta-convergence;
we refer to \cite{Kuwae-Shioya08,Bacak14,Bacak-Montag-Steidl17}
and the references therein.
Another important framework is the
Wasserstein space
$ \ProbabilitiesTwo{\AmbientSpace} $
over a separable Hilbert space $ \AmbientSpace $,
endowed with the $ 2 $-Kantorovich--Rubinstein--Wasserstein
distance $ \WDistName $
and the natural \emph{weak Wasserstein topology}
introduced in \cite{Naldi-Savare21},
which provides a particularly general and natural setting
for studying gradient flows and proximal point algorithms
of geodesically convex functionals on $ \ProbabilitiesTwo{\AmbientSpace} $;
a further common example is the space
$ \ProbabilitiesTwo{\R^d} $
with the topology of \emph{narrow convergence}
of measures
\cite[Chapters~5 and~7]{AGS08}.

We suppose that $ (\AmbientSpace,\DistName) $ is endowed with an
additional Hausdorff topology $ \Top $ (or, more generally, with a notion of sequential convergence, such as the Delta-convergence in $ \mathrm{CAT}(0) $ spaces)
enjoying the following (sequential) lower semicontinuity
property w.r.t.~$ \DistName $:
\begin{equation}\label{lower-semi}
\begin{gathered}
  \text{for every $ x,y \in \AmbientSpace $ and every bounded
  sequence $ \{ x^n \}_{n \in \N} $ that $ \Top $-converges
  to $ x $ we have} \\
  \liminf_{n \to \infty} \Dist{x^n}{y} \ge \Dist{x}{y} .
\end{gathered}
\end{equation}
The sequence $ \phi^h $ is \emph{$ \Top $-coercive}
if, given any subsequence
$ \{ h_n \}_{n \in \N} \subset \N $,
\begin{equation}\label{sigma-coerc}
  \text{every bounded sequence }
  \{ x^{n} \}_{n \in \N}
  \text{ s.t.~}
  \sup_{n \in \N} \phi^{h_n}(x^{n}) < + \infty
  \text{ has a $ \Top $-convergent subsequence}.
\end{equation}

\begin{proposition}[Mosco-type convergence]\label{prop:mosco}
  Let $ \phi^h : \AmbientSpace \rightarrow (-\infty,+\infty] $, $ h \in \N $,
  be a $ \Top $-coercive sequence of proper functionals with complete sublevels
  generating $ \EVIshort\lambda $-gradient flows $ \FlowName^h $.
  Suppose that there exists a proper functional
  $ \phi^\infty : \AmbientSpace \rightarrow (-\infty,+\infty] $
  such that:
  \begin{enumerate}[\upshape (a)]
  \item\label{mosco-a}
    the $ \Gamma(\AmbientSpace,\DistName) $-$ \limsup $ inequality
    holds:
    \begin{equation}\label{strong-gamma-limsup}
      \underset{h\to\infty}
      {\Gamma(\AmbientSpace,\DistName)\text{-}\limsup}\,\phi^h\,(x)
      \le {\phi^\infty}(x)
      \quad \forevery x \in \AmbientSpace ;
    \end{equation}
  \item\label{mosco-b}
    the {(}sequential{)}
    $ \Gamma(\AmbientSpace,\Top) $-$ \liminf $ inequality
    holds
    {(}up to the boundedness of $ x^h ${):}
    \begin{equation}\label{weak-gamma-liminf}
    \begin{gathered}
      \text{for every $ x \in \AmbientSpace $ and every bounded
        sequence $ \{ x^h \}_{h \in \N} $ that
        $ \Top $-converges to $ x $ we have} \\
      \liminf_{h \to \infty} \phi^h(x^h) \ge \phi^\infty(x) ;
    \end{gathered}
    \end{equation}
  \item\label{mosco-c}
    $ \Dom{\phi^\infty} $ is an approximate length subset.
  \end{enumerate}
  Then $ \phi^\infty $ has complete sublevels and is approximately $ \lambda $-convex,
  the $ \EVIshort\lambda $-gradient flow of $ \phi^\infty $
  exists in $ \overline{\Dom{\phi^\infty}} $, and all the conclusions
  of Corollary \ref{coro-flow} apply.
\end{proposition}

\begin{proof}[Proof {(}sketch{)}]
  The sublevels of $ \phi^\infty $ are complete
  (and in particular $ \phi^\infty $ is l.s.c.) thanks to \eqref{lower-semi}--\eqref{weak-gamma-liminf},
  since every Cauchy sequence which is $ \Top $-convergent
  is also $ \DistName $-convergent.

  Let us show that for every
  $ \tau \in (0,1/\lambda^-) $
  \begin{equation}\label{mosco-bound-yosida}
    \liminf_{h \to \infty}
    \phi_\tau^h(x) \ge \phi_\tau^\infty(x)
    \quad \forevery x \in \AmbientSpace .
  \end{equation}
  Indeed, there exist a subsequence $ h_n $
  and a sequence $ y^n $ such that
  \begin{equation}\label{mosco-bound-yosida-1}
    \liminf_{h \to \infty}
    \phi^h_\tau(x)
    = \lim_{n \to \infty}
    \phi^{h_n}(y^n)
    + \frac{1}{2\tau}\DistSquare{y^n}{x} ;
  \end{equation}
  if the $ \liminf $ in the l.h.s.~of
  \eqref{mosco-bound-yosida} is finite
  (otherwise there is nothing to prove),
  the uniform quadratic lower bound
  (Lemma~\ref{lem:quad-bd-unif})
  entails the boundedness of $ y^n $,
  while $ \phi^{h_n}(y^n) $ is bounded from above.
  Therefore, by the $ \Top $-coercivity
  \eqref{sigma-coerc},
  \eqref{weak-gamma-liminf}
  (which readily extends to subsequences),
  \eqref{lower-semi} and \eqref{mosco-bound-yosida-1},
  $ y^n $ $ \Top $-converges (up to subsequences) to some
  $ y^\infty \in \Dom{\phi^\infty} $
  satisfying
  \begin{equation}\label{mosco-bound-yosida-2}
    \liminf_{h \to \infty}
    \phi^h_\tau(x) \ge
    \phi^{\infty}(y^\infty)
    + \frac{1}{2\tau}\DistSquare{y^\infty}{x} ,
  \end{equation}
  whence \eqref{mosco-bound-yosida}.
  From \eqref{mosco-bound-yosida-2}
  the $ \Gamma(\AmbientSpace,\DistName) $-$ \liminf $
  inequality for $ \phi^h $ also follows.
  Recalling Remark~\ref{lower-bound-everywhere},
  $ \phi^h_\tau $ converges pointwise everywhere
  to $ \phi^\infty_\tau $; the same reasoning extends
  to generalized Moreau--Yosida regularizations
  associated with a continuous $ \psi $.
  The approximate $ \lambda $-convexity of $ \phi^\infty $
  can be established as in the proof of
  Theorem~\ref{prop-decreas},
  by passing to the limit as $ h \to \infty $ in the
  analogues of
  {\eqref{mid-4} and \eqref{mid-5}}
  (replacing $ x_0, x_1, \Gdc_{\vartheta,\delta} $
  with recovery sequences
  $ x_0^h, x_1^h, \Gdc_{\vartheta,\delta}^h $)
  and taking advantage of \eqref{lower-semi}, \eqref{sigma-coerc} and \eqref{weak-gamma-liminf}.
  Hence all the hypotheses of
  Theorem~\ref{lem:cauchy} are fulfilled.
\end{proof}

\begin{remark}\label{rem:mosco}
  In the case of a Hilbert space $ \AmbientSpace $
  where $ \Top $ is the weak topology,
  conditions \eqref{strong-gamma-limsup}
  and \eqref{weak-gamma-liminf}
  are equivalent to requiring the
  Mosco-convergence of $ \phi^h $ to $ \phi^\infty $.
\end{remark}

\begin{remark}\label{rem:mosco-lambda}
  When $ \lambda < 0 $, the $\lambda$-version of
  Theorem~\ref{Hilbert} shows that in the Hilbert setting
  condition \eqref{weak-gamma-liminf} can be replaced by the
  {weaker} requirement
  \begin{equation}\label{weak-gamma-liminf-lambda}
  \begin{gathered}
    \text{for every $ x,y \in \AmbientSpace $ and every bounded
      sequence $ \{ x^h \}_{h \in \N} $ that
      $ \Top $-converges to $ x $ we have} \\
    \liminf_{h \to \infty}
    \phi^h(x^h) - \frac{\lambda}{2} \DistSquare{x^h}{y}
    \ge
    \phi^\infty(x) - \frac{\lambda}{2} \DistSquare{x}{y} .
  \end{gathered}
  \end{equation}
  Under \eqref{weak-gamma-liminf-lambda},
  recalling \eqref{lower-semi},
  one can still deduce \eqref{mosco-bound-yosida};
  moreover, adding the quantity
  $$
    -\frac{\lambda}{2}
    \left[
    (1-\vartheta)
    \DistSquare{\FlowName^h_{t_\eps}(\Gdc_{\vartheta,\delta}^h)}{x_0^h}
    + \vartheta
    \DistSquare{\FlowName^h_{t_\eps}(\Gdc_{\vartheta,\delta}^h)}{x_1^h}
    \right]
  $$
  to both sides of (the analogue of)
  {\eqref{mid-5}} and passing to the limit,
  the approximate $ \lambda $-convexity
  of $ \phi^\infty $ is obtained whenever
  $ \Dom{\phi^\infty} $ is an approximate length subset.
\end{remark}

\begin{remark}\label{rem:mosco-nondecreasing}
  \emph{Nondecreasing} sequences, with $ \phi^\infty = \sup_h \phi^h $, fall within this framework
  provided each $ \phi^h $ is in addition (sequentially)
  lower semicontinuous w.r.t.~$ \Top $,
  or more generally provided the same holds for the functionals
  $ x \mapsto \phi^h(x) - \frac{\lambda}{2} \DistSquare{x}{y} $,
  for every fixed $ y \in \AmbientSpace $.
  Indeed, \eqref{strong-gamma-limsup} is then trivial, while
  \eqref{weak-gamma-liminf}
  (or \eqref{weak-gamma-liminf-lambda})
  follows from monotonicity combined with
  $ \Top $-lower semicontinuity. The $ \Top $-coercivity should still be required separately
  (by monotonicity, it is enough to require it for $ \phi^1 $),
  as well as condition \eqref{mosco-c}.

As regards the convergence of the flows, it remains an open problem whether the assumptions involving the weak topology $ \Top $ can be completely removed, i.e.~whether, given a nondecreasing sequence of proper and l.s.c.\ functionals $ \phi^h $ with $ \phi^\infty = \sup_h \phi^h $, such that each $ \phi^h $ and $ \phi^\infty $ generate $ \EVIshort\lambda $-gradient flows, the flows $ \FlowName^h $ always converge to $ \FlowName^\infty $.
\end{remark}

 \section*{Use of AI tools}
 The research leading to this paper started in 2022, and a first complete draft of the manuscript was already available in 2025. Only in the final stage of the preparation, the authors used an AI assistant (Claude, Anthropic) to improve the presentation and to check the mathematical correctness of the manuscript, including suggestions for fixing a few minor gaps in some proofs, which were independently verified by the authors. All the ideas and results of this paper are due exclusively to the authors, who take full responsibility for its content.
 
\bibliographystyle{siam}
\bibliography{bibliografia2015}

\end{document}